\documentclass[12pt,a4paper,reqno]{amsart}
\usepackage[T1]{fontenc}
\usepackage[utf8]{inputenc}
\usepackage{lmodern}
\usepackage[a4paper,margin=3cm]{geometry}
\usepackage{amsmath,amssymb,amsthm,mathrsfs}
\usepackage{microtype}
\usepackage[hidelinks]{hyperref}
\hypersetup{pdftitle={Universal expansions of Hitchin metrics on punctured spheres},
 pdfauthor={Lynn Heller, Sebastian Heller, Claudio Meneses}}
\numberwithin{equation}{section}
\newtheorem{theorem}{Theorem}[section]
\newtheorem{proposition}[theorem]{Proposition}
\newtheorem{lemma}[theorem]{Lemma}
\newtheorem{corollary}[theorem]{Corollary}
\theoremstyle{definition}
\newtheorem{definition}[theorem]{Definition}
\newtheorem{example}[theorem]{Example}
\theoremstyle{remark}
\newtheorem{remark}[theorem]{Remark}
\title[Universal expansions of Hitchin metrics on punctured spheres]
{Universal expansions of Hitchin metrics\\
on punctured spheres}
\author[L. Heller]{Lynn Heller}
\address{Hetao Institute of Mathematics and Interdisciplinary Sciences,
Shenzhen, China}
\email{lynn@himis-sz.cn}
\author[S. Heller]{Sebastian Heller}
\address{Department of Mathematics and Institute of Mathematical
Sciences, The Chinese University of Hong Kong}
\email{sheller@cuhk.edu.hk}
\author[C. Meneses]{Claudio Meneses}
\address{Mathematisches Seminar, Christian-Albrechts-Universit\"at
zu Kiel, Heinrich-Hecht-Platz 6, 24118 Kiel, Germany}
\email{meneses@math.uni-kiel.de}
\date{\today}

\begin{document}
\begin{abstract}
We study the Hitchin metric on the moduli space of strongly parabolic
$\mathrm{SL}(r,\mathbb C)$-Higgs bundles on a punctured sphere with full
flags. We scale the generic weight vector $\alpha$ and the Higgs field
by the same parameter $t>0$. On the locus with trivial underlying
holomorphic bundle, we prove that the Hitchin metric rescaled by
$t^{-1}$ extends real analytically to $t=0$ and converges as $t\to0^+$
to the hyperk\"ahler metric of a star-shaped quiver variety.
The proof uses deformations of quiver twistor lines and solutions of
Nahm's equations near the punctures. We construct universal Hamiltonians
for the Deligne gluing of $\lambda$-connections as cyclic polynomials
in the residues, independent of rank. For three punctures the
single-valued Drinfeld associator determines the gluing, and the
scalar coefficients lie in the algebra of single-valued multiple zeta values.
\end{abstract}
\maketitle
\vspace{-4pt}
\tableofcontents
\setlength{\parskip}{\medskipamount}

\section{Introduction}\label{sec:introduction}

Hitchin~\cite{Hitchin1987} introduced the self-duality equations for an
$\mathrm{SU}(2)$-connection $\nabla$ and a Higgs field $\Phi$ on a compact
Riemann surface. He proved that the moduli space of
irreducible solutions carries a hyperk\"ahler metric.
In complex structure $I$ this space parametrizes stable
$\mathrm{SL}(2,\mathbb C)$-Higgs bundles $(\nabla^{0,1},\Phi)$.
In complex structure~$J$, the map
\mbox{$(\nabla,\Phi)\mapsto\nabla+\Phi+\Phi^*$} induces a holomorphic
injection into the moduli space of irreducible flat
$\mathrm{SL}(2,\mathbb C)$-connections.
Donaldson~\cite{Donaldson1987} proved surjectivity using equivariant
harmonic maps, completing the identification.
In arbitrary rank, Corlette~\cite{Corlette1988} and
Simpson~\cite{Simpson1988,Simpson1992} established the correspondence
between polystable Higgs bundles of degree zero and semisimple flat
bundles on a compact Riemann surface.

Let $\Sigma$ be a compact Riemann surface and
$\Sigma_0=\Sigma\setminus\{p_1,\ldots,p_n\}$. In Simpson's tame
correspondence~\cite{Simpson1990}, the growth of the harmonic metric
near each puncture $p_j$ defines a filtration of the local holomorphic
sections. Let $\mathcal E$ be the corresponding holomorphic extension
of the bundle from $\Sigma_0$ to $\Sigma$. The filtration induces a
weighted flag in $\mathcal E_{p_j}$, the fibre of the extended bundle
over $p_j$. For a bundle of rank $r$ we consider full flags
$0=F_j^0\subset F_j^1\subset\cdots\subset F_j^r=\mathcal E_{p_j}$.
A logarithmic Higgs field $\Phi$ is \emph{strongly parabolic} if
\[
 \Phi_j(F_j^k)\subseteq F_j^{k-1},\qquad
 \Phi_j=\operatorname{Res}_{p_j}\Phi,\qquad
 1\leq j\leq n,\quad 1\leq k\leq r.
\]
Konno~\cite{Konno1993} constructed the hyperk\"ahler metric on the
moduli space of stable strongly parabolic Higgs bundles.

On the regular locus of the Hitchin fibration, one can compare the
Hitchin metric with the semiflat metric. Gaiotto-Moore-Neitzke~\cite{GMN2010,GMN2013} predicted that the difference between
the two metrics decays exponentially along generic rays
$\Phi\mapsto t\Phi$ as $t\to\infty$.
On closed surfaces Mazzeo-Swoboda-Weiss-Witt~\cite{MSWW2016} constructed
limiting configurations in rank two, and Fredrickson~\cite{Fredrickson2020}
proved exponential convergence along generic rays in arbitrary
rank. Fredrickson-Mazzeo-Swoboda-Weiss~\cite{FMSW2022}
proved the corresponding estimate for strongly parabolic rank-two
Higgs bundles. For four-dimensional moduli spaces, the geometry
at infinity also relates the Hitchin metric to ALG gravitational
instantons. The rank-three family with three full flags is of type
$E_6$. Its hyperk\"ahler periods and its asymptotics have been studied
alongside the $E_7$ and $E_8$ families with partial
flags~\cite{DimakisFredricksonYae2026,Cao2026}.

In this paper we study the degeneration of the Hitchin metric as $t\to0$.
For Higgs bundles of arbitrary rank on a punctured sphere, we scale
the parabolic weights and the Higgs field to zero together.

Earlier work in rank two described the limiting metrics in terms of
finite-dimensional hyperk\"ahler quotients. For four punctures with
equal weights, the first two authors and Traizet~\cite{HHT2025} identified the
rescaled limit at the trivial parabolic structure with the
Eguchi--Hanson space modulo $\mathbb Z_2\times\mathbb Z_2$ and
computed the first correction. For $n$ punctures and
small generic weights, we~\cite{HHM2025} obtained real-analytic convergence to the hyperpolygon
metric on compact sets and a convergent expansion in iterated
integrals. Using completely different methods,
Fredrickson-Yae~\cite{FredricksonYae2026} proved pointwise
convergence in a coupled scaling of the weights and Hitchin's
equations.

We consider strongly parabolic $\mathrm{SL}(r,\mathbb C)$-Higgs
bundles of arbitrary rank $r\geq2$ on a marked sphere
$(\Sigma;p_1,\ldots,p_n)$ with $\Sigma=\mathbb{CP}^1$ and $n\geq3$
distinct marked points. Fix a generic weight vector
$\alpha=(\alpha_{j,\ell})\in\mathbb R^{nr}$ with
\[
 \alpha_{j,1}<\cdots<\alpha_{j,r},\qquad
 \sum_{\ell=1}^r\alpha_{j,\ell}=0\qquad(1\leq j\leq n).
\]
Genericity means that for every $0<d<r$, choosing $d$ weights at
each puncture gives a nonzero total sum.
For small $t>0$, denote by $\mathcal H_{\mathrm{Higgs}}(t\alpha)$
the locus of stable Higgs bundles with underlying holomorphic bundle
$\mathcal E=\mathcal O_\Sigma^{\oplus r}$ and full flags
$F_j^\bullet$ at the marked points. The weight on $F_j^k/F_j^{k-1}$
is $t\alpha_{j,r-k+1}$. We use the Hitchin metric $g_t^{\mathrm{Hit}}$
with the normalization of~\eqref{eq:hitchin-l2-normalization}.

Our model for the limit of $t^{-1}g_t^{\mathrm{Hit}}$ is the star-shaped quiver
variety $\mathcal X_\theta$ with central space $\mathbb C^r$ and one arm
of dimensions $1,\ldots,r-1$ per puncture. Its real moment map level
$\theta=\theta(\alpha)$ is given by~\eqref{eq:quiver-levels}.
We assume that $\mathcal X_\theta$ is nonempty and denote its
hyperk\"ahler metric by $g_Q$. For $x=[\mathsf q,\mathsf p]\in\mathcal X_\theta$,
the inward arrows give a flag $F_j^\bullet$ in the central space.
The endomorphisms
\[
 \Phi_j=-\mathsf q_{j,r-1}\mathsf p_{j,r-1},
 \qquad \Phi_j(F_j^k)\subseteq F_j^{k-1},\qquad \sum_j\Phi_j=0
\]
are the residues of a unique logarithmic Higgs field $\Phi_x$ on
$\mathcal E$. We will compare the two metrics using the identification
\[
 \Gamma_t\colon\mathcal X_\theta\longrightarrow
 \mathcal H_{\mathrm{Higgs}}(t\alpha),\qquad
 x\longmapsto[\mathcal E,F^\bullet,t\Phi_x].
\]
Wen~\cite[Theorem~3.8]{Wen2026} established the algebraic identification for sufficiently small
rational weights. Yae~\cite[Theorem~5.0.1]{Yae2026} compared the
holomorphic symplectic forms for the complex structure~$I$ in arbitrary rank.

Write $\underline{p}=(p_1,\ldots,p_n)$ for the ordered tuple of marked points
and $[\underline{p}]\in M_{0,n}$ for the isomorphism class of the marked sphere.

\begin{theorem}[Limit of the rescaled Hitchin metric]\label{thm:semiclassical-limit}
For generic full-flag weights $\alpha$ on the sphere with $n$ marked
points, the metrics
\[
 \widehat g_{t,\underline{p}}:=t^{-1}\Gamma_t^*g_t^{\mathrm{Hit}}
 \quad\text{on }\mathcal X_{\theta(\alpha)}
\]
extend jointly real analytically in $(t,[\underline{p}],x)$ through $t=0$, with
$\widehat g_{0,\underline{p}}=g_Q$. The convergence as $t\to0^+$ holds in
$C^\infty_{\mathrm{loc}}(\mathcal X_\theta)$ uniformly for $[\underline{p}]$ in
compact subsets of $M_{0,n}$.
\end{theorem}

The limit is independent of the puncture positions. Their contribution
to the higher coefficients will enter through iterated integrals of
the forms $dz/(z-p_j)$.

\begin{theorem}[Taylor coefficients of the Hitchin metric]\label{thm:universal-metric-expansion}
For fixed $n$, the rescaled Hitchin metric has the convergent expansion
\begin{equation}\label{eq:semiclassical-expansion}
 \widehat g_{t,\underline{p}}=t^{-1}\Gamma_t^*g_t^{\mathrm{Hit}}
 =g_Q+\sum_{k\geq1}t^kU_{k,\underline{p}}.
\end{equation}
For each $k\geq1$, the recursive formula for $U_{k,\underline{p}}$ in
Theorem~\ref{thm:puncture-reconstruction} uses the same finite sequence
of operations on the quiver arrows $(\mathsf q,\mathsf p)$ in every
rank $r\geq2$. Its scalar coefficients are rational linear combinations
of products of regularized logarithmic iterated integrals and their
complex conjugates of total length $k$.
\end{theorem}

To compute the metric coefficients, we will deform the quiver twistor
line through $x\in\mathcal X_\theta$, represented by matrices $R_j^+(\lambda)$ with $R_j^+(0)=\Phi_j$.
Choose an affine coordinate $z$ in which all $p_j$ are finite and put
$w=\bar z$ on the conjugate sphere $\bar\Sigma$. For tuples
$A=(A_j)_{j=1}^n$ and $B=(B_j)_{j=1}^n$ in $\mathfrak{sl}_r(\mathbb C)^n$
with $\sum_j A_j=\sum_j B_j=0$, consider the Fuchsian connections
\[
 \nabla_t^+(A)=d+t\sum_j A_j\frac{dz}{z-p_j},\qquad
 \nabla_t^-(B)=d-t\sum_j B_j\frac{dw}{w-\bar p_j}.
\]
Their residues are $tA_j$ and $-tB_j$, respectively. For $\lambda\ne0$
the quiver model gives $A_j=B_j=R_j^+(\lambda)/\lambda$.
For the Deligne gluing we will allow $A$ and $B$ to vary independently.
Normalize both parallel frames to $\mathbf1$ at $b\in\Sigma_0$.
Given $B$ and small $t\ne0$, we will determine the unique $A$ near $B$
for which the monodromy matrices agree on a fixed set of generators of
$\pi_1(\Sigma_0,b)$. This will define a local transition map with a
holomorphic extension to $t=0$
\[
 A=\psi_{t,\underline{p}}(B),\qquad \psi_{0,\underline{p}}=\mathrm{id}.
\]
The transition map $\psi_{t,\underline{p}}$ allows us to construct a real
holomorphic section with value $\Gamma_t(x)$ at zero and the reflected
value at infinity.
Reality alone does not identify a Hitchin twistor line.
The key step will be to construct
the adapted harmonic metric using local models from Nahm's
equations~\cite{Biquard1996,Biquard1998,GW2008}, thereby identifying
the section with the Hitchin twistor line and determining the metric limit.
For rotation-invariant solutions, Hitchin's equations reduce to Nahm's
equations in the logarithmic radial coordinate $s=\log|z|$
(see Section~\ref{subsec:one-puncture-nahm}, p.~\pageref{subsec:one-puncture-nahm}).

Since $A_n=-\sum_{j<n}A_j$, only $n-1$ residues are independent. To compute
parallel transport before choosing a rank, replace these residues by
free noncommuting letters $X_1,\ldots,X_{n-1}$. At each order,
a word in the letters is paired with an iterated integral~\cite{Chen1977}.
The free associative algebra on these letters is the universal
enveloping algebra of the free Lie algebra they generate. Its coproduct
\[
 \Delta X_j=X_j\otimes1+1\otimes X_j
\]
allows us to express the transition coefficients as Lie polynomials
before evaluating $X_j\mapsto A_j$ in any rank.
The subsequent metric calculation also uses adjoints, the inverse of
a linear operator on the gauge algebra and Laurent projections.

For small $t\ne0$, the common monodromy of a positive loop around $p_j$
on $\Sigma$ is conjugate to both $e^{-2\pi itA_j}$ and $e^{-2\pi itB_j}$.
The minus sign in $\nabla_t^-$ compensates for the reversed winding
on $\bar\Sigma$. Taking logarithms near $\mathbf1$ shows that
$A_j$ and $B_j$ lie in the same adjoint orbit. The transition also
commutes with simultaneous conjugation, so it descends to the quotient
below. Since $\psi_{0,\underline{p}}=\mathrm{id}$, the pullback on functions
$\psi_{t,\underline{p}}^*f=f\circ\psi_{t,\underline{p}}$ has a formal logarithm.
We will construct Hamiltonians for its coefficients as linear combinations
of cyclic words, that is, words identified up to cyclic permutation.
Taking the trace after matrix substitution gives a function in every rank.

The tangent vectors to the adjoint orbit through $A_j$ are the
commutators $[u,A_j]$ with $u\in\mathfrak{sl}_r(\mathbb C)$.
We normalize the Kirillov form on this orbit by
\[
 \kappa_{A_j}([u,A_j],[v,A_j])=\operatorname{tr}(A_j[u,v]).
\]

\begin{theorem}[Hamiltonians for the Deligne gluing]\label{thm:main-universal-hamiltonians}
Fix the marked points $\underline{p}$ and adjoint orbits
$\mathcal O_j\subset\mathfrak{sl}_r(\mathbb C)$
for the rescaled residues $A_j$ of $\nabla_t^+(A)$. Consider the smooth
stable locus of the quotient by simultaneous conjugation
\[
 \Bigl\{(A_1,\ldots,A_n)\in\mathcal O_1\times\cdots\times\mathcal O_n
 \ \Big|\ \textstyle\sum_j A_j=0\Bigr\}\big/\mathrm{SL}(r,\mathbb C).
\]
The sum of the Kirillov forms on the $\mathcal O_j$, restricted to
$\sum_j A_j=0$, induces a holomorphic symplectic form $\kappa$ on this
quotient. In the formal expansion
\[
 \log(\psi_{t,\underline{p}}^*)
 =\sum_{m\geq1}\frac{(-1)^{m+1}}{m}(\psi_{t,\underline{p}}^*-\mathrm{id})^m
 =\sum_{k\geq1}t^kD_k,
\]
each coefficient $D_k$ is a Hamiltonian vector field on the quotient, with
\[
 \iota_{D_k}\kappa=d\mathcal H_{k,\underline{p}},\qquad
 \mathcal H_{k,\underline{p}}=\operatorname{tr}P_{k,\underline{p}}(A_1,\ldots,A_{n-1}).
\]
The noncommutative polynomial $P_{k,\underline{p}}$ is homogeneous of degree
$k+1$ and independent of the rank and the adjoint orbits.
\end{theorem}

The explicit formulas for $\mathcal H_{1,\underline{p}}$ and $\mathcal H_{2,\underline{p}}$
will involve, respectively, logarithms of pairwise distances in an
affine coordinate and the Bloch--Wigner dilogarithm of cross-ratios
of punctures.

If $n=3$ and the quiver variety $\mathcal X_\theta$ is nonempty, its real dimension is
$2(r-1)(r-2)$. Thus it is zero-dimensional in rank two, whereas rank
three already gives a four-dimensional metric. Normalize the punctures
to $\underline{p}=(0,1,\infty)$ and write $U_k=U_{k,\underline{p}}$ and
$\mathcal H_k=\mathcal H_{k,\underline{p}}$. Regularized parallel transport from $0$ to $1$ for the universal
Fuchsian system gives the inverse of the Drinfeld associator~\cite{Drinfeld1991}.
Denote by
$\mathcal Z_k^{\mathrm{sv}}$ the period image of the weight-$k$ part of
Brown's algebra of single-valued motivic multiple zeta
values~\cite{Brown2014}.

\begin{theorem}[Metric coefficients for three punctures]\label{thm:main-three-punctures}
For \(\underline{p}=(0,1,\infty)\), the scalar coefficients in the quiver formula
for \(U_k\) belong to \(\mathcal Z_k^{\mathrm{sv}}\), and
\(U_1=U_2=U_4=0\). The Hamiltonians \(\mathcal H_k\) can be chosen
with coefficients in the same weight-\(k\) space and with
\(\mathcal H_1=\mathcal H_{2j}=0\) for all \(j\geq1\).
\end{theorem}

The calculation through order six will give the factors $\zeta(3)$,
$\zeta(5)$ and $\zeta(3)^2$ at orders three, five and six, respectively.
Example~\ref{ex:rank-three-three-punctures} will exhibit a generic
weight vector in rank three for which $U_3\ne0$.

\textbf{The paper is organized as follows.} In Section~\ref{sec:quiver} we will
define quiver varieties, fix our notation and metric normalizations,
and establish the identification $\Gamma_t$.
Section~\ref{sec:model-twistor} will describe the quiver twistor lines.
In Section~\ref{sec:deformation} we will deform them into real holomorphic
sections of the Deligne--Hitchin space. Section~\ref{sec:tameness}
will identify these sections as Hitchin twistor lines and prove the
metric limit for fixed punctures.

Section~\ref{sec:more-punctures} will identify the inverse transition with
the single-valued comparison of Brown~\cite{Brown2004Hyperlogarithms},
derive the recursion for the
metric coefficients and complete the proofs of
Theorems~\ref{thm:semiclassical-limit} and~\ref{thm:universal-metric-expansion}.
In Section~\ref{sec:metric-corrections} we will prove
Theorem~\ref{thm:main-universal-hamiltonians} and compute the first two
metric corrections. For three punctures, Section~\ref{sec:associator} will
express the transition map in terms of the single-valued Drinfeld
associator, prove Theorem~\ref{thm:main-three-punctures} and compute the
metric through order six.

\begingroup
\renewcommand{\addcontentsline}[3]{}
\section*{Acknowledgements}
We used OpenAI's ChatGPT and Codex to develop and test mathematical
arguments, carry out computational checks, search the literature, and
draft and revise the text and proofs. The authors are responsible for
the mathematical content and its presentation.
\par\endgroup

\section{Quiver varieties and parabolic Higgs bundles}
\label{sec:quiver}

For sufficiently small weights $\alpha$ we will identify the locus of strongly
parabolic Higgs bundles on the trivial bundle over $\mathbb{CP}^1$ with
a hyperk\"ahler quotient. The comparison of the two stability
conditions will fix the signs of the real moment-map levels.

\subsection{Hyperk\"ahler quiver varieties}
\label{subsec:quiver-reduction}

\begin{definition}[Quiver and representation]
\label{def:quiver-representation}
A finite quiver is a quadruple $Q=(Q_0,Q_1,\mathrm{s},\mathrm{t})$, where $Q_0$ is the finite vertex set,
$Q_1$ is the finite arrow set, and $\mathrm{s},\mathrm{t}:Q_1\to Q_0$ are the source and
target maps, respectively.

A representation of $Q$ consists of a family $V_\bullet=(V_v)_{v\in Q_0}$
of finite-dimensional complex vector spaces and a complex-linear map
$\mathsf q_e\colon V_{\mathrm{s}(e)}\to V_{\mathrm{t}(e)}$ for each $e\in Q_1$.
For fixed $V_\bullet$, the space of representations is
\[
 \operatorname{Rep}(Q,V_\bullet)=\bigoplus_{e\in Q_1}
                 \operatorname{Hom}(V_{\mathrm{s}(e)},V_{\mathrm{t}(e)}).
\]
\end{definition}

\begin{definition}[Doubled quiver]
\label{def:doubled-quiver}
The doubled quiver $\overline{Q}$ has the same vertices as $Q$ and,
for each original arrow $e$, an additional arrow
$e^\vee:\mathrm{t}(e)\to \mathrm{s}(e)$~\cite[Section~2]{Nakajima1994}.
A representation of $\overline{Q}$ on $V_\bullet$ consists of independent
pairs of complex-linear maps
\[
 \mathsf q_e:V_{\mathrm{s}(e)}\longrightarrow V_{\mathrm{t}(e)},\qquad
 \mathsf p_e:V_{\mathrm{t}(e)}\longrightarrow V_{\mathrm{s}(e)}.
\]
Since $\operatorname{Rep}(Q,V_\bullet)$ is a vector space, a tangent
vector at $\mathsf q$ is another tuple $\dot{\mathsf q}$ of forward maps.
The reverse maps $\mathsf p_e$ represent covectors via the nondegenerate
complex-bilinear trace pairings
\[
 \dot{\mathsf q}_e\longmapsto
 \operatorname{tr}(\mathsf p_e\dot{\mathsf q}_e).
\]
The direct sum of these pairings gives the identification
\[
 \begin{aligned}
 E:=\operatorname{Rep}(\overline{Q},V_\bullet)
       &\cong T^*\operatorname{Rep}(Q,V_\bullet),\\
 (\mathsf q,\mathsf p)&\longmapsto
 \left(\mathsf q,\;\dot{\mathsf q}\mapsto
 \sum_{e\in Q_1}\operatorname{tr}(\mathsf p_e\dot{\mathsf q}_e)\right).
 \end{aligned}
\]
\end{definition}

Assume that $Q$ is connected, with at least one arrow, and each $V_v$ is nonzero.
Choose a Hermitian inner product on each $V_v$ and write $^*$ for the
Hermitian adjoint. These inner products induce a flat hyperk\"ahler
metric on $E$.
We take $I$ to be multiplication by $i$ and set
\[
 J(u_{\mathsf q},u_{\mathsf p})=(i u_{\mathsf p}^*,-i u_{\mathsf q}^*),
 \qquad K=IJ.
\]
The metric and associated forms are
\begin{equation}
 \begin{split}
 g_E&=\operatorname{Re}\sum_e\operatorname{tr}
 (d\mathsf q_e^*d\mathsf q_e+d\mathsf p_e d\mathsf p_e^*),\\
 \omega_{I,E}&=\frac i2\sum_e\operatorname{tr}
 (d\mathsf q_e\wedge d\mathsf q_e^*
  +d\mathsf p_e\wedge d\mathsf p_e^*),\\
 \Omega_{I,E}&=\omega_{J,E}+i\omega_{K,E}
 =i\sum_e\operatorname{tr}(d\mathsf q_e\wedge d\mathsf p_e).
 \end{split}
 \label{eq:flat-quiver-forms}
\end{equation}
Here $e$ ranges over $Q_1$. With the Hermitian product linear in its
second argument, $g_E(u,v)=\operatorname{Re}\langle u,v\rangle_E$ and
$\omega_{I,E}(u,v)=g_E(Iu,v)=\operatorname{Im}\langle u,v\rangle_E$.
In particular $\omega_{I,E}$ is real and alternating. The factor $i$
in $\Omega_{I,E}$ corresponds to the above choice of $J$.

The right action of $\prod_{v\in Q_0}U(V_v)$ on $E$ is given, for
$g=(g_v)_{v\in Q_0}$, by
\[
 (\mathsf q_e,\mathsf p_e)\cdot g
   =\bigl(g_{\mathrm{t}(e)}^{-1}\mathsf q_e g_{\mathrm{s}(e)},
          g_{\mathrm{s}(e)}^{-1}\mathsf p_e g_{\mathrm{t}(e)}\bigr).
\]
Scalar changes of basis $g_v=z_v\mathbf1_{V_v}$ multiply the forward
arrow $\mathsf q_e$ by $z_{\mathrm{s}(e)}/z_{\mathrm{t}(e)}$. Since $Q$ is connected, only
a common scalar $z\in U(1)$ acts trivially on all arrows. The action
therefore descends to the effective group
\[
 G=\left(\prod_{v\in Q_0}U(V_v)\right)/U(1)_{\mathrm{diag}}.
\]
Write $\mathfrak g=\operatorname{Lie}(G)$. We represent elements of
$\mathfrak g^*$ by tuples of Hermitian matrices $H=(H_v)_v$ and
elements of $\mathfrak g_{\mathbb C}^*$ by tuples of complex matrices
$M=(M_v)_v$.
For a Lie algebra element represented by $\xi=(\xi_v)_v$, we use the pairings
\[
 \langle H,\xi\rangle_I=-i\sum_v\operatorname{tr}(H_v\xi_v),\qquad
 \langle M,\xi\rangle_{\mathbb C}=-\sum_v\operatorname{tr}(M_v\xi_v).
\]
Since both pairings must annihilate the common scalar direction, we require
\[
 \sum_v\operatorname{tr}H_v=0,\qquad
 \sum_v\operatorname{tr}M_v=0.
\]
Individual vertex traces may be nonzero.

Our convention for a moment map $\mu$ associated with a symplectic form
$\omega$ is $d\langle\mu,\xi\rangle=\iota_{\xi_E}\omega$, where
$\xi_E$ is the infinitesimal right action.
For $\omega_{I,E}$ and $\Omega_{I,E}$ we obtain the moment maps
$\mu_I\colon E\to\mathfrak g^*$ and
$i\mu_{\mathbb C}\colon E\to\mathfrak g_{\mathbb C}^*$, respectively, with
\begin{align}
 \mu_{I,v}&=\frac12\left(
 \sum_{\mathrm{t}(e)=v}(\mathsf q_e\mathsf q_e^*-\mathsf p_e^*\mathsf p_e)
 +\sum_{\mathrm{s}(e)=v}(\mathsf p_e\mathsf p_e^*-\mathsf q_e^*\mathsf q_e)
 \right),\label{eq:quiver-real-moment}\\
 \mu_{\mathbb C,v}&=
 \sum_{\mathrm{t}(e)=v}\mathsf q_e\mathsf p_e
 -\sum_{\mathrm{s}(e)=v}\mathsf p_e\mathsf q_e.
 \label{eq:quiver-complex-moment}
\end{align}
Indeed, for a single arrow $e\colon v\to w$, the
infinitesimal action is
$(\mathsf q_e\xi_v-\xi_w\mathsf q_e,\mathsf p_e\xi_w-\xi_v\mathsf p_e)$.
Suppressing $e$, its contraction with the complex form is
\[
 -i\operatorname{tr}\bigl(\xi_w\,d(\mathsf q\mathsf p)\bigr)
 +i\operatorname{tr}\bigl(\xi_v\,d(\mathsf p\mathsf q)\bigr).
\]
The $\mathsf q$ contribution to the real contraction is
\[
 -\tfrac i2\operatorname{tr}\bigl(\xi_w\,d(\mathsf q\mathsf q^*)\bigr)
 +\tfrac i2\operatorname{tr}\bigl(\xi_v\,d(\mathsf q^*\mathsf q)\bigr).
\]
For $\mathsf p$ interchange $v$ and $w$. Summing gives the two moment
maps above. The source and target contributions to each total trace
cancel by cyclicity.

\begin{definition}[Hyperk\"ahler quiver variety]
\label{def:quiver-variety}
Fix real levels $\theta_v$ with $\sum_v\theta_v\dim V_v=0$. The value
$\theta=(\theta_v\mathbf1_{V_v})_v\in\mathfrak g^*$ is central, since
each entry is fixed by conjugation. Thus $G$ preserves the joint level
and the hyperk\"ahler quiver variety is the orbit space
\[
 \mathcal X_\theta:=\bigl(\mu_I^{-1}(\theta)\cap\mu_{\mathbb C}^{-1}(0)\bigr)/G.
\]
The quotient is smooth wherever $G$ acts freely on the level set.
The \emph{quiver metric} $g_Q$ on this smooth quotient is defined by
\[
 g_Q(u,v)=g_E(\widetilde u,\widetilde v),
\]
where $\widetilde u$ and $\widetilde v$ are lifts of $u$ and $v$ tangent
to the level set and orthogonal to the $G$-orbits.
The reduced two-forms may be evaluated on any lifts tangent to the
joint level, since $\omega(\xi_E,\widetilde v)=d\langle\mu,\xi\rangle
(\widetilde v)=0$. These forms and $g_Q$ give the hyperk\"ahler
structure~\cite{HKLR1987}.
\end{definition}

\begin{definition}[Subrepresentation]
A subrepresentation of $(\mathsf q,\mathsf p)$ is a collection
$W_\bullet=(W_v)_v$ of subspaces $W_v\subset V_v$ such that
$\mathsf q_e(W_{\mathrm{s}(e)})\subset W_{\mathrm{t}(e)}$ and
$\mathsf p_e(W_{\mathrm{t}(e)})\subset W_{\mathrm{s}(e)}$ for every $e\in Q_1$.
\end{definition}

\begin{definition}[Quiver stability]
\label{def:quiver-stability}
For the fixed levels $\theta$ of Definition~\ref{def:quiver-variety}, put
$\theta(W_\bullet)=\sum_v\theta_v\dim W_v$.
We call a representation $\theta$-stable if $\theta(W_\bullet)>0$
for every nonzero proper subrepresentation $W_\bullet$.
\end{definition}

The complexified group
$G_{\mathbb C}=(\prod_v\mathrm{GL}(V_v))/\mathbb C^*_{\mathrm{diag}}$
preserves the equation $\mu_{\mathbb C}=0$. The remaining question is
which complex orbits contain a stable solution of the real equation.

\begin{lemma}[Real-weight Kempf--Ness correspondence]
\label{lem:real-weight-stability}
Fix $\theta$ as above. If $x\in\mu_{\mathbb C}^{-1}(0)$ is
$\theta$-stable, then $x\cdot G_{\mathbb C}$ meets $\mu_I^{-1}(\theta)$
in exactly one $G$-orbit. On the joint level
$\mu_I=\theta$, $\mu_{\mathbb C}=0$, a representation is $\theta$-stable
if and only if it admits no nontrivial orthogonal decomposition into
subrepresentations.
\end{lemma}
\begin{proof}
The quiver Kempf--Ness theorem for real parameters applies to the doubled
quiver~\cite[Theorems 3.1, 4.12 and 5.3]{HaradaWilkin2011}, with central parameter
$i\theta$ and degree $-\theta(W_\bullet)$. The negative gradient
flow converges inside a stable complex orbit to $\mu_I=\theta$ and
preserves $\mu_{\mathbb C}^{-1}(0)$~\cite[Corollary 7.3]{HaradaWilkin2011}.

For uniqueness, polar decomposition reduces the problem to two points
$x$ and $x\cdot e^H$ on the joint level, with $H=(H_v)_v$ Hermitian.
Write $A_\ell(u)$ for the arrow maps of $x\cdot e^{uH}$ in both
orientations. Differentiating~\eqref{eq:quiver-real-moment} gives
\[
 \frac{d}{du}\sum_v\operatorname{tr}\bigl(H_v\mu_{I,v}(x\cdot e^{uH})\bigr)
 =-\sum_\ell\|H_{\mathrm{t}(\ell)}A_\ell(u)-A_\ell(u)H_{\mathrm{s}(\ell)}\|^2.
\]
The integral from $0$ to $1$ vanishes, so every arrow is constant
along this path.

For a subrepresentation $W_\bullet$, write the arrows in the splittings
$V_v=W_v\oplus W_v^\perp$. Tracing~\eqref{eq:quiver-real-moment}
on $W_v$ and summing cancels the diagonal block contributions and gives
\[
 A_\ell=\begin{pmatrix}B_\ell&C_\ell\\0&D_\ell\end{pmatrix},
 \qquad 2\theta(W_\bullet)=\sum_\ell\operatorname{tr}(C_\ell^*C_\ell).
\]
Equality to zero holds precisely when $W_\bullet^\perp$ is also a
subrepresentation.
\end{proof}

We now specialize this construction to the quiver used throughout the paper.

\begin{definition}[Star-shaped quiver]
\label{def:star-shaped-quiver}
A quiver is star-shaped if its underlying graph is a union of paths
with a common endpoint and no other vertices in common. The paths are
the arms and the common endpoint is the central vertex.
\end{definition}

From now on $Q$ has $n\geq3$ arms oriented towards a common central
vertex with space $V=\mathbb C^r$, $r\geq2$. The index $j$ labels the
arm and $k$ the dimension of its vertex space. Thus
$V_{j,k}=\mathbb C^k$ for $1\leq k<r$ and $V_{j,r}=V$ for every $j$.
The arrows of the double are
\[
 \mathsf q_{j,k}:V_{j,k}\longrightarrow V_{j,k+1},\qquad
 \mathsf p_{j,k}:V_{j,k+1}\longrightarrow V_{j,k}
 \qquad(1\leq j\leq n,\ 1\leq k<r).
\]

Denote the central level by $\theta_0$. The trace condition reads
$r\theta_0+\sum_{j,k} k\theta_{j,k}=0$. For any representation put
$L_j^0=0$, $L_j^r=V$ and
\[
 L_j^k=\operatorname{im}(\mathsf q_{j,r-1}\cdots\mathsf q_{j,k})
 \quad(1\leq k<r),\qquad
 N_j=-\mathsf q_{j,r-1}\mathsf p_{j,r-1}.
\]

\begin{lemma}[Flags and endomorphisms on the arms]
\label{lem:injective-arrows}
Suppose $\mu_I=\theta$, $\mu_{\mathbb C}=0$ and $\theta_{j,k}<0$ at
every internal vertex. Then all inward arrows $\mathsf q_{j,k}$ are
injective, and
\[
 L_j^{k-1}\subset L_j^k,\qquad \dim_{\mathbb C} L_j^k=k,\qquad
 N_j L_j^k\subset L_j^{k-1},\qquad \sum_jN_j=0.
\]
\end{lemma}
\begin{proof}
Suppress $j$. At the $k$th internal vertex the moment equations are
\[
 \begin{aligned}
 \mathsf p_k\mathsf q_k&=\mathsf q_{k-1}\mathsf p_{k-1},\\
 2\theta_k\mathbf1&=\mathsf q_{k-1}\mathsf q_{k-1}^*
 -\mathsf p_{k-1}^*\mathsf p_{k-1}
 +\mathsf p_k\mathsf p_k^*-\mathsf q_k^*\mathsf q_k ,
 \end{aligned}
\]
where the terms with index $0$ vanish. At $k=1$ we have
$\mathsf q_1^*\mathsf q_1\geq-2\theta_1\mathbf1>0$. If
$\mathsf q_{k-1}$ is injective and $\mathsf q_k u=0$, the first
equation gives $\mathsf p_{k-1}u=0$. Pairing the second with $u$ gives
\[
 2\theta_k\|u\|^2=\|\mathsf q_{k-1}^*u\|^2+\|\mathsf p_k^*u\|^2\geq0.
\]
Thus $u=0$, proving injectivity by induction.

Put $T_k=\mathsf q_{r-1}\cdots\mathsf q_k$ and $T_r=\mathbf1$.
Then $\operatorname{im}T_k$ has dimension $k$ and contains
$\operatorname{im}T_{k-1}$ for $k\geq2$. The complex equations give
$NT_k=-T_{k-1}\mathsf p_{k-1}$ for $k\geq2$ and $NT_1=0$.
At the central vertex the complex equation is $-\sum_jN_j=0$.
\end{proof}

A \emph{full flag} in a complex vector space $V$ of dimension $r$ is a chain
\[
 0=L^0\subset L^1\subset\cdots\subset L^{r-1}\subset L^r=V,
 \qquad \dim_{\mathbb C} L^k=k.
\]
The \emph{full flag variety} $\operatorname{Flag}(V)$ is the closed
subvariety of $\prod_{k=1}^{r-1}\operatorname{Gr}(k,V)$ consisting of
these chains, where $\operatorname{Gr}(k,V)$ is the Grassmannian of
$k$-dimensional subspaces of $V$.

In a basis adapted to the flag, the trace annihilator of its upper
triangular stabilizer algebra consists of strictly upper triangular
matrices. Thus $N$ represents a cotangent vector at $L^\bullet$.
For negative internal levels, reducing one arm by
$\prod_{k<r}U(V_{j,k})$ at $(\theta_{j,\bullet},0)$ gives
$T^*\operatorname{Flag}(V)$ in complex structure $I$~\cite[Section~7,
(7.1) and Theorem~7.3]{Nakajima1994}.

After reducing all arms, the remaining group is $U(V)/U(1)=PU(r)$
acting diagonally. The trace identities already fix the traces at the
central vertex to $r\theta_0$ and $0$. Hence only the trace-free parts
of the central equations remain, giving the hyperk\"ahler quotient of
$\prod_{j=1}^n T^*\operatorname{Flag}(V)$ by $PU(r)$ at zero.
For $r=2$ these quotients are the hyperpolygon spaces of
Konno~\cite{Konno2002} studied by Harada-Proudfoot~\cite{HaradaProudfoot2005}.

We record the geometric consequences when the level is nonempty
and every point on it is stable. If a nonscalar unitary change of basis
fixes a representation, its eigenspaces give an orthogonal decomposition
into subrepresentations. Stability excludes such a decomposition, since
the values of $\theta$ on its summands add to zero. Thus the effective
action is free. At a central level, the three quaternionic translates of
the tangent space to a $G$-orbit are mutually orthogonal by
equivariance. They span the gradients of the moment-map components.
Freeness makes the joint differential surjective, and analytic slice
coordinates give a smooth real-analytic
hyperk\"ahler quotient~\cite{HKLR1987}. The level is closed in the
complete Euclidean space $E$, and thus the hyperk\"ahler metric $g_Q$
on the quotient by the compact group $G$ is complete.
Moreover, whenever nonempty, $\mathcal X_\theta$ is connected~\cite[Theorem~1]{Kuznetsov2007}.

\begin{lemma}[Dimension and dilation]
\label{lem:quiver-dimension-scaling}
For the full-flag quiver with $n$ arms and central space $\mathbb C^r$,
suppose that the joint level $(\theta,0)$ is nonempty and every
solution is $\theta$-stable. Then
\[
 \dim_{\mathbb R}\mathcal X_\theta=2\dim_{\mathbb C}\mathcal X_\theta
 =4\dim_{\mathbb H}\mathcal X_\theta=2(r-1)((n-2)r-2).
\]

Moreover, for $t>0$, scaling the arrows by
$S_t(\mathsf q,\mathsf p)=(\sqrt t\,\mathsf q,\sqrt t\,\mathsf p)$
induces a diffeomorphism $S_t\colon\mathcal X_\theta\to\mathcal X_{t\theta}$.
Writing $g_{Q,\theta}$ for the quiver metric on $\mathcal X_\theta$, we have
\[
 S_t^*g_{Q,t\theta}=t\,g_{Q,\theta}.
\]
The scaling preserves each subspace $L_j^k$ and sends $N_j$ to $tN_j$.
\end{lemma}
\begin{proof}
Each pair $(\mathsf q_{j,k},\mathsf p_{j,k})$ contributes $2k(k+1)$
complex dimensions to $E$, or $k(k+1)$ quaternionic dimensions. Thus
\[
 \dim_{\mathbb H}E=n\sum_{k=1}^{r-1}k(k+1),\qquad
 \dim_{\mathbb R}G=r^2-1+n\sum_{k=1}^{r-1}k^2.
\]
The moment equations impose $3\dim_{\mathbb R}G$ independent real
conditions, and the $G$-orbits have real dimension $\dim_{\mathbb R}G$.
Hence
\[
 \dim_{\mathbb R}\mathcal X_\theta
 =4(\dim_{\mathbb H}E-\dim_{\mathbb R}G)=2(r-1)((n-2)r-2).
\]

The moment maps and the endomorphisms $N_j$ are quadratic in the
arrows. Scaling each forward map by $\sqrt t$ preserves the images
of all compositions. Euclidean scaling by $\sqrt t$ scales the
metric by $t$ and preserves horizontal spaces.
\end{proof}

\subsection{Strongly parabolic Higgs bundles with full flags}
\label{subsec:flags-and-residues}

We follow Mehta-Seshadri~\cite[Definition~1.5, p.~212]{MehtaSeshadri1980}
and Konno~\cite[Section~1, p.~254]{Konno1993} for the parabolic conventions.

Let $\Sigma=\mathbb{CP}^1$ and fix $n\geq3$ distinct points
$p_1,\ldots,p_n$ on $\Sigma$. Write $D=p_1+\cdots+p_n$ for the marked
divisor and $\Sigma_0=\Sigma\setminus\{p_1,\ldots,p_n\}$ for the
punctured sphere. Let $\mathcal E\to\Sigma$ be a holomorphic bundle
of rank $r\geq2$ with trivial determinant.

\begin{definition}[Parabolic Higgs bundle]
\label{def:strongly-parabolic-higgs}
A parabolic structure on $\mathcal E$ consists of a flag in each
marked fibre $\mathcal E_{p_j}$ and a real weight on each successive
quotient. We consider only full flags
\[
 0=F_j^0\subset F_j^1\subset\cdots\subset F_j^r=\mathcal E_{p_j},
 \qquad \dim_{\mathbb C}F_j^k=k.
\]
At each $p_j$ we list the weights in increasing order and normalize
their sum to zero.
\begin{equation}
 \alpha_{j,1}<\cdots<\alpha_{j,r},\qquad
 \sum_{\ell=1}^r\alpha_{j,\ell}=0.
 \label{eq:full-flag-weights}
\end{equation}
Since the weights decrease along an ascending flag, $F_j^1$ carries
the largest weight $\alpha_{j,r}$ and $F_j^k/F_j^{k-1}$ carries
$\alpha_{j,r-k+1}$. We require $0<\alpha_{j,r}-\alpha_{j,1}<1$.
The sum condition gives the determinant weight zero at each puncture.
Subtracting the local mean shifts every parabolic slope by the same
amount, so it preserves stability.

A logarithmic $\mathrm{SL}(r,\mathbb C)$-Higgs field on $\mathcal E$
is a holomorphic section
\begin{equation}\label{eq:logarithmic-higgs-field}
 \Phi\in H^0\bigl(\Sigma,\operatorname{End}_0(\mathcal E)\otimes K_\Sigma(D)\bigr),
\end{equation}
where $\operatorname{End}_0(\mathcal E)$ is the bundle of trace-free
endomorphisms of $\mathcal E$ and $K_\Sigma(D)$ is the canonical bundle
twisted by $D$. Equivalently, $\Phi$ is an $\operatorname{End}_0(\mathcal E)$-valued
meromorphic one-form on $\Sigma$ with at most simple poles at the marked
points and no other poles.
In a local holomorphic frame and a coordinate $\zeta$ vanishing at $p_j$, we have
\[
 \Phi=(\Phi_j+O(\zeta))\frac{d\zeta}{\zeta},
 \qquad
 \Phi_j=\operatorname{Res}_{p_j}\Phi\in\operatorname{End}_0(\mathcal E_{p_j}).
\]
The field $\Phi$ is strongly parabolic if
$\Phi_j(F_j^k)\subseteq F_j^{k-1}$ for every $j,k$.
\end{definition}

\begin{definition}[Parabolic degree and stability]
\label{def:parabolic-stability}
Let $\mathcal S\subset\mathcal E$ be a holomorphic subbundle of rank $d$.
The induced flag at $p_j$ consists of the spaces
$\mathcal S_{p_j}\cap F_j^k$ with repetitions omitted. Define its
set of weight indices by
\[
 S_j=\bigl\{r-k+1\mid 1\leq k\leq r,\ 
 \dim(\mathcal S_{p_j}\cap F_j^k)>\dim(\mathcal S_{p_j}\cap F_j^{k-1})\bigr\}.
\]
Each nonzero successive quotient embeds into the line $F_j^k/F_j^{k-1}$
and inherits its weight $\alpha_{j,r-k+1}$. Thus the dimension
increases by one at each jump, giving $|S_j|=d$.
The parabolic degree of $\mathcal S$ is
\[
 \operatorname{pardeg}_{\alpha}(\mathcal S)
   =\deg\mathcal S+\sum_{j=1}^n\sum_{\ell\in S_j}\alpha_{j,\ell}.
\]

With our trace-free weights and trivial determinant, the parabolic
degree of the full bundle is zero.
A parabolic Higgs bundle is stable precisely when every nonzero
proper holomorphic subbundle $\mathcal S\subset\mathcal E$ preserved
by $\Phi$ has negative parabolic degree. Here invariance means
$\Phi(\mathcal S)\subset\mathcal S\otimes K_\Sigma(D)$.
\end{definition}

\begin{definition}[Generic weights]
\label{def:generic-weights}
Trace-free weights are \emph{generic} if, for every $0<d<r$,
\begin{equation}
 \sum_{j=1}^n\sum_{\ell\in S_j}\alpha_{j,\ell}\ne0
 \quad\text{whenever }S_j\subset\{1,\ldots,r\},\quad
 |S_j|=d\quad(1\leq j\leq n).
 \label{eq:generic-weights}
\end{equation}
\end{definition}

Now take the trivial holomorphic bundle $\mathcal E=\Sigma\times V$
with fibre $V=\mathbb C^r$. Its sheaf of sections is $\mathcal O_\Sigma\otimes V$.
Identify each fibre with $V$ and choose an affine coordinate $z$ in
which all the $p_j$ are finite. Given full flags $F_j^\bullet$ in $V$
and trace-free endomorphisms $\Phi_j$ of $V$ satisfying
\[
 \Phi_j(F_j^k)\subseteq F_j^{k-1},\qquad
 \sum_{j=1}^n\Phi_j=0,
\]
the strongly parabolic Higgs field with these residues is given by
\begin{equation}
 \Phi=\sum_{j=1}^n\Phi_j\frac{dz}{z-p_j}.
 \label{eq:strongly-parabolic-residues}
\end{equation}
The sum condition is equivalent to regularity at infinity. Uniqueness
follows since every holomorphic matrix-valued one-form on $\mathbb{CP}^1$
vanishes. Changing the determinant-preserving trivialization acts
simultaneously on all flags and residues by an element of $\mathrm{SL}(V)$.

Put $\|\alpha\|_1=\sum_{j,\ell}|\alpha_{j,\ell}|$. If $\|\alpha\|_1<1$,
the parabolic correction cannot change the sign of a nonzero degree.
Thus~\eqref{eq:generic-weights} excludes all stability walls in this
range~\cite[Sections~2 and~5]{BodenHu1995}. For a subspace $W\subset V$,
the constant subbundle $\Sigma\times W$ has parabolic degree
\[
 w_\alpha(W)=\sum_{j=1}^n\sum_{k=1}^r\alpha_{j,r-k+1}
 \left(\dim(W\cap F_j^k)-\dim(W\cap F_j^{k-1})\right).
\]

\begin{lemma}[Stability for small weights]
\label{lem:small-weight-degree}
Suppose $\|\alpha\|_1<1$. A strongly parabolic Higgs bundle on
$\Sigma\times V$ with residues $\Phi_j$ is stable if and only if
\[
 w_\alpha(W)<0
 \quad\text{for every }0\ne W\subsetneq V
 \text{ with }\Phi_j(W)\subset W\text{ for all }j.
\]
Every semistable parabolic vector bundle of degree zero on $\Sigma$
with these weights has trivial underlying bundle.
\end{lemma}
\begin{proof}
By Birkhoff--Grothendieck, a subbundle of $\Sigma\times V$ is a sum
of line bundles of nonpositive degree. Negative degree gives negative
parabolic degree. In degree zero every summand is trivial and the
inclusion is constant, since all holomorphic functions on $\Sigma$
are constant. By~\eqref{eq:strongly-parabolic-residues}, invariance of
$\Sigma\times W$ under $\Phi$ is equivalent to invariance of $W$
under all $\Phi_j$.

A nontrivial degree-zero bundle has a positive-degree summand, whose
parabolic degree is at least $1-\|\alpha\|_1>0$. This violates
semistability of the parabolic vector bundle. For a Higgs bundle the
summand would also have to be $\Phi$-invariant to destabilize it.
See~\cite[proof of Theorem~4.2.1]{Yae2026}
and~\cite[Lemmas~2.3 and~2.5]{Wen2026}.
\end{proof}

\begin{definition}
Write $\mathcal M_{\mathrm{Higgs}}(\alpha)$ for the moduli space of stable
strongly parabolic $\mathrm{SL}(r,\mathbb C)$-Higgs bundles on
$(\Sigma,D)$ with full flags and parabolic weights $\alpha$. Following
\cite{HHM2025}, we denote by $\mathcal H_{\mathrm{Higgs}}(\alpha)$
the open subset of $\mathcal M_{\mathrm{Higgs}}(\alpha)$ consisting of
Higgs bundles whose underlying vector bundle is holomorphically trivial.
\end{definition}

On $\Sigma=\mathbb{CP}^1$, a degree-zero bundle $\mathcal E$ is
trivial precisely when
$H^0(\Sigma,\mathcal E\otimes\mathcal O_\Sigma(-1))=0$, by its
splitting into line bundles. Upper semicontinuity proves openness for
all weights.

\subsection{The quiver correspondence and metric normalization}
\label{subsec:quiver-stability}\label{subsec:dilation-normalization}

For ordered, trace-free parameters $\alpha$ satisfying
\eqref{eq:full-flag-weights}, take the moment-map levels
\begin{equation}
 \theta_{j,k}=\frac{\alpha_{j,r-k}-\alpha_{j,r-k+1}}2<0,
 \qquad \theta_0=-\frac12\sum_j\alpha_{j,1}.
 \label{eq:quiver-levels}
\end{equation}
The identity $2\sum_{k=1}^{r-1} k\theta_{j,k}=r\alpha_{j,1}$
gives the trace condition of Definition~\ref{def:quiver-variety}.
These levels are defined even when the weights need to be rescaled
to have width less than one.

\begin{proposition}[Quiver correspondence]
\label{prop:quiver-higgs}
Let $\alpha$ be generic and $\theta=\theta(\alpha)$ as
in~\eqref{eq:quiver-levels}. Every solution of $\mu_I=\theta$,
$\mu_{\mathbb C}=0$ is $\theta$-stable. If $\|\alpha\|_1<1$, there is a biholomorphism
\begin{equation}
 \mathcal H_{\mathrm{Higgs}}(\alpha)\longrightarrow
 (\mathcal X_\theta,I),\qquad
 [\Sigma\times V,F^\bullet,\Phi]\longmapsto
 [\mathsf q,\mathsf p],
 \label{eq:quiver-quotient}
\end{equation}
where, after identifying $V_{j,k}\cong F_j^k$,
\[
 \mathsf q_{j,k}\colon F_j^k\hookrightarrow F_j^{k+1},\qquad
 \mathsf p_{j,k}=-\Phi_j|_{F_j^{k+1}}\colon F_j^{k+1}\longrightarrow F_j^k .
\]
The right-hand side denotes the class of the stable complex orbit
under Lemma~\ref{lem:real-weight-stability}.
\end{proposition}
\begin{proof}
The flag inclusions and restrictions satisfy $\mu_{\mathbb C}=0$.
Indeed, $\mathsf p_{j,k}\mathsf q_{j,k}$ and
$\mathsf q_{j,k-1}\mathsf p_{j,k-1}$ both equal $-\Phi_j|_{F_j^k}$,
with the second product interpreted as zero at $k=1$. At the central
vertex the equation is $-\sum_j\Phi_j=0$. Changing the trivialization
or the identifications $V_{j,k}\cong F_j^k$ only changes the representative
of the complex orbit.

Conversely, on the joint level set, Lemma~\ref{lem:injective-arrows} gives
\[
 F_j^k=\operatorname{im}(\mathsf q_{j,r-1}\cdots\mathsf q_{j,k})
 \quad(1\leq k<r),\qquad
 \Phi_j=N_j=-\mathsf q_{j,r-1}\mathsf p_{j,r-1}.
\]
By the internal complex equations the composed inward arrows identify
each reverse arrow with the restriction of $-\Phi_j$. Thus the two
constructions are inverse on complex orbits.

To compare stability, take a nonzero proper subrepresentation $W_\bullet$.
Injectivity gives a nonzero central space $W$, preserved by each $\Phi_j$,
and $W_{j,k}\subseteq W\cap F_j^k$. For a given invariant $W$ the
intersections themselves form a subrepresentation. Writing
$d_{j,k}=\dim(W\cap F_j^k)$, summation by parts gives
\[
 w_\alpha(W)=\sum_j\left(\alpha_{j,1}\dim W+
 \sum_{k<r}(\alpha_{j,r-k+1}-\alpha_{j,r-k})d_{j,k}\right).
\]
Since $\theta_{j,k}<0$, the largest allowed internal spaces minimize
the stability expression. Hence
\begin{equation}
 \theta(W_\bullet)\geq
 \theta_0\dim W+\sum_j\sum_{k<r}\theta_{j,k}\dim(W\cap F_j^k)
 =-\tfrac12 w_\alpha(W).
 \label{eq:stability-dictionary}
\end{equation}
The minus sign accounts for the opposite sign conventions in the definitions of
quiver stability~\cite{HaradaWilkin2011} and parabolic stability~\cite{Konno1993}.
If $W=V$, at least one internal inclusion is strict, so
$\theta(W_\bullet)>-\frac12w_\alpha(V)=0$.

For $0\ne W\subsetneq V$, the trace calculation in
Lemma~\ref{lem:real-weight-stability} applied to the intersections on
the joint level gives $-\frac12 w_\alpha(W)\geq0$. Genericity
excludes equality. This proves $\theta$-stability on the entire joint
level without any smallness assumption. For $\|\alpha\|_1<1$,
Lemma~\ref{lem:small-weight-degree} now gives Higgs stability.
Conversely, Higgs stability gives $w_\alpha(W)<0$ by the same lemma, hence
$\theta(W_\bullet)>0$ by~\eqref{eq:stability-dictionary}.
Lemma~\ref{lem:real-weight-stability} identifies each of these stable
complex orbits with a unique $G$-orbit on the joint level.

The map~\eqref{eq:quiver-quotient} is holomorphic by local holomorphic
choices of frames adapted to the flags. Its inverse is holomorphic because
the residues are polynomial in the arrows and the products defining the
flags have constant rank.
\end{proof}

In rank two the correspondence with hyperpolygon spaces and its
symplectic form are described in~\cite{GodinhoMandini2013,BFGM2015}.
In arbitrary rank, Wen~\cite[Theorem~3.8]{Wen2026} proves the algebraic
isomorphism for sufficiently small rational weights.
Yae~\cite[Theorems~4.2.1 and~4.3.1]{Yae2026} treats real weights under
a different bound, with $x=\mathsf q$, $y=-\mathsf p$ and
$\widetilde\beta_v=-2\theta_v$ in our notation.

For generic parameters $\alpha$ and $0<t\|\alpha\|_1<1$ we have
$\theta(t\alpha)=t\theta(\alpha)$. Composing the dilation $S_t$ of
Lemma~\ref{lem:quiver-dimension-scaling} with the inverse of
\eqref{eq:quiver-quotient} at weights $t\alpha$ gives the biholomorphism
\begin{equation}\label{eq:scaling-map}
 \Gamma_t\colon\mathcal X_\theta\longrightarrow\mathcal H_{\mathrm{Higgs}}(t\alpha),
 \qquad [\mathsf q,\mathsf p]\longmapsto
 [\Sigma\times V,F^\bullet,t\Phi].
\end{equation}
The flags are unchanged, and the residues and weights scale by $t$.
Since $S_t^*g_{Q,t\theta}=t\,g_{Q,\theta}$, we compare $g_Q$ with
$\widehat g_{t,\underline{p}}=t^{-1}\Gamma_t^*g_t^{\mathrm{Hit}}$.

At a Hitchin solution with unitary connection $\nabla$, choose a tangent
representative $(\dot\nabla,\dot\Phi)$ orthogonal to the unitary gauge
orbit. With $\xi=(\dot\nabla)^{0,1}$ and $\varphi=\dot\Phi$, our
normalization is
\begin{equation}\label{eq:hitchin-l2-normalization}
 g^{\mathrm{Hit}}((\xi,\varphi),(\xi,\varphi))
   =\frac{i}{2\pi}\int_{\Sigma_0}\operatorname{tr}
        (\xi^*\wedge\xi+\varphi\wedge\varphi^*).
\end{equation}
Here $*$ takes the adjoint with respect to the harmonic metric and
conjugates the one-form part. In the notation $\widehat g_{t,\underline{p}}$
of~\eqref{eq:semiclassical-expansion} we suppress the second subscript
whenever the configuration $\underline{p}$ is fixed.

In rank two write the model weights at \(p_j\) as
\((-\alpha_{j,2},\alpha_{j,2})\), with \(\alpha_{j,2}>0\). After scaling, the line
\(F_j^1\) has weight \(t\alpha_{j,2}\). In hyperpolygon coordinates we have
\begin{equation}\label{eq:rank-two-conventions}
 v_j=\mathsf q_{j,1},\qquad w_j=i\mathsf p_{j,1},\qquad
 \Phi_j=i v_jw_j,\qquad
 \tfrac12(\lVert v_j\rVert^2-\lVert w_j\rVert^2)=\alpha_{j,2}.
\end{equation}
This unitary change of variables pulls back
$\sum_j\operatorname{tr}(dv_j\wedge dw_j)$ to $\Omega_{I,E}$.
At these levels the Euclidean metric of~\cite[Sections~3.1--3.2]{HHM2025}
therefore induces the hyperpolygon metric $g^{\mathrm{HP}}=g_Q$.

\section{Twistor lines of the quiver variety}
\label{sec:model-twistor}

We will describe the twistor line of a quiver representation first on
each arm and then in local coordinates on the full quotient
$\mathcal X_\theta$.

\subsection{The twistor space of \texorpdfstring{$T^*\operatorname{Flag}(V)$}{T*Flag(V)}}
\label{subsec:resolved-one-arm}
We first recall the twistor construction for an arbitrary hyperk\"ahler
manifold $M$. Let $(I_\lambda)_{\lambda\in\mathbb{CP}^1}$ be its sphere
of complex structures, with $I_0=I$. The twistor space $Z\to\mathbb{CP}^1$ is the
smooth product $M\times\mathbb{CP}^1$ with complex structure
$I_\lambda\oplus i$ at $(x,\lambda)$. We use the coordinate $\lambda$
on $\mathbb{CP}^1\setminus\{\infty\}$ and $\mu$ on
$\mathbb{CP}^1\setminus\{0\}$, with $\mu=\lambda^{-1}$ on
$\mathbb C^*$. For fixed $x\in M$ the holomorphic section
$s_x(\lambda)=(x,\lambda)$ is the \emph{twistor line} through $x$.
These lines and the fibrewise $\mathcal O(2)$-valued holomorphic
symplectic form determine the metric~\cite[Section~3(F)]{HKLR1987}.

We now apply this construction to the hyperk\"ahler quotient associated
with a single arm of the quiver. Suppressing the arm index, we take $M$
to be the quotient by $\prod_{k=1}^{r-1}U(V_k)$ at the internal vertices,
leaving the central space $V_r=V$ fixed. By
Section~\ref{subsec:quiver-reduction}, $(M,I)\cong
T^*\operatorname{Flag}(V)$. Write $\Lambda=\operatorname{diag}
(\alpha_1,\ldots,\alpha_r)$, so that
$2\theta_k=\alpha_{r-k}-\alpha_{r-k+1}<0$.

On the flat space of arrows put
$j(\mathsf q,\mathsf p)=(\mathsf p^*,-\mathsf q^*)$.
With the factor $i$ in~\eqref{eq:flat-quiver-forms}, we have
$J=Ij$ and $K=-j$. Since $j$ is antilinear and $j^2=-1$,
\[
 I_\lambda
 =\frac{(1-|\lambda|^2)I+2\operatorname{Re}(\lambda)J
                      +2\operatorname{Im}(\lambda)K}{1+|\lambda|^2}
 =(1+\lambda j)^{-1}I(1+\lambda j).
\]
Thus $1+\lambda j$ gives complex coordinates in the fibre.
Applied to a representative
$(\mathsf q,\mathsf p)$ on the joint level, it gives
\begin{equation}
 \begin{gathered}
 Q_k^+(\lambda)=\mathsf q_k+\lambda\mathsf p_k^*,\qquad
 P_k^+(\lambda)=\mathsf p_k-\lambda\mathsf q_k^*,\\
 P_k^+Q_k^+-Q_{k-1}^+P_{k-1}^+=2\lambda\theta_k\mathbf1_{V_k},
 \qquad 1\leq k<r,
 \end{gathered}
 \label{eq:one-arm-twistor-equations}
\end{equation}
with $Q_0^+P_0^+=0$~\cite[Section~4]{DancerKirwanSwann2014}.
Indeed the constant and quadratic terms of the difference vanish by the
complex moment equation and its adjoint. The coefficient of $\lambda$
is twice the real moment map at $V_k$.

\begin{lemma}[One-arm quotient]
\label{lem:resolved-orbit-coordinates}
All $Q_k^+$ in~\eqref{eq:one-arm-twistor-equations} are injective.
For $L^0=0$, $L^r=V$, put
\[
 R^+=-Q_{r-1}^+P_{r-1}^++\lambda\alpha_1\mathbf1_V,\qquad
 L^k=\operatorname{im}(Q_{r-1}^+\cdots Q_k^+)\quad(1\leq k<r).
\]
The fibre over $\lambda$ consists of the pairs
$(R^+,L^\bullet)\in\mathfrak{sl}(V)\times\operatorname{Flag}(V)$ satisfying
\begin{equation}
 (R^+-\lambda\alpha_{r-k+1}\mathbf1_V)L^k\subset L^{k-1}
 \qquad(1\leq k\leq r).
 \label{eq:resolved-orbit-family}
\end{equation}
At $\lambda=0$ this gives $T^*\operatorname{Flag}(V)$. For
$\lambda\ne0$ the map $(R^+,L^\bullet)\mapsto R^+$ identifies the fibre
with the adjoint orbit of $\lambda\Lambda$ in $\mathfrak{sl}(V)$.
\end{lemma}
\begin{proof}
At $\lambda=0$ injectivity follows from the internal moment equations
as in Lemma~\ref{lem:injective-arrows}. For $\lambda\ne0$ the eigenvalues
of $P_k^+Q_k^+$ are
\[
 2\lambda\sum_{a=m}^k\theta_a,\qquad 1\leq m\leq k.
\]
For $k=1$ the formula follows directly from~\eqref{eq:one-arm-twistor-equations}.
For $k>1$, $Q_{k-1}^+P_{k-1}^+$ has the eigenvalues of $P_{k-1}^+Q_{k-1}^+$
and one additional zero, by the determinant identity for rectangular
products. Adding $2\lambda\theta_k\mathbf1$ proves the formula by
induction. Since $\sum_{a=m}^k\theta_a<0$, each $P_k^+Q_k^+$ is
invertible and $Q_k^+$ is injective. The complex level is generic in type $A_{r-1}$, since
every interval sum is nonzero. Thus the quotient at real level
$(1-|\lambda|^2)\theta$ is the complex orbit space
by~\cite[Remark~3.3(3)]{Nakajima1994}.

Identify $V_k$ with $L^k$ by the forward arrows, so that $Q_k^+$ is
inclusion. Starting at $k=r-1$ and using
\eqref{eq:one-arm-twistor-equations} successively gives
\[
 R^+|_{L^{k+1}}=\lambda\alpha_{r-k}\mathbf1-Q_k^+P_k^+
 \qquad(0\leq k<r).
\]
This proves the flag condition and $\operatorname{tr}R^+=0$.
Conversely, the condition defines
$P_k^+=(-R^++\lambda\alpha_{r-k}\mathbf1)|_{L^{k+1}}$ with image in $L^k$.
Subtracting the formulas for consecutive $k$ recovers the complex
moment equations. Changing the identifications $V_k\simeq L^k$ amounts
to an internal complex gauge transformation.

At zero the trace pairing identifies the lowering endomorphisms with
the cotangent fibres~\cite[Theorem~7.3]{Nakajima1994}. For $\lambda\ne0$
the eigenvalues are distinct, and $L^k$ is the sum of the eigenspaces
for $\lambda\alpha_r,\ldots,\lambda\alpha_{r-k+1}$. This gives the
claimed orbit description. Compare also~\cite[Theorem~6.1 and
Section~6.1.1]{MirkovicVybornov2022}.
\end{proof}

For fixed $\lambda$, restrict
$i\sum_{k=1}^{r-1}\operatorname{tr}(dQ_k^+\wedge dP_k^+)$ to the complex
moment level in~\eqref{eq:one-arm-twistor-equations}. By the moment
map identity, its contraction with every internal gauge direction
vanishes there. The form is invariant and thus descends to a holomorphic
symplectic form $\Omega_+$ on the quotient fibre. For $\lambda\ne0$,
\begin{equation}
 \Omega_+=-i\kappa_{R^+},\qquad
 \kappa_{R^+}([u,R^+],[v,R^+])=\operatorname{tr}(R^+[u,v]).
 \label{eq:orbit-relative-symplectic}
\end{equation}
Indeed, for $u\in\mathfrak{sl}(V)$ the residual right action has
terminal variation $(-uQ_{r-1}^+,P_{r-1}^+u)$ and induces $[R^+,u]$.
Pairing the variations for $u,v$ gives
$i\operatorname{tr}(Q_{r-1}^+P_{r-1}^+[u,v])=-i\operatorname{tr}(R^+[u,v])$.
These variations span the tangent space to the orbit.

The arrow coordinates are sections of $\mathcal O(1)$ along the line.
On $\mathbb C^*$ the change of trivialization gives
\[
 Q_k^-(\mu)=\lambda^{-1}Q_k^+(\lambda)=\mathsf p_k^*+\mu\mathsf q_k,\qquad
 P_k^-(\mu)=\lambda^{-1}P_k^+(\lambda)=-\mathsf q_k^*+\mu\mathsf p_k.
\]
At $\mu=0$, $P_k^-=-\mathsf q_k^*$ is surjective by injectivity
of $\mathsf q_k$. For $\mu\ne0$ surjectivity follows from invertibility
of $P_k^+Q_k^+$. Set $K^0=0$, $K^r=V$ and
\[
 R^-=-Q_{r-1}^- P_{r-1}^-+\mu\alpha_1\mathbf1_V,\qquad
 K^k=\ker(P_{r-k}^-\cdots P_{r-1}^-)\quad(1\leq k<r).
\]
Then $\dim K^k=k$ and $(R^--\mu\alpha_k\mathbf1_V)K^k\subset K^{k-1}$.
Indeed, for $1\leq k<r$, the product
$P_{r-k+1}^-\cdots P_{r-1}^-$ (the identity for $k=1$)
sends $K^k$ into $\ker P_{r-k}^-$.
Moving $R^-$ through this product by the moment equations gives scalar
action $\mu\alpha_k$ on $K^k/K^{k-1}$, with the last scalar fixed by
the trace. Conversely take $V_k=V/K^{r-k}$ and let $P_k^-$ be
the quotient map. The flag condition makes $-R^-+\mu\alpha_{r-k}\mathbf1$
a well-defined map $Q_k^-$ from $V/K^{r-k}$ to $V/K^{r-k-1}$.

For $\lambda\in\mathbb C^*$, $K^k$ is the sum of the eigenspaces of $R^+$ for
$\lambda\alpha_1,\ldots,\lambda\alpha_k$. Substituting
$(Q^-,P^-)=\lambda^{-1}(Q^+,P^+)$ in $R^-$ and in the two-form
at fixed $\lambda$ gives
\begin{equation}
 (\lambda,R^+,L^\bullet)\longmapsto(\lambda^{-1},\lambda^{-2}R^+,K^\bullet(R^+)),
 \qquad \Omega_-=\lambda^{-2}\Omega_+.
 \label{eq:resolved-orbit-gluing}
\end{equation}

Following~\cite{HKLR1987}, we write $\tau$
for the real structure on $Z$, the antiholomorphic involution
\[
 \tau(x,\lambda)=(x,a(\lambda)),\qquad a(\lambda)=-1/\bar\lambda.
\]
Each twistor line $s_x$ is real in the sense that $\tau\circ s_x=s_x\circ a$.

The transition~\eqref{eq:resolved-orbit-gluing} describes the same point
of $Z$ in both charts. The involution $\tau$ maps the fibre over
$\lambda$ to the fibre over $a(\lambda)$, whose coordinate in the
chart at infinity is $\mu=-\bar\lambda$. By~\eqref{eq:one-arm-twistor-equations},
\[
 Q_k^-(-\bar\lambda)=P_k^+(\lambda)^*,\qquad
 P_k^-(-\bar\lambda)=-Q_k^+(\lambda)^*.
\]
Since the kernel of an adjoint is the orthogonal complement of the
image, the real structure in the orbit coordinates is
\begin{equation}
 \tau\colon(\lambda,R^+,L^\bullet)\longmapsto
 (-\bar\lambda,-(R^+)^*,K^\bullet),\qquad K^k=(L^{r-k})^\perp.
 \label{eq:model-real-involution}
\end{equation}

Write $(R^+,L_x^\bullet)$ and $(R^-,K_x^\bullet)$ for the coordinates
of $s_x$ in the two charts. In Section~\ref{sec:deformation} we will
use $tR^+(\lambda)$ as the residue at the puncture corresponding to this arm.

\begin{proposition}[Twistor lines of the one-arm quotient]
\label{prop:one-arm-lines}
Let $(\mathsf q,\mathsf p)$ represent $x\in M$ on the joint level
of the internal moment maps. The matrix polynomial
\[
 R^+(\lambda)=N+\lambda H-\lambda^2N^*
\]
determines the twistor line $s_x$, including its flags at zero and
infinity. Here
\[
 N=-\mathsf q_{r-1}\mathsf p_{r-1},\qquad
 H=\mathsf q_{r-1}\mathsf q_{r-1}^*
     -\mathsf p_{r-1}^*\mathsf p_{r-1}+\alpha_1\mathbf1_V.
\]
The matrices $R^+$ and $R^-$ represent a single
section of $\mathfrak{sl}(V)\otimes\mathcal O(2)$ with
\[
 R^-(1/\lambda)=\lambda^{-2}R^+(\lambda),\qquad
 R^-(-\bar\lambda)=-R^+(\lambda)^*.
\]
\end{proposition}

\begin{proof}
Expanding $-Q_{r-1}^+P_{r-1}^++\lambda\alpha_1\mathbf1_V$ by
\eqref{eq:one-arm-twistor-equations} gives the stated $R^+$ with $H=H^*$.
At $[1:\lambda]$ the trace-free product of
Dancer-Kirwan-Swann~\cite[(4.4), (4.6)]{DancerKirwanSwann2014}
is $-R^+(\lambda)$ and their exterior products give the Pl\"ucker
coordinates of $L_x^\bullet(\lambda)$. The two identities for $R^-$
follow from~\eqref{eq:resolved-orbit-gluing} and~\eqref{eq:model-real-involution},
respectively. In the chart at zero the reality condition reads
\[
 R^+(-1/\bar\lambda)=-R^+(\lambda)^*/\bar\lambda^2
 \qquad(\lambda\ne0).
\]
For $\lambda\ne0$ the eigenvalues $\lambda\alpha_i$ are distinct.
By Lemma~\ref{lem:resolved-orbit-coordinates}, the eigenspaces in
decreasing order of $\alpha_i$ give $L_x^\bullet(\lambda)$ and in
increasing order give $K_x^\bullet(1/\lambda)$. The image and kernel
formulas above extend the flags holomorphically to $\lambda=0$ and
$\mu=0$, respectively. Their limits are thus determined by the
polynomial $R^+$, even when $R^+(0)$ alone does not determine the flag.
\end{proof}

We recover the metric from the meromorphic twistor form,
see~\cite[Section~3(F)]{HKLR1987}. On a single arm,
the Kirillov form scales linearly under $R^+=\lambda A$, so
\eqref{eq:orbit-relative-symplectic} gives
\begin{equation}
 \varpi_Q=\lambda^{-1}\Omega_+=-i\kappa_A,\qquad
 A=R^+/\lambda\quad(\lambda\ne0).
 \label{eq:quiver-meromorphic-form}
\end{equation}
We use the same notation $\Omega_+,\varpi_Q$ after reduction at the
central vertex, where $\varpi_Q$ is induced by $-i\sum_j\kappa_{A_j}$.
Write $\omega_{I,Q},\Omega_{I,Q}$ for the reductions of
$\omega_{I,E},\Omega_{I,E}$ on $\mathcal X_\theta$.

Let $\operatorname{ev}_\lambda(x)=s_x(\lambda)$ denote evaluation along
the twistor lines. Substituting~\eqref{eq:one-arm-twistor-equations}
into~\eqref{eq:flat-quiver-forms} at fixed $\lambda$ gives, after reduction,
\[
 \operatorname{ev}_\lambda^*\Omega_+
 =\Omega_{I,Q}-2\lambda\omega_{I,Q}-\lambda^2\overline{\Omega_{I,Q}}.
\]
Indeed, the mixed term on the flat space is
$-i\lambda\sum_e\operatorname{tr}(d\mathsf q_e\wedge d\mathsf q_e^*
+d\mathsf p_e\wedge d\mathsf p_e^*)$.
For $k\in\mathbb Z$, the operator $[\lambda^k]$ extracts the coefficient
of $\lambda^k$ in the Laurent expansion about $\lambda=0$.
After division by $\lambda$, the constant term is
$[\lambda^0](\operatorname{ev}_\lambda^*\varpi_Q)=-2\omega_{I,Q}$. Hence
\[
 g_Q(u,v)=-\tfrac12[\lambda^0]
 (\operatorname{ev}_\lambda^*\varpi_Q)(u,Iv).
\]

\subsection{Holomorphic slices and transition maps}
\label{subsec:holomorphic-slices}
Near a model twistor line we need holomorphic coordinates on the
full quotient, both at zero and at infinity. A slice selects one
representative of each nearby complex gauge orbit at a fixed value
of the complex moment map. We follow~\cite[Section~3.1]{CollierWentworth2019}
and~\cite[Section~4.1 and Lemma~5.1]{ChatzimarkouDimakis2026}.

For generic $\alpha$, fix $x\in\mathcal X_\theta$ with $\theta=\theta(\alpha)$
and choose a representative
$y=(\mathsf q,\mathsf p)\in\mu_I^{-1}(\theta)\cap
\mu_{\mathbb C}^{-1}(0)$ locally real analytically in $x$.
The effective action is free at $y$ by Proposition~\ref{prop:quiver-higgs}.
For $\varrho>1$ let $U_+=\{|\lambda|<\varrho\}$ and
$U_-=\{|\mu|<\varrho\}$ be the discs about zero and infinity in
$\mathbb{CP}^1$. The model line has representatives
\begin{equation}
 x_+(\lambda)=y+\lambda jy,\qquad
 x_-(\mu)=jy+\mu y,\qquad
 jy=(\mathsf p^*,-\mathsf q^*).
 \label{eq:model-twistor-line}
\end{equation}
The formulas for the moment maps give
\[
 \begin{aligned}
 \mu_I(x_+(\lambda))&=(1-|\lambda|^2)\theta,&
 \mu_{\mathbb C}(x_+(\lambda))&=-2\lambda\theta,\\
 \mu_I(x_-(\mu))&=(|\mu|^2-1)\theta,&
 \mu_{\mathbb C}(x_-(\mu))&=-2\mu\theta.
 \end{aligned}
\]
For local coordinates at these representatives it suffices to impose
the complex equations and divide by $G_{\mathbb C}$.

Identify $\mathfrak g$ with the tuples in $\bigoplus_v\mathfrak u(V_v)$
satisfying $\sum_v\operatorname{tr}\xi_v=0$. The inner product
$\langle\xi,\eta\rangle=-\sum_v\operatorname{tr}(\xi_v\eta_v)$
extends complex bilinearly to identify $\mathfrak g_{\mathbb C}^*$
with $\mathfrak g_{\mathbb C}$. We use Hermitian adjoints for operators
between complex inner product spaces. Let
$D_x\colon\mathfrak g_{\mathbb C}\to E$ be the infinitesimal action at $y$,
\[
 D_x(\xi)_e=(\mathsf q_e\xi_{\mathrm{s}(e)}-\xi_{\mathrm{t}(e)}\mathsf q_e,
             \mathsf p_e\xi_{\mathrm{t}(e)}-\xi_{\mathrm{s}(e)}\mathsf p_e).
\]
Let $J_x$ be the infinitesimal action at $jy$. Since $G$ commutes with
$j$, for $a,b\in\mathfrak g$ we have
\[
 J_x(a+ib)=jD_xa+i\,jD_xb.
\]
This is the complex-linear extension of $jD_x|_{\mathfrak g}$.

The values $\theta$ and $0$ are fixed under conjugation at each
vertex. By equivariance, both moment maps are constant along the
compact gauge orbit of $y$. The moment map identities therefore give
\[
 \omega_{I,E}(D_xa,D_xb)=\Omega_{I,E}(D_xa,D_xb)=0
 \qquad(a,b\in\mathfrak g).
\]
The first identity makes $\langle D_xa,D_xb\rangle_E$ real.
The second gives orthogonality of $D_x(\mathfrak g)$ and
$jD_x(\mathfrak g)$ since $\Omega_{I,E}(ju,v)=i\langle u,v\rangle_E$,
with the Hermitian pairing linear in the second argument.
As $j$ is an antilinear isometry and the action at $y$ is free,
\begin{equation}
 L_x:=D_x^*D_x=J_x^*J_x>0,\qquad D_x^*J_x=0.
 \label{eq:slice-operator-identities}
\end{equation}
The horizontal space and its orthogonal projector are
\begin{equation}
 H_x=\ker D_x^*\cap\ker J_x^*,\qquad
 \Pi_x=1-D_xL_x^{-1}D_x^*-J_xL_x^{-1}J_x^*.
 \label{eq:horizontal-projector}
\end{equation}
The images of $D_x$ and $J_x$ are isotropic for $\Omega_{I,E}$ and
pair trivially with $H_x$. Indeed, for $a\in\mathfrak g$,
\[
 \Omega_{I,E}(D_xa,v)=-i\langle J_xa,v\rangle_E,\qquad
 \Omega_{I,E}(J_xa,v)=i\langle D_xa,v\rangle_E.
\]
In particular $\Omega_{I,E}(D_xa,J_xb)=-i\langle a,L_xb\rangle_{\mathbb C}$
by complex bilinear extension to $a,b\in\mathfrak g_{\mathbb C}$.

\begin{lemma}[Holomorphic slices at zero and infinity]
\label{lem:holomorphic-slice}
On a sufficiently small ball $W\subset H_x$ about $0$, there are
unique holomorphic maps $\eta_\pm\colon W\to\mathfrak g_{\mathbb C}$
with $\eta_\pm(0)=0$ satisfying
\begin{equation}
 \begin{aligned}
 L_x\eta_+(h)&=\phantom{-}\mu_{\mathbb C}(h+J_x\eta_+(h)),\\
 L_x\eta_-(h)&=-\mu_{\mathbb C}(h+D_x\eta_-(h)).
 \end{aligned}
 \label{eq:model-slice}
\end{equation}
Both have zero derivative at $0$. The maps
\[
 \begin{aligned}
 \Psi_{+,x}(\lambda,h)&=x_+(\lambda)+h+J_x\eta_+(h)
       &&(\lambda\in U_+),\\
 \Psi_{-,x}(\mu,h)&=x_-(\mu)+h+D_x\eta_-(h)
       &&(\mu\in U_-)
 \end{aligned}
\]
satisfy $\mu_{\mathbb C}(\Psi_{+,x})=-2\lambda\theta$ and
$\mu_{\mathbb C}(\Psi_{-,x})=-2\mu\theta$.
In either disc these representatives give holomorphic coordinates $h$
in each fibre near the model line. The fibrewise symplectic form pulls back to
$\Omega_{I,E}|_{H_x}$. The maps depend real analytically on $x$.
The radius of $W$ can be chosen uniformly on compact sets in
$\mathcal X_\theta$.
\end{lemma}
\begin{proof}
The infinitesimal actions at $x_+(\lambda)$ and $x_-(\mu)$ are
$D_x+\lambda J_x$ and $J_x+\mu D_x$, respectively. Applying the moment
map identity for $i\mu_{\mathbb C}$ and $\Omega_{I,E}$ gives
\[
 d\mu_{\mathbb C}|_{x_+(\lambda)}=-J_x^*+\lambda D_x^*,\qquad
 d\mu_{\mathbb C}|_{x_-(\mu)}=D_x^*-\mu J_x^*.
\]
For $v=h+D_xa+J_xb$ with $h\in H_x$, these differentials take the
values $L_x(\lambda a-b)$ and $L_x(a-\mu b)$. Hence
\begin{equation}
 \begin{aligned}
 \ker d\mu_{\mathbb C}|_{x_+(\lambda)}
    &=H_x\oplus\operatorname{im}(D_x+\lambda J_x),\\
 \ker d\mu_{\mathbb C}|_{x_-(\mu)}
    &=H_x\oplus\operatorname{im}(J_x+\mu D_x).
 \end{aligned}
 \label{eq:model-direct-sum}
\end{equation}
We correct $h$ in $\operatorname{im}J_x$ over $U_+$ and in
$\operatorname{im}D_x$ over $U_-$. Since $\mu_{\mathbb C}$ is quadratic,
\[
 \begin{aligned}
 \mu_{\mathbb C}(x_+(\lambda)+h+J_x\eta)+2\lambda\theta
     &=-L_x\eta+\mu_{\mathbb C}(h+J_x\eta),\\
 \mu_{\mathbb C}(x_-(\mu)+h+D_x\eta)+2\mu\theta
     &=\phantom{-}L_x\eta+\mu_{\mathbb C}(h+D_x\eta).
 \end{aligned}
\]
Setting the right-hand sides equal to zero gives~\eqref{eq:model-slice}.
Their derivatives in $\eta$ at $(h,\eta)=(0,0)$ are $-L_x$ and $L_x$.
The holomorphic implicit function theorem gives both solutions, and
$d\mu_{\mathbb C}|_0=0$ gives $d\eta_\pm(0)=0$.

By~\eqref{eq:model-direct-sum}, for each base parameter the map
$(h,a)\mapsto\Psi_{\pm,x}\cdot\exp(a)$ is locally invertible onto
the complex moment level. The real equation selects one compact
orbit locally by the implicit function theorem in the imaginary gauge
directions. Indeed, at either model representative $z$ with infinitesimal
action $D_z$, the moment map identity gives
\[
 d\langle\mu_I,a\rangle_I|_z(iD_zb)
 =\omega_{I,E}(D_za,iD_zb)=g_E(D_za,D_zb)
 \qquad(a,b\in\mathfrak g).
\]
The Gram form is nonsingular by~\eqref{eq:slice-operator-identities}.

To see that no additional complex gauge identifications occur, suppose
that $g_m\in G_{\mathbb C}$ relates distinct slice points converging
to the same model representative, with convergent base parameters.
Normalize representatives of $g_m$ to have norm one. A subsequence
converges to a nonzero endomorphism of the limiting representation.
The complex infinitesimal action there is injective modulo common
scalars by~\eqref{eq:slice-operator-identities}. The limit is therefore
scalar, so the classes $g_m$ tend to the identity along the subsequence,
contradicting local invertibility. Applying the argument on the closed
discs and using a finite cover gives a common $W$. The implicit function
theorem with parameters gives real-analytic dependence on $x$ and
uniformity on compact sets.

Finally, the fibre derivatives are $1+J_xd\eta_+$ and $1+D_xd\eta_-$.
Isotropy and the vanishing mixed pairings above give the asserted
pullbacks.
\end{proof}

The real structure exchanges the slices by
\[
 j\Psi_{+,x}(\lambda,h)=\Psi_{-,x}(-\bar\lambda,jh).
\]
Indeed, $j$ preserves $H_x$ and exchanges the two correction spaces.
Since $\mu_{\mathbb C}(jv)=-\mu_{\mathbb C}(v)^*$,
uniqueness of the correction gives the identity.

On the annulus $\mathbb A_\varrho=U_+\cap U_-=
\{\lambda\in\mathbb C^*:\varrho^{-1}<|\lambda|<\varrho\}$, the same quotient
point has two slice coordinates.
Multiplication by $\lambda$ expresses the same arrows in the
trivialization at zero of $E\otimes\mathcal O(1)$. In particular,
$\lambda x_-(\lambda^{-1})=x_+(\lambda)$.

\begin{proposition}[Transition between the two slices]
\label{prop:transition-recursion}
For fixed $\lambda\in\mathbb A_\varrho$, the change from the slice
$\Psi_{-,x}$ to $\Psi_{+,x}$ sends $h$ to $T_\lambda(h)$, where
\[
 [\Psi_{+,x}(\lambda,T_\lambda(h))]
     =[\lambda\Psi_{-,x}(\lambda^{-1},h)].
\]
On a common ball $W'\subset W$ about $0$ there are unique maps
$T_\lambda\colon W'\to W$, $a_\lambda\colon W'\to\mathfrak g_{\mathbb C}$,
holomorphic in $(\lambda,h)$ and vanishing at $h=0$, such that
\begin{equation}
 \Psi_{+,x}(\lambda,T_\lambda(h))
 =\bigl(\lambda\Psi_{-,x}(\lambda^{-1},h)\bigr)\cdot\exp(a_\lambda(h)).
 \label{eq:model-transition}
\end{equation}
The gauge correction $a_\lambda$ satisfies $da_\lambda(0)=0$, and
$dT_\lambda(0)=\lambda\operatorname{id}_{H_x}$. Thus the normal
bundle of the model line is $\mathcal O(1)\otimes H_x$.
Moreover, $T_{\mu^{-1}}(\mu h)$ extends holomorphically to a
neighbourhood of $\{|\mu|\leq1\}\times\{0\}$.
\end{proposition}
\begin{proof}
Apply the inverse of $(v,b)\mapsto\Psi_{+,x}(\lambda,v)\cdot\exp(b)$
to $\lambda\Psi_{-,x}(\lambda^{-1},h)$, which lies on the required
complex level by homogeneity. Then $T_\lambda(h)=v$ and
$a_\lambda(h)=-b$. The inverse is holomorphic with parameters, and
compactness of $\overline{\mathbb A}_\varrho$ gives a common $W'$.
Differentiating~\eqref{eq:model-transition} at $h=0$ gives
\[
 dT_\lambda(0)u=\lambda u+(D_x+\lambda J_x)\,da_\lambda(0)u
 \qquad(u\in H_x).
\]
The two summands lie in the complementary spaces
of~\eqref{eq:model-direct-sum}. This proves both derivative identities.
The linearized transition $u\mapsto\lambda u$ is that of
$\mathcal O(1)\otimes H_x$.

For $v$ near $0$ in $H_x$, consider
$\Psi_{-,x}(\mu,0)+\mu(v+J_x\eta_+(v))$.
For $\lambda=\mu^{-1}\in\mathbb A_\varrho$, this equals $\mu\Psi_{+,x}(\mu^{-1},v)$ and hence lies
in $\mu_{\mathbb C}^{-1}(-2\mu\theta)$ by homogeneity. By holomorphicity
this holds throughout the disc. Its coordinate $f(\mu,v)$ in the slice
$\Psi_{-,x}$ is $T_{\mu^{-1}}^{-1}(v)$ for $\mu^{-1}\in\mathbb A_\varrho$. Since $f(0,v)=0$ and
$D_vf(\mu,0)=\mu\,\mathrm{id}$, the map $f(\mu,v)/\mu$ extends
holomorphically with derivative $\mathrm{id}$ at $v=0$.
Solving $f(\mu,v)/\mu=h$ for $v$ by the implicit function theorem
gives the desired extension.
\end{proof}

\section{Deformation of the model twistor lines}\label{sec:deformation}

Fix a point $x\in\mathcal X_\theta$ and distinct punctures
$p_1,\ldots,p_n$ on $\Sigma=\mathbb{CP}^1$. For small $t>0$ we will
construct a real holomorphic section through the parabolic Higgs bundle
\[
 \Gamma_t(x)=[\mathcal O_\Sigma^{\oplus r},F^\bullet,t\Phi_x]
 \qquad\text{with weights }t\alpha.
\]
The construction extends the rank-two argument of~\cite[Section~4]{HHM2025}.
It requires matching monodromies for each fixed $\lambda\ne0$ and
solving for a section holomorphic in the twistor parameter.
The proof that this section is a Hitchin twistor line will follow in
Section~\ref{sec:tameness}.

\subsection{Matching monodromies on the punctured sphere}
\label{subsec:fuchsian-monodromy-reality}

Let $\mathcal E$ be a parabolic bundle as in
Definition~\ref{def:strongly-parabolic-higgs}, with weights $t\alpha$.
A \emph{parabolic $\lambda$-connection} $\nabla_\lambda$ on $\mathcal E$ is a
$\mathbb C$-linear differential operator taking local holomorphic
sections $v$ of $\mathcal E$ to holomorphic sections of
$\mathcal E\otimes K_\Sigma(D)$ and satisfying
\[
 \nabla_\lambda(fv)=f\nabla_\lambda v+\lambda v\otimes df
\]
for every local holomorphic function $f$. In a holomorphic frame near
$p_j$ and a coordinate $\zeta$ centred at $p_j$ we write
$\nabla_\lambda=\lambda d+A(\zeta)\,d\zeta/\zeta$ with $A$ holomorphic.
We require $\nabla_\lambda$ to induce $\lambda d$ on the trivial determinant
bundle and its residue $\operatorname{Res}_{p_j}\nabla_\lambda=A(0)$ to satisfy
\[
 \bigl(\operatorname{Res}_{p_j}\nabla_\lambda
       -\lambda t\alpha_{j,r-k+1}\mathbf1\bigr)F_j^k
 \subset F_j^{k-1}\qquad\text{for all }j,k.
\]
Thus $\nabla_0$ is a strongly parabolic Higgs field. For $\lambda\ne0$,
$\lambda^{-1}\nabla_\lambda$ is a logarithmic connection on $\mathcal E$,
flat on $\Sigma_0$.
We test stability as in Definition~\ref{def:parabolic-stability} on
$\nabla_\lambda$-invariant holomorphic subbundles.

On the conjugate surface $\bar\Sigma$ we use the parameter $\mu$.
It has the same underlying marked points. In the coordinate $w=\bar z$
they have coordinates $\bar p_j$. The flags $G_j^\bullet$ on
$\bar\Sigma$ have weight $-t\alpha_{j,k}$ on $G_j^k/G_j^{k-1}$.
For $\mu=\lambda^{-1}$ we identify two connections when their
associated flat connections have conjugate monodromy representations
on the same punctured surface. This is the \emph{Deligne gluing}.
Gluing the two families of moduli spaces of stable parabolic connections
gives
\[
 \mathcal M_{\mathrm{DH}}^{\mathrm{par}}(t\alpha)
       \longrightarrow\mathbb{CP}^1.
\]
The fibres over $0$ and $\infty$ parametrize strongly parabolic Higgs
bundles on $\Sigma$ and $\bar\Sigma$, respectively.
See~\cite[Section~2.3]{HHM2025} for the rank-two case.
A tame solution $(\nabla_t,\Phi_t)$ of Hitchin's equations gives a real
holomorphic section, its \emph{Hitchin twistor line}, represented on
$\mathbb C^*$ by
\[
 \nabla_t+\lambda^{-1}\Phi_t+\lambda\Phi_t^*.
\]

Take an affine coordinate $z$ in which all $p_j$ are finite.
For $x=[\mathsf q,\mathsf p]$ let $Q^+,P^+$ be the arrows
of~\eqref{eq:one-arm-twistor-equations}. On the $j$th arm put
\begin{equation}\label{eq:deformation-model-residues}
 R_j^+(\lambda)=-Q_{j,r-1}^+P_{j,r-1}^++\lambda\alpha_{j,1}\mathbf1,
 \qquad A_j(\lambda)=R_j^+(\lambda)/\lambda\quad(\lambda\ne0).
\end{equation}
At infinity the model has $R_j^-(\mu)=\mu^2R_j^+(\mu^{-1})$
by~\eqref{eq:resolved-orbit-gluing}. Both tuples sum to zero.
Use the flags $F_j^k=L_j^k(\lambda)$ and $G_j^k=K_j^k(\mu)$ of
Section~\ref{subsec:resolved-one-arm}, with
$\dim F_j^k=\dim G_j^k=k$. We obtain the two logarithmic connections
\begin{equation}\label{eq:initial-lambda-connection}
 \nabla^+_{t,\lambda}=\lambda\partial
       +t\sum_{j=1}^nR_j^+(\lambda)\frac{dz}{z-p_j},
\end{equation}
\begin{equation}\label{eq:negative-lambda-connection}
 \nabla^-_{t,\mu}=\mu\bar\partial
       -t\sum_{j=1}^n R_j^-(\mu)\frac{dw}{w-\bar p_j},
 \qquad B_j(\mu)=R_j^-(\mu)/\mu\quad(\mu\ne0).
\end{equation}
The residues $tR_j^+$ and $-tR_j^-$ act on the respective $k$th graded
lines by $\lambda t\alpha_{j,r-k+1}$ and $-\mu t\alpha_{j,k}$.
At $\lambda=0$ we have $R_j^+(0)=\Phi_j$,
so $\nabla^+_{t,0}=t\Phi_x$ gives the stable endpoint $\Gamma_t(x)$
of~\eqref{eq:scaling-map}. The other endpoint has Higgs residues
$-tR_j^-(0)=t\Phi_j^*$. Stability persists in a neighbourhood of
each endpoint by openness~\cite[Sections~2.3--2.4]{HHM2025}.

For $\mu=\lambda^{-1}$ the quiver model gives $A_j=B_j$.
For $t>0$ these values need not give the same monodromies.
We therefore allow $A$ and $B$ to vary independently in the
two $\mathrm{SL}(r,\mathbb C)$-Fuchsian systems
\[
 \nabla_t^+(A)=d+t\sum_j A_j\frac{dz}{z-p_j},
 \qquad
 \nabla_t^-(B)=d-t\sum_j B_j\frac{dw}{w-\bar p_j}.
\]
In each system the tuple $C=A$ or $C=B$ satisfies
\begin{equation}\label{eq:residue-conditions}
 \sum_{j=1}^n C_j=0,\qquad
 \operatorname{Spec}(C_j)=\{\alpha_{j,1},\ldots,\alpha_{j,r}\}.
\end{equation}
In a fixed trivialization the residues determine the connection
since $H^0(\Sigma,K_\Sigma)=0$. Their ordered eigenspaces determine
the flags for $\lambda\ne0$. We use the right action
$\nabla\cdot g=g^{-1}\circ\nabla\circ g$ for changes of frame.
A change of global holomorphic frame conjugates all matrices by one
element of $\mathrm{SL}(V)$. We denote the resulting class by $[C]$.

The condition that the underlying holomorphic bundle be trivial is open
for all weights by the argument in Section~\ref{subsec:flags-and-residues}.
Gluing need not preserve this condition. We work where both
underlying bundles are trivial.

For completeness, this locus is dense in each fibre over $\mathbb C^*$
for sufficiently small $t>0$. Indeed a common invariant subspace of
dimension $0<d<r$ for the matrices $C_j$ would give, by taking traces
in~\eqref{eq:residue-conditions}, a choice of $d$ weights at each puncture with
\[
 \beta:=\sum_{j=1}^n\sum_{\ell\in I_j}\alpha_{j,\ell}=0,
 \qquad I_j\subset\{1,\ldots,r\},\quad |I_j|=d,
\]
contrary to~\eqref{eq:generic-weights}. Likewise, on any invariant
$d$-plane for the monodromy the determinant of the product relation
would give $e^{-2\pi it\beta}=1$ for some such choice of index sets.
For small positive $t$ the local exponents are nonresonant and $0<|t\beta|<1$ for every
one of the finitely many sums. Thus the monodromy is irreducible.
The monodromy tuples form a smooth connected variety by Kostov's
connectedness theorem~\cite{Kostov2004}. The prescribed nonresonant
exponents determine the logarithmic extension, so the corresponding
moduli fibre is smooth and connected. In either description the
nontrivial bundles form the analytic set
\[
 \dim H^0(\Sigma,\mathcal E\otimes\mathcal O_\Sigma(-1))\geq1
\]
or its analogue on $\bar\Sigma$, by the analytic semicontinuity
theorem for cohomology. The examples~\eqref{eq:initial-lambda-connection}
and~\eqref{eq:negative-lambda-connection} show that each such set
is proper. The intersection of the two open dense loci is dense.

Fix loops about the punctures based at $b\in\Sigma_0$, positive on
$\Sigma$ and with ordered product one. On $\bar\Sigma$ the same
loops have negative winding. Normalize the parallel frames to
$\mathbf1$ at $b$ and denote their monodromies by $M_j^+(t,A)$ and
$M_j^-(t,B)$. Our problem is to find $A$ for a given $B$ so that
\[
 M_j^+(t,A)=M_j^-(t,B)\qquad(1\leq j\leq n).
\]

First allow the $n-1$ independent matrices in either tuple to vary
freely in $\mathfrak{sl}(V)^{n-1}$ and set $C_n=-\sum_{j<n}C_j$.
Choose the logarithm near $\mathbf1$ with $\log\mathbf1=0$ and put
\begin{equation}\label{eq:deformation-monodromy-map}
 \begin{aligned}
 \phi_t^+(A)&=(\widehat A_j)_{j<n},&
 \widehat A_j&=-\frac{\log M_j^+(t,A)}{2\pi it},\\
 \phi_t^-(B)&=(\widehat B_j)_{j<n},&
 \widehat B_j&=-\frac{\log M_j^-(t,B)}{2\pi it}.
 \end{aligned}
\end{equation}
The sign in $\nabla_t^-$ compensates for the reversed winding.
Parallel transport gives
\[
 M_j^+(t,A)=\mathbf1-2\pi it A_j+O(t^2),\qquad
 M_j^-(t,B)=\mathbf1-2\pi it B_j+O(t^2).
\]
Thus both maps extend holomorphically to $t=0$, with
$\phi_0^+=\phi_0^-=\mathrm{id}$. At $t=0$ we use this extension
because the unscaled monodromies are all the identity.

The real structure $\tau$ exchanges the two descriptions by
\begin{equation}\label{eq:reflection-of-residues}
 \mu=-\bar\lambda,\qquad R_j^-=-(R_j^+)^*,\qquad
 G_j^k=(F_j^{r-k})^\perp .
\end{equation}
It covers $\lambda\mapsto-1/\bar\lambda$ and sends the logarithmic
residue $tR_j^+$ to its adjoint $-tR_j^-$ for real $t$. For $\lambda\in\mathbb C^*$ the reflected tuple satisfies
\[
 B_j=\frac{-(R_j^+)^*}{-\bar\lambda}=A_j^*.
\]
For a tuple of any length $m$ write
$\chi(C_1,\ldots,C_m)=(C_1^*,\ldots,C_m^*)$.
This operation descends to classes since $(g^{-1}C_jg)^*
=g^*C_j^*(g^*)^{-1}$ for every $j$.

\begin{lemma}[Matching monodromy and the real structure]
\label{lem:holomorphic-deligne-gluing}
Given $B$ satisfying~\eqref{eq:residue-conditions}, the equation
$\phi_t^+(A)=\phi_t^-(B)$ has a unique solution $A$ near $B$ for
small $|t|$. It depends holomorphically on $(t,B)$ and is given by
\begin{equation}\label{eq:deformation-reality-map}
 A=\psi_t(B),\qquad
 \psi_t=(\phi_t^+)^{-1}\circ\phi_t^-,\qquad \psi_0=\mathrm{id}.
\end{equation}
The tuple $A$ satisfies~\eqref{eq:residue-conditions}.
Fix $\lambda\in\mathbb C^*$ and set $\mu=\lambda^{-1}$.
For small $t>0$ and $A$ near $B$, the flat connections
$\nabla_t^+(A)$ and $\nabla_t^-(B)$ are gauge equivalent if and only if
\begin{equation}\label{eq:residue-deligne-gluing}
 [A]=[\psi_t(B)].
\end{equation}
For real $t$ one has
\[
 \phi_t^-=\chi\circ\phi_t^+\circ\chi,\qquad
 \chi\circ\psi_t\circ\chi=\psi_t^{-1}.
\]
\end{lemma}

\begin{proof}
The derivative of $\phi_0^+$ in the independent matrices is the
identity. The holomorphic inverse function theorem with parameters
gives~\eqref{eq:deformation-reality-map}. This construction is uniform
on compact sets, in particular on the tuples of~\eqref{eq:deformation-model-residues}
for $x$ in a compact set and $\lambda\in\overline{\mathbb A}_\varrho$.
The first $n-1$ monodromies agree by construction. The ordered product
relation gives equality of the last ones as well.

For small $|t|$, no two eigenvalues of $tA_j$ differ by a nonzero
integer. The local fundamental solution at $p_j$ consequently has the form
\begin{equation}\label{eq:deformation-local-normal-form}
 \Psi_j(\zeta)=P_j(\zeta;t,A)e^{-tA_j\log\zeta},\qquad
 P_j(0;t,A)=\mathbf1,\qquad \zeta=z-p_j,
\end{equation}
with $P_j$ holomorphic. Thus $M_j^+$ is conjugate to
$e^{-2\pi itA_j}$, and the same argument on $\bar\Sigma$ gives
$M_j^-$ conjugate to $e^{-2\pi itB_j}$. Taking logarithms gives
$\operatorname{Spec}(A_j)=\operatorname{Spec}(B_j)$, including for
$j=n$, where
\begin{equation}\label{eq:last-monodromy-class}
 \widehat A_n=-\frac{1}{2\pi it}
 \log\!\left[\left(\prod_{j=1}^{n-1} e^{-2\pi it\widehat A_j}
                 \right)^{-1}\right].
\end{equation}
The maps commute with simultaneous conjugation. Their local inverses
therefore give~\eqref{eq:residue-deligne-gluing} on the smooth
quotients. Equivalently, one can take local slices for conjugation
through the irreducible tuples.

For real $t$, if $L$ is the normalized parallel frame of
$\nabla_t^+(\chi(B))$, then $(L^*)^{-1}$ is the normalized parallel
frame of $\nabla_t^-(B)$. Hence
\[
 M_j^-(t,B)=\bigl(M_j^+(t,\chi(B))^*\bigr)^{-1}.
\]
The logarithm changes sign under inversion, and complex conjugation
changes the sign of $2\pi it$. Thus $\phi_t^-=\chi\circ\phi_t^+\circ\chi$.
Conjugating~\eqref{eq:deformation-reality-map} by $\chi$ gives the
second identity.
\end{proof}

The annulus $\mathbb A_\varrho$ is invariant under $\lambda\mapsto-1/\bar\lambda$.
Suppose a holomorphic section $\sigma$ is represented by $A(\lambda)$
for $\lambda\in\mathbb A_\varrho$, with the reflected tuple in the domain of $\psi_t$.
By~\eqref{eq:reflection-of-residues} and~\eqref{eq:residue-deligne-gluing},
$\sigma$ is real precisely when
\begin{equation}\label{eq:residue-reality-condition}
 [A(\lambda)]=\bigl[\psi_t\bigl(\chi(A(-1/\bar\lambda))\bigr)\bigr].
\end{equation}
Equality of classes allows one change of basis $g(\lambda)$ for the
entire tuple at each $\lambda$. At this stage no regularity of
$g(\lambda)$ is assumed. The identity on $\mathbb A_\varrho$ suffices by
holomorphicity of the two sections.

\subsection{Sections with prescribed endpoints}\label{subsec:analytic-gluing}

Fix $x\in\mathcal X_\theta$ and $\varrho>1$. On
$U_+=\{|\lambda|<\varrho\}$ and $U_-=\{|\mu|<\varrho\}$ a nearby
section will be described by two holomorphic functions
$h_+(t,\lambda)$ and $h_-(t,\mu)$ with values in $H_x$.
The two representatives are
\[
 \Psi_{+,x}(\lambda,h_+(t,\lambda)),\qquad
 \Psi_{-,x}(\mu,h_-(t,\mu)).
\]
Their arrows give the matrices and flags of
Section~\ref{subsec:resolved-one-arm}. Inserting $tR_j^+$ and $-tR_j^-$
as residues in~\eqref{eq:initial-lambda-connection}
and~\eqref{eq:negative-lambda-connection} gives the two local families
of parabolic connections.

For $\lambda\in\mathbb A_\varrho$, let $c_\lambda(h)=[A]$ be the class obtained from
$\Psi_{+,x}(\lambda,h)$ by~\eqref{eq:deformation-model-residues}.
Lemmas~\ref{lem:resolved-orbit-coordinates} and~\ref{lem:holomorphic-slice}
make $c_\lambda$ locally invertible at $h=0$. Given a coordinate $h$
at infinity, the change of quiver coordinates~\eqref{eq:model-transition}
gives $[B]=c_\lambda(T_\lambda(h))$ since $R^+/\lambda=R^-/\mu$
in the model. We must then match monodromies and return to the slice
at zero. The resulting transition is
\begin{equation}\label{eq:deformation-transition}
 \begin{aligned}
 G_t(\lambda,h)&=c_\lambda^{-1}
            \bigl(\psi_t(c_\lambda(T_\lambda(h)))\bigr),\\
 G_0(\lambda,h)&=T_\lambda(h),\qquad
 D_hG_0(\lambda,0)=\lambda\operatorname{id}_{H_x}.
 \end{aligned}
\end{equation}
Here $\psi_t$ acts on simultaneous conjugacy classes.
The derivative follows from Proposition~\ref{prop:transition-recursion}.

We prescribe the two endpoint coordinates $c_+,c_-\in H_x$
independently to keep the gluing equation holomorphic in the data.
For any finite-dimensional normed space $W$, let
$\mathcal A_\varrho(W)$ consist of Laurent series with finite norm
\begin{equation}\label{eq:deformation-wiener-space}
 \left\|\sum_{k\in\mathbb Z}h_k\lambda^k\right\|_\varrho
       =\sum_{k\in\mathbb Z}\|h_k\|\varrho^{|k|},\qquad h_k\in W.
\end{equation}

\begin{theorem}[Deformation with prescribed endpoints]
\label{thm:twistor-deformation}
Fix $x\in\mathcal X_\theta$. For small $t>0$ and $c_\pm$ near $0$
in the horizontal space $H_x$, the problem
\[
 \begin{aligned}
 h_+(t,0)&=c_+,\qquad h_-(t,0)=c_-,\\
 h_+(t,\lambda)&=G_t\bigl(\lambda,h_-(t,\lambda^{-1})\bigr)
       \quad(\lambda\in\mathbb A_\varrho)
 \end{aligned}
\]
has a unique pair of holomorphic solutions on $U_+,U_-$ small in
the norm~\eqref{eq:deformation-wiener-space}.
\begin{enumerate}
\item They define a section $\sigma$ of
$\mathcal M_{\mathrm{DH}}^{\mathrm{par}}(t\alpha)\to\mathbb{CP}^1$
with normal bundle $\mathcal O(1)\otimes H_x$.
\item The functions $h_\pm$ extend holomorphically in $(t,c_+,c_-)$
through $t=0$ and depend real analytically on $x$. The parameter
neighbourhoods can be chosen uniformly for $x$ in a compact set.
\item If $\sigma(\infty)=\tau(\sigma(0))$, then
$\sigma(-1/\bar\lambda)=\tau(\sigma(\lambda))$.
\end{enumerate}
\end{theorem}

\begin{proof}
Put $h_+(t,\lambda)=c_++u_+(t,\lambda)$ and
$h_-(t,\mu)=c_-+u_-(t,\mu)$. The unknowns $u_\pm$ are power series
without constant terms, in $\lambda$ and $\mu$ respectively, with
the sum of the two norms~\eqref{eq:deformation-wiener-space}.
For fixed $t$ write $u_+(\lambda)=u_+(t,\lambda)$ and
$u_-(\mu)=u_-(t,\mu)$. The equation is
\begin{equation}\label{eq:deformation-gluing-equation}
 \mathcal F(t,u_+,u_-;c_+,c_-)(\lambda)
 =c_++u_+(\lambda)-G_t(\lambda,c_-+u_-(\lambda^{-1}))=0.
\end{equation}
This map is holomorphic with values in $\mathcal A_\varrho(H_x)$.
Indeed, we may construct $G_t$ on a slightly larger annulus.
Cauchy estimates then control its Laurent coefficients and Taylor
coefficients in $h$, and the scalar Wiener space is a Banach algebra.

At the origin the derivative in the two unknowns is
\[
 \mathscr L(v_+,v_-)(\lambda)
 =v_+(\lambda)-\lambda v_-(\lambda^{-1}).
\]
The first term contains exactly the positive powers and the second
the nonpositive powers. The bounded inverse is therefore
\begin{equation}\label{eq:laurent-inverse}
 \mathscr L^{-1}\left(\sum_k h_k\lambda^k\right)
 =\left(\sum_{k\ge1}h_k\lambda^k,
             -\sum_{k\le0}h_k\mu^{1-k}\right),
 \qquad\|\mathscr L^{-1}\|\le\varrho.
\end{equation}
The analytic implicit function theorem gives existence, local
uniqueness and the asserted parameter dependence. For $t>0$
the two families are stable near the endpoints by openness and
elsewhere by irreducibility. They agree for $\lambda\in\mathbb A_\varrho$ by
Lemma~\ref{lem:holomorphic-deligne-gluing}.

Let $\mathcal N$ be the normal bundle of $\sigma$. Its transition
is $D_hG_t$ along $\sigma$. A holomorphic section of $\mathcal N$
vanishing at both endpoints lies, on a slightly smaller annulus,
in the kernel of the linearization of~\eqref{eq:deformation-gluing-equation}.
That operator remains invertible. Hence
$H^0(\mathbb{CP}^1,\mathcal N\otimes\mathcal O(-2))=0$.
Every summand in the Birkhoff--Grothendieck splitting of $\mathcal N$
has degree at most one. Since the total degree equals the rank by
deformation from the model line, all summands have degree one.

If $\tau$ exchanges the endpoints, the reflected section
$\lambda\mapsto\tau(\sigma(-1/\bar\lambda))$ is a nearby holomorphic
section through the same endpoints. Uniqueness gives reality.
A finite cover by slice neighbourhoods and the uniform bound
in~\eqref{eq:laurent-inverse} give a common parameter range on
each compact subset of $\mathcal X_\theta$.
\end{proof}

\begin{corollary}[The section through the model endpoints]
\label{cor:model-endpoints}
For $c_+=c_-=0$ the theorem gives a real holomorphic section
$s_t(\cdot,x)$ with
\[
 s_t(0,x)=\Gamma_t(x),\qquad
 s_t(\infty,x)=\tau(\Gamma_t(x)).
\]
\end{corollary}

As $t\to0$, both $h_+(t,\cdot)$ and $h_-(t,\cdot)$ tend to zero in
the norm~\eqref{eq:deformation-wiener-space}. Thus in the two slices
the limit is the quiver twistor line through $x$.

Choose real-analytic representatives $(\mathsf q(x),\mathsf p(x))$
locally in $x$. For $\lambda\in\mathbb A_\varrho$, let $M_j^+(t,\lambda)$ be the based
monodromies of the system determined by
$\Psi_{+,x}(\lambda,h_+(t,\lambda))$ for the section in
Corollary~\ref{cor:model-endpoints}. By the real structure in
Lemma~\ref{lem:holomorphic-deligne-gluing}, for each $\lambda$ there
is a single $g(\lambda)\in\mathrm{SL}(V)$ such that
\begin{equation}\label{eq:monodromy-reality-up-to-conjugation}
 M_j^+(t,-1/\bar\lambda)
 =g(\lambda)^{-1}\bigl(M_j^+(t,\lambda)^*\bigr)^{-1}g(\lambda)
 \quad(1\leq j\leq n).
\end{equation}
The aim is to find a common frame, holomorphic in $\lambda$ through
zero, in which this identity holds with $g(\lambda)=\mathbf1$.

For a matrix loop $F(\lambda)=\sum_m F_m\lambda^m$ put
\[
 F^\dagger(\lambda)=F(-1/\bar\lambda)^*
       =\sum_m(-1)^m F_m^*\lambda^{-m}.
\]
Write $\Lambda_\varrho\mathrm{SL}(V)$ for the $\mathrm{SL}(V)$-valued
loops in $\mathcal A_\varrho(\operatorname{End}V)$ and define
\begin{equation}\label{eq:real-loop-group}
 \mathcal U_\varrho=\{F\in\Lambda_\varrho\mathrm{SL}(V):
                             F^\dagger F=\mathbf1\}.
\end{equation}
The \emph{positive} subgroup $\Lambda_\varrho^{\geq0}\mathrm{SL}(V)$
consists of loops extending holomorphically to $|\lambda|<\varrho$.
Their inverses also extend since the determinant is one. A positive
factor is \emph{normalized} if its value at zero is lower triangular
with positive real diagonal.

\begin{lemma}[Local positive factorization]\label{lem:positive-factorization}
Every $F\in\Lambda_\varrho\mathrm{SL}(V)$ sufficiently close to the
identity factors uniquely as $F=pu$ with $p$ normalized positive and
$u\in\mathcal U_\varrho$. If $H$ is such a loop with $H^\dagger=H$,
it factors uniquely as $H=k^\dagger k$ with $k$ normalized positive.
The factors depend real analytically on the loop.
\end{lemma}

\begin{proof}
The differential of multiplication at the identity sends $(P,U)$
to $P+U$. Given a trace-free loop, its negative Laurent coefficients
determine those of $U$, and $U^\dagger=-U$ determines the positive
coefficients of $U$. Split the constant term into a lower triangular
matrix with real diagonal and a skew-Hermitian matrix, both trace-free.
The remaining terms determine $P$. The projections are bounded in
the Wiener norm, so the real-analytic inverse function theorem applies
as in~\cite[Theorem~2.11]{BranderDorfmeister2009}.
Inverting a factorization of $F^{-1}$ gives the reversed order.

For $H^\dagger=H$, put $S=\exp(\tfrac12\log H)$ and factor $S=uk$.
Then $H=S^\dagger S=k^\dagger k$. In either factorization two choices
differ by a positive loop in $\mathcal U_\varrho$. Its adjoint equals
its inverse, so only the constant term survives. A lower triangular
unitary matrix with positive diagonal is the identity. This proves
uniqueness whenever the normalized factors exist.
\end{proof}

\begin{lemma}[Exact monodromy reality]
\label{lem:real-monodromy-representatives}
For the real sections $s_t(\cdot,x)$ of Corollary~\ref{cor:model-endpoints}
and sufficiently small $t>0$, there exists
a normalized positive loop $k_t(\lambda,x)$, independent of $z$ and of
the puncture index $j$, such that
\[
 \widetilde M_j(t,\lambda)
   =k_t(\lambda)^{-1}M_j^+(t,\lambda)k_t(\lambda),\qquad
 \widetilde M_j(t,-1/\bar\lambda)^*
   =\widetilde M_j(t,\lambda)^{-1},
\]
for $1\leq j\leq n$.
For each local real-analytic choice of representatives of $x$, the normalized loop $k_t(x)$
depends real analytically on $(t,x)$ near $t=0$ and satisfies $k_0(x)=\mathbf1$.
Thus $k_t=\mathbf1+O(t)$ in the Wiener norm, uniformly on compact
subsets of $\mathcal X_\theta$.
\end{lemma}

\begin{proof}
At $t=0$ the matrices $\widehat A_j=-\log M_j^+/(2\pi it)$ extend
analytically with values $A_j$ from the quiver line. These satisfy
$A_j^\dagger=A_j$. We seek a matrix loop $H$ satisfying
\begin{equation}\label{eq:monodromy-intertwiner}
 \widehat A_j^\dagger H=H\widehat A_j\qquad(1\le j\le n).
\end{equation}
For each $\lambda$, equation~\eqref{eq:monodromy-reality-up-to-conjugation}
gives the invertible solution $H=g(\lambda)^*$ for $t>0$, and at $t=0$ we can take
$H=\mathbf1$. By irreducibility and Schur's lemma the solution space
is one-dimensional in both cases. Near $\mathbf1$ we fix the scalar
by requiring $\operatorname{tr}H=r$. Solving with a nonvanishing minor
gives local analytic
dependence on $\lambda$ and the real parameters. The normalized solutions
agree on overlaps. Solving first on a larger annulus gives analyticity in
the Wiener norm.

Taking $\dagger$ in \eqref{eq:monodromy-intertwiner} shows that
$H^\dagger$ is the same normalized solution. We now rescale $H$ to
determinant one using the branch of $(\det H)^{-1/r}$ near one.
By Lemma~\ref{lem:positive-factorization} we can write
$H=(k_t^{-1})^\dagger k_t^{-1}$ with $k_t$ positive.
Thus $(k_t^{-1}\widehat A_jk_t)^\dagger=k_t^{-1}\widehat A_jk_t$. Exponentiation, using
$\overline{2\pi it}=-2\pi it$, proves the assertion. Analyticity and $k_0=\mathbf1$ give
the estimate.
\end{proof}

\section{Tameness and the metric}\label{sec:tameness}

A real holomorphic section of a Deligne--Hitchin space need not be a
Hitchin twistor line~\cite{HH2020Higher,BHR2019}. For the sections
of Corollary~\ref{cor:model-endpoints}, the key step is to construct
the harmonic metric with the prescribed growth at each puncture.

\begin{theorem}[Identification with Hitchin twistor lines]\label{thm:tame-identification}
On $\Sigma_0=\mathbb{CP}^1\setminus\{p_1,\ldots,p_n\}$ choose an affine
coordinate in which all punctures are finite. Fix $\varrho>1$ and consider the
$\mathrm{SL}(r,\mathbb C)$-Fuchsian systems, $r\ge2$,
\[
 \nabla_t^\lambda(x)=d+t\sum_{j=1}^n A_j(t,\lambda,x)\frac{dz}{z-p_j},
 \qquad 0<|\lambda|<\varrho,
\]
representing the real sections $s_t(\cdot,x)$ of
Corollary~\ref{cor:model-endpoints} with
\[
 s_t(0,x)=\Gamma_t(x)=[\mathcal O^{\oplus r},F^\bullet,t\Phi_x],
 \qquad s_t(\infty,x)=\tau(\Gamma_t(x)).
\]
Here the full flags have weights $t\alpha$ with $\alpha$ generic and
$x$ belongs to the quiver variety $\mathcal X_\theta$ at
$\theta=\theta(\alpha)$.

For every compact $K\subset\mathcal X_\theta$ there is an $\epsilon_K>0$
such that for $x\in K$, $0<t<\epsilon_K$ and $\lambda\in\mathbb C^*$,
\[
 s_t(\lambda,x)=
 \bigl[\nabla_{h_t}+\lambda^{-1}t\Phi_x+\lambda t\Phi_x^{*_{h_t}}\bigr].
\]
Here $h_t$ is the tame harmonic metric of $\Gamma_t(x)$ and $\nabla_{h_t}$
its Chern connection. These lines recover
$\widehat g_t=t^{-1}\Gamma_t^*g_t^{\mathrm{Hit}}$
by~\eqref{eq:metric-reconstruction}.
\end{theorem}

The proof of Theorem~\ref{thm:tame-identification} has three steps.
Away from the punctures the parallel frame is $\mathbf1+O(t)$ on
compact sets, so Lemma~\ref{lem:positive-factorization} applies directly.
Near a puncture the frame may be unbounded. We will first factor the
frame of a rotation-invariant model, then control the error on a full
punctured disc and finally patch the local factors to recover the
metric from the Goldman form in Section~\ref{subsec:global-tame-solution}.
We use the loop group method of Dorfmeister-Pedit-Wu~\cite{DPW1998},
as in the rank-two constructions of~\cite{HHM2025,HHT2025}.

\subsection{The local Nahm model}\label{subsec:one-puncture-nahm}

Fix a puncture $p_j$ and suppress $j$. Let $z$ be a local coordinate
centred there. We first work at scale $t=1$ on $0<|z|\le1$ and write
\[
 \log z=s+i\varphi,\qquad s=\log|z|\in(-\infty,0]
\]
on the universal cover. The puncture corresponds to $s\to-\infty$.
The data of the corresponding arm give a point
$(N,L^\bullet)\in T^*\operatorname{Flag}(V)$.
By Proposition~\ref{prop:one-arm-lines} its twistor line determines
the model logarithmic $\lambda$-connection
\[
 \lambda\partial+R^+(\lambda)\frac{dz}{z},\qquad
 R^+(\lambda)=N+\lambda H-\lambda^2N^*.
\]
For $\lambda\ne0$ the associated flat connection has parallel frame
$e^{-sR^+/\lambda}e^{-i\varphi R^+/\lambda}$. The angular factor belongs to
$\mathcal U_\varrho$ since $(R^+/\lambda)^\dagger=R^+/\lambda$.
It remains to factor the radial part $e^{-sR^+/\lambda}$.

In temporal gauge the connection has no $ds$ component. For the
rotation-invariant pair
\[
 \nabla=d+iH(s)\,d\varphi,\qquad \Phi=N(s)(ds+i\,d\varphi),\qquad H^*=H,
\]
the coefficients of $i\,ds\wedge d\varphi$ in $F_\nabla+[\Phi,\Phi^*]$
and $d_\nabla\Phi$ are $H'-2[N,N^*]$ and $N'-[H,N]$, respectively.
Thus Hitchin's equations become
\[
 H'=2[N,N^*],\qquad N'=[H,N],
\]
where primes denote derivatives in $s$. Writing $T_1=iH$ and
$T_2+iT_3=2N$ with $T_i\colon(-\infty,0]\to\mathfrak{su}(r)$ gives
Nahm's equations in our conventions
(see~\cite[Section~3.8]{GW2008} and~\cite[Section~2.4]{Biquard1998})
\[
 T_1'=-[T_2,T_3],\qquad T_2'=-[T_3,T_1],\qquad T_3'=-[T_1,T_2].
\]
For $\Lambda=\operatorname{diag}(\alpha_1,\ldots,\alpha_r)$ we seek a
solution satisfying
\[
 (H(0),N(0))=(H,N),\qquad
 \lim_{s\to-\infty}(H(s),N(s))=(u\Lambda u^*,0)
\]
for some unitary $u$. The quiver determines the initial values at $s=0$.
The limit at the puncture will follow from the evolution of its arrows.

Choose a representative $(\mathsf q,\mathsf p)$ of $(N,L^\bullet)$
satisfying the internal moment equations. On each edge use its two
arrows as initial values at $s=0$ and solve
\begin{equation}\label{eq:quiver-evolution}
 \mathsf q'=\mathsf q\mathsf p\mathsf p^*-\mathsf p^*\mathsf p\mathsf q,
 \qquad
 \mathsf p'=\mathsf q^*\mathsf q\mathsf p-\mathsf p\mathsf q\mathsf q^*.
\end{equation}
For the edge from $V_k$ to $V_{k+1}$ define
\[
\begin{aligned}
 H_{k+1}&=\mathsf q\mathsf q^*-\mathsf p^*\mathsf p+\alpha_{r-k}\mathbf1,
 &N_{k+1}&=-\mathsf q\mathsf p,\\
 H_k&=\mathsf q^*\mathsf q-\mathsf p\mathsf p^*+\alpha_{r-k}\mathbf1,
 &N_k&=-\mathsf p\mathsf q.
\end{aligned}
\]
At $s=0$ the internal moment equations give $H_1=\alpha_r$, $N_1=0$
and make the two definitions of $H_k,N_k$ agree for $1<k<r$.
Equation~\eqref{eq:quiver-evolution} reads
\[
 \mathsf q'=H_{k+1}\mathsf q-\mathsf q H_k,\qquad
 \mathsf p'=H_k\mathsf p-\mathsf p H_{k+1}.
\]
Differentiating $-\mathsf q\mathsf p$ cancels the two terms containing
$H_k$. Differentiating $\mathsf q\mathsf q^*-\mathsf p^*\mathsf p$
gives $2[\mathsf q\mathsf p,(\mathsf q\mathsf p)^*]$. The same
calculation at the other end of the edge gives, at every vertex,
\begin{equation}\label{eq:nahm-equations}
 H_k'=2[N_k,N_k^*],\qquad N_k'=[H_k,N_k].
\end{equation}
Uniqueness for this system preserves the internal moment equations.
At the central vertex $H(s)=H_r(s)$ and $N(s)=N_r(s)$ satisfy precisely
Nahm's equations above, with the required initial values by
Proposition~\ref{prop:one-arm-lines}.

\begin{lemma}[Evolution of the arrows]\label{lem:quiver-evolution}
The solution of~\eqref{eq:quiver-evolution} exists for all $s\le0$.
As $s\to-\infty$, $\mathsf p(s)\to0$ and $\mathsf q(s)\to\mathsf q(-\infty)$
exponentially, uniformly for $(N,L^\bullet)$ in compact subsets of $T^*\operatorname{Flag}(V)$.
\end{lemma}
\begin{proof}
Put $P(s)=\sum_k\|\mathsf p_k(s)\|^2$, using the Hilbert--Schmidt norm.
By~\eqref{eq:quiver-evolution}, $\|\mathsf q_k\|^2$ and $\|\mathsf p_k\|^2$
both have derivative $2(\|N_{k+1}\|^2-\|N_k\|^2)$. Since $N_1=0$,
summing over the edges gives
\begin{equation}\label{eq:quiver-norms}
 \frac{d}{ds}\sum_k\|\mathsf q_k\|^2=P'=2\|N(s)\|^2.
\end{equation}
Both sums are bounded by their values at $s=0$, so the solution extends
to all $s\le0$. Both sums descend to continuous functions on the
quotient, so the bounds are uniform on compact sets of initial data.
Intersecting the resulting closed ball with the internal moment level
gives a compact set containing all these solutions.
By the proof of Lemma~\ref{lem:injective-arrows} all $\mathsf q_k$ are
injective there, with uniformly bounded left inverses. Starting from
$N(s)=-\mathsf q_{r-1}\mathsf p_{r-1}$ and using
$\mathsf q_{k-1}\mathsf p_{k-1}=\mathsf p_k\mathsf q_k$ successively gives
$P\le C\|N(s)\|^2$. Hence $P(s)\le P(0)e^{2s/C}$, and
$\mathsf q'=O(P)$ proves the assertion.
\end{proof}

Set
\begin{equation}\label{eq:nahm-lax-pair}
 A(s,\lambda)=\lambda^{-1}N(s)+H(s)-\lambda N(s)^*,\qquad
 B(s,\lambda)=-H(s)+2\lambda N(s)^*.
\end{equation}
Nahm's equations give $A'=[A,B]$. Hence the solution of $g'=gB$,
$g(0,\lambda)=\mathbf1$, satisfies $gAg^{-1}=A(0,\lambda)=R^+(\lambda)/\lambda$.
Since $dz/z=ds+i\,d\varphi$,
\[
 \begin{aligned}
 \left(d+\frac{R^+(\lambda)}{\lambda}\frac{dz}{z}\right)\cdot g
 &=d+(A+B)\,ds+iA\,d\varphi\\
 &=d+iH(s)\,d\varphi+\lambda^{-1}N(s)\frac{dz}{z}
       +\lambda N(s)^*\frac{d\bar z}{\bar z}.
 \end{aligned}
\]
Let $U$ denote parallel transport along each ray for the transformed connection.
Thus $U'=-(A+B)U$ with $U(0,\lambda)=\mathbf1$, where
$A+B=\lambda^{-1}N(s)+\lambda N(s)^*$.

\begin{lemma}[Factorization on the punctured disc]\label{lem:nahm-factorization}
For $\lambda\ne0$, the parallel frame of $d+\lambda^{-1}R^+(\lambda)\,dz/z$
on the universal cover, normalized to $\mathbf1$ at $\log z=0$,
factors as
\begin{equation}\label{eq:nahm-model-factorization}
 e^{-\lambda^{-1}R^+(\lambda)\log z}
 =g(s,\lambda)\,\bigl(U(s,\lambda)e^{-i\varphi\lambda^{-1}R^+(\lambda)}\bigr),
 \qquad s=\log|z|.
\end{equation}
Here $g(s,\cdot)\in\Lambda_\varrho^{\geq0}\mathrm{SL}(V)$ and the factor
in parentheses belongs to $\mathcal U_\varrho$.
For every compact $K\subset T^*\operatorname{Flag}(V)$ there are constants
$c,c_\varrho>0$ such that $\|U^{\pm1}\|_\varrho\le c$ and
$\|g^{\pm1}\|_\varrho\le ce^{c_\varrho|s|}$ for all $(N,L^\bullet)\in K$ and $s\le0$.
\end{lemma}

\begin{proof}
Since $(gU)'=-(R^+/\lambda)gU$ and $(gU)(0)=\mathbf1$, we have
$gU=e^{-sR^+/\lambda}$.
Since $B$ is polynomial in $\lambda$, $g$ is positive. The traces of $H(s)$ and $N(s)$
vanish by~\eqref{eq:nahm-equations} and their initial values, so both
factors have determinant one. Moreover, $(A+B)^\dagger=-(A+B)$, so $U^\dagger U=\mathbf1$.

By Lemma~\ref{lem:quiver-evolution}, $H(s)$ is bounded and
$N(s)=O(e^{\delta s})$ for some $\delta>0$, uniformly for $(N,L^\bullet)\in K$. Since $A+B=\lambda^{-1}N(s)+\lambda N(s)^*$,
we have $\|A+B\|_\varrho\le c_\varrho e^{\delta s}$ and $\|B\|_\varrho\le c_\varrho$.
Gronwall's inequality applied to $U'=-(A+B)U$ and $g'=gB$ gives the
claimed bounds.
\end{proof}

The equations~\eqref{eq:nahm-equations} are quadratic. Thus for $t>0$
\[
 H^{(t)}(s)=tH(ts),\qquad N^{(t)}(s)=tN(ts)
\]
solve the same equations with initial data $(tH,tN)$ and limiting
eigenvalues $t\alpha_i$ for $H^{(t)}$. Replacing $R^+$ by $tR^+$ therefore
replaces $(s,\varphi)$ by $(ts,t\varphi)$ on the right of
\eqref{eq:nahm-model-factorization}. In particular,
\begin{equation}\label{eq:scaled-nahm-gauge-bound}
 \|g(ts,\cdot)^{\pm1}\|_\varrho\le c|z|^{-c_\varrho t}.
\end{equation}

Let $F(s)=g(s,0)^{-1}$. Since $B(s,0)=-H(s)$, we have
\[
 F'=H(s)F,\qquad F(0)=\mathbf1.
\]
The Hermitian metric on the trivial bundle over the punctured disc
associated with the rotation-invariant solution of Hitchin's equations
with weights $t\alpha$ is
\[
 h_t^{\mathrm{mod}}(z)=F(ts)^*F(ts),\qquad s=\log|z|.
\]
To determine the growth on the flag, let
$L^k(s)=\operatorname{im}(\mathsf q_{r-1}(s)\cdots\mathsf q_k(s))$
for $1\le k<r$ and $L^r(s)=V$. By~\eqref{eq:quiver-evolution},
\[
 (F^{-1}\mathsf q_{r-1}\cdots\mathsf q_k)'
 =-(F^{-1}\mathsf q_{r-1}\cdots\mathsf q_k)H_k.
\]
Thus $F^{-1}\mathsf q_{r-1}\cdots\mathsf q_k$ has constant image $L^k$, so $L^k(s)=F(s)L^k$.
Since the limiting maps $\mathsf q_k(-\infty)$ are injective,
Lemma~\ref{lem:quiver-evolution} gives convergence of $H(s)$ and of the
orthogonal projections onto $L^k(s)$ with error $O(e^{\delta s})$
for some $\delta>0$. At the limit $\mathsf p_k=0$, so
$H_{k+1}\mathsf q_k=\mathsf q_kH_k$ and $H_{k+1}$ acts by
$\alpha_{r-k}$ on $(\operatorname{im}\mathsf q_k)^\perp$.
Starting with $H_1=\alpha_r$ and proceeding along the arm gives a
unitary $u$ with $H(-\infty)=u\Lambda u^*$ and $L^k(-\infty)=uL_{\rm std}^k$,
where $L_{\rm std}^k=\langle e_r,\ldots,e_{r-k+1}\rangle$.

Choose a unitary $C$ with $CL_{\rm std}^\bullet=L^\bullet$.
The least eigenvalue of $H(-\infty)$ on $L^{r-j+1}(-\infty)$ is $\alpha_j$.
By the exponential convergence of $H(s)$ and of the orthogonal projections
onto the flag subspaces, we have for $v(s)=F(s)Ce_j\in L^{r-j+1}(s)$
\[
 (\|v\|^2)'=2\langle v,H(s)v\rangle
 \ge 2(\alpha_j-ce^{\delta s})\|v\|^2.
\]
Integrating from $s$ to zero gives $\|F(s)Ce_j\|\le c e^{s\alpha_j}$.
Hence $Z=u^*F(s)Ce^{-s\Lambda}$ is bounded.
Thus $Z'=[\Lambda,Z]+O(e^{\delta s})$. The diagonal entries converge,
and the off-diagonal entries are $O(e^{\gamma s})$ for
$0<\gamma<\min(\delta,\min_{i\ne j}|\alpha_i-\alpha_j|)$
by variation of constants, using boundedness at $-\infty$ for $i<j$.
By~\eqref{eq:nahm-equations}, $\operatorname{tr}H(s)=\operatorname{tr}H(0)=0$.
Since $\operatorname{tr}\Lambda=0$, we have $|\det Z|=1$.
Thus the diagonal limit $Z_{-\infty}$ is invertible, with $Z_{-\infty}$ and $Z_{-\infty}^{-1}$ uniformly
bounded on compact sets of initial data. Setting $Y=uZZ_{-\infty}^{-1}$, so that $Y(0)=CZ_{-\infty}^{-1}$, gives
\begin{equation}\label{eq:nahm-complex-normal-form}
 F(s)Y(0)=Y(s)e^{s\Lambda},\qquad Y(s)=u+O(e^{\gamma s}),\qquad
 Y(0)L_{\rm std}^\bullet=L^\bullet.
\end{equation}
Consequently
\begin{equation}\label{eq:nahm-growth-flag}
 Y(0)^*h_t^{\mathrm{mod}}(z)Y(0)
 = |z|^{t\Lambda}Y(ts)^*Y(ts)|z|^{t\Lambda}.
\end{equation}
Since $u$ is unitary, the squared norm on $L^k/L^{k-1}$ is of order
$|z|^{2t\alpha_{r-k+1}}$.

\subsection{Perturbation and factorization at a puncture}
\label{subsec:puncture-growth-factorization}

For $x\in\mathcal X_\theta$ and $0<|\lambda|<\varrho$, let $L$ be the
parallel frame of the Fuchsian system in
Theorem~\ref{thm:tame-identification}, normalized by $L(b)=\mathbf1$.
Let $k_t$ be the positive loop of Lemma~\ref{lem:real-monodromy-representatives}.
Under the right gauge action of $k_t$, each flag $F^\bullet$ becomes
$k_t^{-1}F^\bullet$. The parallel frame $\Psi_t=k_t^{-1}Lk_t$ then satisfies
$\Psi_t(b)=\mathbf1$ and has monodromies $\widetilde M_j\in\mathcal U_\varrho$.

Fix a puncture and a local coordinate $z$ centred there. In the resulting
holomorphic trivialization the connection has the form
\begin{equation}\label{eq:perturbed-puncture-connection}
 \nabla_t^\lambda\cdot k_t
  =d+t\left(\frac{A_t(\lambda)}{z}+\mathcal R_t(z,\lambda)\right)dz.
\end{equation}
For $\lambda\ne0$ the flat connection has residue $tA_t(\lambda)$
at $z=0$. Denote the parabolic flag of the logarithmic family at
this puncture by $F_t^\bullet(\lambda)$. The
matrix $A_t$ has at most a simple pole at $\lambda=0$,
$\mathcal R_t$ is holomorphic in $z$, and $\lambda\mathcal R_t$ is
holomorphic for $|\lambda|<\varrho$. Both $A_t$ and $\mathcal R_t(z,\cdot)$
are uniformly bounded in the Wiener norm~\eqref{eq:deformation-wiener-space}
for $z$ near zero and sufficiently small $t>0$. Fix a branch of $\log z$ on a sector
and continue $\Psi_t$ to it along a fixed path from $b$.
By~\eqref{eq:deformation-local-normal-form},
\begin{equation}\label{eq:perturbed-local-frame}
 \Psi_t=P_t(z)e^{-tA_t\log z}C_t,
 \qquad P_t(0)=\mathbf1.
\end{equation}
Here $P_t$ is holomorphic in $z$ near zero and $C_t$ is the
$z$-independent matrix relating the local solution to $\Psi_t$.

\begin{lemma}\label{lem:levelt-estimate}
On a smaller fixed disc,
\begin{equation}\label{eq:levelt-estimate}
 \|P_t(z)-\mathbf1\|_\varrho\le ct|z|,
\end{equation}
uniformly for $x$ in compact subsets of $\mathcal X_\theta$ and sufficiently small $t>0$.
\end{lemma}

\begin{proof}
Substitution of $P_t=\mathbf1+\sum_{m\ge1}P_mz^m$ and
$\mathcal R_t=\sum_{k\ge0}\mathcal R_kz^k$ gives
\begin{equation}\label{eq:levelt-recursion}
 (m+t\operatorname{ad}A_t)P_m
       =-t\sum_{k+\ell=m-1}\mathcal R_kP_\ell,
 \qquad P_0=\mathbf1.
\end{equation}
For $t\|\operatorname{ad}A_t\|_\varrho\le\tfrac12$, the inverse has
norm at most $2/m$. A scalar majorant for the bounded holomorphic
remainder then bounds the sum by $ct|z|$ on a smaller disc. All choices
are uniform on compact parameter families.
\end{proof}

At a fixed point of the sector, both $\Psi_t$ and
$P_t(z)e^{-tA_t\log z}$ are $\mathbf1+O(t)$ in the Wiener norm by
parallel transport from $b$ and Lemma~\ref{lem:levelt-estimate},
respectively. Hence $C_t=\mathbf1+O(t)$ by~\eqref{eq:perturbed-local-frame}.

\begin{lemma}\label{lem:positive-puncture-normal-form}
For sufficiently small $t>0$, write $C_t$ in~\eqref{eq:perturbed-local-frame}
as $K_tW_t$ using the normalized factorization of
Lemma~\ref{lem:positive-factorization}, with $K_t$ positive and $W_t\in\mathcal U_\varrho$.
Then $R_t^+=\lambda K_t^{-1}A_tK_t$ and $K_t^{-1}F_t^\bullet$ describe
a twistor line of the hyperk\"ahler quotient associated with the
corresponding arm of the quiver. With $N_t=R_t^+(0)$ and $H_t=[\lambda]R_t^+$,
we have
\begin{equation}\label{eq:positive-puncture-normal-form}
 R_t^+(\lambda)=N_t+\lambda H_t-\lambda^2N_t^*,\qquad H_t^*=H_t.
\end{equation}
For the connection in~\eqref{eq:perturbed-puncture-connection},
\begin{equation}\label{eq:positive-logarithmic-normal-form}
 \lambda\bigl(\nabla_t^\lambda\cdot(k_tK_t)\bigr)^{1,0}
    =\lambda\partial+t\bigl(R_t^+(\lambda)+z\mathcal B_t(z,\lambda)\bigr)
                         \frac{dz}{z},
\end{equation}
where $\mathcal B_t=\lambda K_t^{-1}\mathcal R_t K_t$ is holomorphic
in $z$ and $\lambda$. For a local real-analytic choice of quiver representatives,
$K_t$ depends real analytically on $(t,x)$.
The estimate $K_t=\mathbf1+O(t)$ is locally uniform in $x$.
\end{lemma}

\begin{proof}
By~\eqref{eq:perturbed-local-frame}, the monodromy around the puncture is
$C_t^{-1}e^{-2\pi itA_t}C_t\in\mathcal U_\varrho$.
Conjugating by $W_t$ and taking the logarithm near the identity gives
$(R_t^+/\lambda)^\dagger=R_t^+/\lambda$. Since $R_t^+$ is holomorphic at
zero, this gives~\eqref{eq:positive-puncture-normal-form}.
Equation~\eqref{eq:positive-logarithmic-normal-form} follows since
$K_t$ is independent of $z$.

The pair $(R_t^+,K_t^{-1}F_t^\bullet)$ satisfies~\eqref{eq:resolved-orbit-family}
for $|\lambda|<\varrho$. For $\lambda\in\mathbb A_\varrho$, the eigenvalues of $R_t^+$ are
distinct, so the flag is determined by $R_t^+$. Thus the pair and its
reflection under~\eqref{eq:model-real-involution} agree under the
transition~\eqref{eq:resolved-orbit-gluing} and define a real section.
By Theorem~\ref{thm:twistor-deformation}, Lemma~\ref{lem:real-monodromy-representatives}
and $K_t=\mathbf1+O(t)$, this section converges to the original quiver
twistor line for this arm.

Evaluation at zero is locally invertible on real sections near that line.
Indeed, its normal bundle $\mathcal N$ is a sum of copies of $\mathcal O(1)$,
so $H^1(\mathcal N)=0$ and the tangent space to real sections consists of
real normal sections~\cite[Theorem~3.3]{HKLR1987}. A real normal section
vanishing at zero also vanishes at infinity, hence vanishes identically.
The real dimension of this tangent space is twice the rank of $\mathcal N$,
equal to that of the fibre. Thus the real section just obtained is the
twistor line through $(N_t,K_t(0)^{-1}F_t^\bullet(0))$.

Parallel transport and the convergent series given by~\eqref{eq:levelt-recursion}
depend real analytically on $(t,x)$. Hence so does $C_t$
by~\eqref{eq:perturbed-local-frame}, and Lemma~\ref{lem:positive-factorization}
gives the assertion for $K_t$.
\end{proof}

\begin{proposition}[Factorization at a puncture]
\label{prop:puncture-factorization}
On each sector of a fixed punctured disc, fix a branch of $\log z$.
For sufficiently small $t>0$, the parallel frame $\Psi_t$ in
\eqref{eq:perturbed-local-frame} factors on this sector as
\begin{equation}\label{eq:puncture-frame-factorization}
 \Psi_t=B_tF_t^{\mathrm u},\qquad
 B_t\text{ positive},\qquad F_t^{\mathrm u}\in\mathcal U_\varrho.
\end{equation}
The normalized factors are unique, and $F_t^{\mathrm u}$ and its inverse
are uniformly bounded in the Wiener norm on each fixed sector. The metric
$h_t(z)=(B_t(z,0)^{-1})^*B_t(z,0)^{-1}$ has the prescribed weights
$t\alpha_\ell$ and the full flag $F_t^\bullet(0)$. For $x$ in a compact
subset of $\mathcal X_\theta$, the punctured disc and $t_0>0$ can be
chosen independently of $x$ for all $0<t<t_0$.
\end{proposition}

\begin{proof}
As in Guest-Its-Lin~\cite[proof of Proposition~7.3]{GuestItsLin2020},
we first factor the singular part. By Lemma~\ref{lem:positive-puncture-normal-form},
$R_t^+$ represents the quiver twistor line through
$(N_t,K_t(0)^{-1}F_t^\bullet(0))$. As $t\to0$, these points remain in a
compact subset of $T^*\operatorname{Flag}(V)$, uniformly for $x$ in compact
subsets of $\mathcal X_\theta$. Applying Lemma~\ref{lem:nahm-factorization}
to this line gives $e^{-tR_t^+\log z/\lambda}=g_tU_t$, where $g_t=g(t\log|z|,\cdot)$
and $U_t\in\mathcal U_\varrho$. On a fixed sector the argument of $z$
is bounded, so~\eqref{eq:nahm-model-factorization} gives
$\|U_t^{\pm1}\|_\varrho\le c$.

Substituting $C_t=K_tW_t$ in~\eqref{eq:perturbed-local-frame} gives
\begin{equation}\label{eq:puncture-error-factor}
 \Psi_t=K_tg_t(\mathbf1+E_t)U_tW_t,\qquad
 E_t=g_t^{-1}K_t^{-1}(P_t-\mathbf1)K_tg_t.
\end{equation}
By~\eqref{eq:scaled-nahm-gauge-bound} and~\eqref{eq:levelt-estimate},
$\|E_t\|_\varrho\le ct|z|^{1-c_\varrho t}$ after enlarging $c_\varrho$.
For sufficiently small $t$ with $c_\varrho t<1/2$,
Lemma~\ref{lem:positive-factorization} gives
$\mathbf1+E_t=D_+D_{\mathrm u}$ with both factors
$\mathbf1+O(t|z|^{1-c_\varrho t})$ in the Wiener norm.
This gives~\eqref{eq:puncture-frame-factorization} with $B_t=K_tg_tD_+$
and $F_t^{\mathrm u}=D_{\mathrm u}U_tW_t$. Since $W_t=\mathbf1+O(t)$,
both $F_t^{\mathrm u}$ and its inverse are uniformly bounded.

For this quiver twistor line, \eqref{eq:nahm-complex-normal-form} gives
$Y(0)L_{\rm std}^\bullet=K_t(0)^{-1}F_t^\bullet(0)$. Thus the frame
$K_t(0)Y(0)$ is adapted to the prescribed flag, and at $\lambda=0$ we obtain
\[
 B_t(z,0)^{-1}K_t(0)Y(0)=D_+(z,0)^{-1}Y(t\log|z|)|z|^{t\Lambda}.
\]
Since $Y(s)=u+O(e^{\gamma s})$ with $u$ unitary, the estimate for $D_+$ gives
\begin{equation}\label{eq:tame-growth-asymptotics}
 (K_t(0)Y(0))^*h_t(K_t(0)Y(0))
   =|z|^{t\Lambda}\bigl(\mathbf1+O(|z|^{\epsilon_t})\bigr)|z|^{t\Lambda}
\end{equation}
for $0<\epsilon_t<\min(t\gamma,1-c_\varrho t)$.
For every constant section $v\in F_t^k(0)\setminus F_t^{k-1}(0)$,
the norm $\|v\|_{h_t}$ is of order $|z|^{t\alpha_{r-k+1}}$ as $z\to0$.
This is the growth required of a tame harmonic metric with weight
$t\alpha_{r-k+1}$ on $F_t^k(0)/F_t^{k-1}(0)$.
Compare Mochizuki's norm estimates for holomorphic sections of tame
harmonic bundles~\cite[Section~13.3]{Mochizuki2007}.

Right multiplication of $B_t$ by a
$\lambda$-independent unitary matrix gives the normalization of
Lemma~\ref{lem:positive-factorization} without changing $h_t$ or the bounds.
\end{proof}

\subsection{Global tame solutions and metric reconstruction}
\label{subsec:global-tame-solution}

\begin{proof}[Proof of the identification in Theorem~\ref{thm:tame-identification}]
Work in the frame changed by $k_t$, so $\nabla_t^\lambda\cdot k_t$ has
parallel frame $\Psi_t$ from~\eqref{eq:perturbed-local-frame}.
On a compact fundamental
region outside the puncture discs, $\Psi_t=\mathbf1+O(t)$ in the
Wiener norm, so Lemma~\ref{lem:positive-factorization} gives a
factorization as in~\eqref{eq:puncture-frame-factorization}. Near each
puncture we use Proposition~\ref{prop:puncture-factorization}. Analytic
continuation multiplies $\Psi_t$ on the right by an element of
$\mathcal U_\varrho$, so uniqueness of the normalized factorization
makes $B_t$ single-valued on the punctured sphere. The factors depend
smoothly on $z$ by the local factorization near the identity, applied
at any $z_0$ to $B_t(z_0)^{-1}\Psi_t(z)F_t^{\mathrm u}(z_0)^{-1}$.

The transformed connection has parallel frame $F_t^{\mathrm u}=B_t^{-1}\Psi_t$.
Since $(F_t^{\mathrm u})^\dagger=(F_t^{\mathrm u})^{-1}$, the connection
form $\beta=-dF_t^{\mathrm u}(F_t^{\mathrm u})^{-1}$ satisfies
$\beta^\dagger=-\beta$, where the adjoint exchanges types.
By positivity of $B_t$ and its inverse, the Laurent expansion of the transformed connection starts at worst
at $\lambda^{-1}$ in type $(1,0)$ and at degree zero in type $(0,1)$. The
reality condition determines the positive powers by reflection. Thus
\begin{equation}\label{eq:tame-associated-family}
 \nabla_t^\lambda\cdot(k_tB_t)
      =\nabla_t+\lambda^{-1}\Phi_t+\lambda\Phi_t^*,
\end{equation}
where $\nabla_t$ is unitary for the fixed Hermitian metric in this frame
and $\Phi_t$ has type $(1,0)$. The adjoint $^*$ includes conjugation
of the form part.

The coefficients of $\lambda^{-1}$ and $1$ in the curvature give
\[
 \bar\partial_{\nabla_t}\Phi_t=0,\qquad F_{\nabla_t}+[\Phi_t,\Phi_t^*]=0.
\]
At $\lambda=0$ the gauge $k_t(0)B_t(z,0)$ identifies the resulting
Higgs bundle with $\Gamma_t(x)$ on $\Sigma_0$. In the frame changed
by $k_t(0)$ the metric is $(B_t(z,0)^{-1})^*B_t(z,0)^{-1}$. Its growth
in the adapted frame $K_t(0)Y(0)$ is given by~\eqref{eq:tame-growth-asymptotics}.
Returning to the original frame gives a tame metric with the prescribed
flags and weights $t\alpha$. By stability the adapted harmonic metric of
determinant one is unique~\cite{Simpson1990}. Thus the two sections in
Theorem~\ref{thm:tame-identification} agree for $\lambda\in\mathbb A_\varrho$ and hence
everywhere by holomorphicity.
\end{proof}

We now express the twistor form of $g_t^{\mathrm{Hit}}$ in terms of
the residues. Let $\nabla$ be a flat connection on $\Sigma_0$.
Infinitesimal deformations preserving the conjugacy class of the monodromy
at each puncture are represented by $d_\nabla$-closed $\mathfrak{sl}_r$-valued
one-forms $a,b$ that are $d_\nabla$-exact near each puncture.
Cutting off local primitives of $a$ gives a compactly supported representative $a^c$ with
$a^c-a=d_\nabla\eta$. We normalize the Goldman form by
\begin{equation}\label{eq:goldman-pairing}
 \varpi_{\mathrm{Hit}}(a,b)=\frac1{2\pi}\int_{\Sigma_0}
                               \operatorname{tr}(a^c\wedge b).
\end{equation}
Let $\omega_{I,t}^{\mathrm{Hit}}$ and $\Omega_{I,t}^{\mathrm{Hit}}$ be the
K\"ahler form and the holomorphic symplectic form of $g_t^{\mathrm{Hit}}$
in complex structure $I$.

\begin{lemma}[The Goldman form]\label{lem:goldman-form}
For $\lambda\in\mathbb C^*$, let $\operatorname{ev}_\lambda$ send
each Hitchin solution $(\nabla_t,\Phi_t)$ in Theorem~\ref{thm:tame-identification}
to the gauge class of the flat connection~\eqref{eq:tame-associated-family}
at $\lambda$. Then
\begin{equation}\label{eq:goldman-twistor-form}
 \operatorname{ev}_\lambda^*\varpi_{\mathrm{Hit}}
 =\lambda^{-1}\Omega_{I,t}^{\mathrm{Hit}}-2\omega_{I,t}^{\mathrm{Hit}}
      -\lambda\overline{\Omega_{I,t}^{\mathrm{Hit}}}.
\end{equation}
For Fuchsian systems with nonresonant residues $C_j$ in fixed adjoint
orbits, reduction by simultaneous conjugation at $\sum_j C_j=0$ gives
\begin{equation}\label{eq:goldman-kirillov-reduction}
 \varpi_{\mathrm{Hit}}=-i\sum_j\kappa_{C_j},\qquad
 \kappa_C([u,C],[v,C])=\operatorname{tr}(C[u,v]).
\end{equation}
\end{lemma}

\begin{proof}
To prove~\eqref{eq:goldman-twistor-form}, we first show that $a^c$ may be
replaced by $a$ in~\eqref{eq:goldman-pairing} for horizontal variations
$a,b$ of~\eqref{eq:tame-associated-family}. Fix $\lambda\in\mathbb A_\varrho$.
By Konno~\cite[Section~3.1 and Theorem~3.9]{Konno1993}, $a,b\in L^2$.
Near each puncture, put $u=-\log|z|$. Since $d_\nabla\eta=-a$ there,
the parallel frame $F=F_t^{\mathrm u}$ satisfies
$\partial_u(F^{-1}\eta F)=-F^{-1}a(\partial_u)F$.
Both $F$ and $F^{-1}$ are bounded on each sector by
Proposition~\ref{prop:puncture-factorization}. Integration in $u$ and
Cauchy--Schwarz give $\|\eta(u,\cdot)\|_{L^2(S^1)}=O(\sqrt u)$.

For large $R$, choose a smooth cutoff $\chi_R\colon\Sigma_0\to[0,1]$
equal to $1$ outside the punctured coordinate discs. In each disc take
$\chi_R$ radial, with $\chi_R=1$ for $u\le R$, $\chi_R=0$ for $u\ge 2R$
and $|\partial_u\chi_R|\le 2/R$.
Since $d_\nabla b=0$, Stokes' theorem gives
\[
 \left|\int_{\Sigma_0}\chi_R\operatorname{tr}((a^c-a)\wedge b)\right|
 =\left|\int_{\Sigma_0}d\chi_R\wedge\operatorname{tr}(\eta b)\right|
 \le C\|b\|_{L^2(R<u<2R)}\longrightarrow0.
\]
For a horizontal variation $v=(\xi,\varphi)$ the variation of the
flat connection is
$a_v=\xi-\xi^*+\lambda^{-1}\varphi+\lambda\varphi^*$.
Expanding $\operatorname{tr}(a_v\wedge a_w)$ as
in~\cite[Proposition~18]{HHT2025} gives~\eqref{eq:goldman-twistor-form}
for $\lambda\in\mathbb A_\varrho$. In particular, for $w=Iv$ the constant term is
\[
 \frac1{2\pi}[\lambda^0]\int_{\Sigma_0}\operatorname{tr}(a_v\wedge a_{Iv})
  =-\frac{i}{\pi}\int_{\Sigma_0}\operatorname{tr}
    (\xi^*\wedge\xi+\varphi\wedge\varphi^*)
  =-2g_t^{\mathrm{Hit}}(v,v)
\]
by~\eqref{eq:hitchin-l2-normalization}. Analytic continuation gives
\eqref{eq:goldman-twistor-form} on $\mathbb C^*$.

To prove~\eqref{eq:goldman-kirillov-reduction}, take Fuchsian variations $a,b$
with residues $[u_j,C_j]$ and $[v_j,C_j]$. By nonresonance we may choose
$\eta$ near $p_j$ with $d_\nabla\eta=-a$ and $\eta(p_j)=u_j$.
Since $a\wedge b=0$, Stokes' theorem reduces~\eqref{eq:goldman-pairing}
to the integrals of $\operatorname{tr}(\eta b)/(2\pi)$ over small clockwise
circles about the punctures. Their sum tends to
$-i\sum_j\operatorname{tr}(C_j[u_j,v_j])$, as claimed.
See also~\cite[Proposition~2.1, Section~5 and Theorem~6.1]{Boalch2001}.
\end{proof}

For $\lambda\in\mathbb A_\varrho$, the Fuchsian representatives of the deformed sections
have residues $C_j=tA_j=tR_j^+/\lambda$. They are nonresonant for small $t>0$.
By homogeneity of the Kirillov form and~\eqref{eq:quiver-meromorphic-form},
pulling back~\eqref{eq:goldman-kirillov-reduction} under
$(A_j)_j\mapsto(tA_j)_j$ gives
\begin{equation}\label{eq:scaled-goldman}
 t^{-1}\varpi_{\mathrm{Hit}}=-i\sum_j\kappa_{A_j}=\varpi_Q.
\end{equation}
Compatibility with the chart at infinity follows from symplectic
monodromy and conjugate duality. Comparing the coefficients of
$\lambda^{-1}$ at zero gives
$\Gamma_t^*\Omega_{I,t}^{\mathrm{Hit}}=t\Omega_{I,Q}$
(cf.\ Yae~\cite[Theorem~5.0.1]{Yae2026}).

\begin{proof}[Completion of the proof of Theorem~\ref{thm:tame-identification}]
The identification of the twistor lines gives
$s_t(\lambda,\cdot)=\operatorname{ev}_\lambda\circ\Gamma_t$.
Taking the constant term in the Laurent expansion~\eqref{eq:goldman-twistor-form}
of the twisted holomorphic symplectic form and
using~\eqref{eq:scaled-goldman}, we obtain
\begin{equation}\label{eq:metric-reconstruction}
 \widehat g_t(v,w)=-\tfrac12[\lambda^0](s_t^*\varpi_Q)(v,Iw).
\end{equation}
By Theorem~\ref{thm:twistor-deformation}, the right-hand side extends
real analytically in $(t,x)$ across $t=0$. Since $s_0(\cdot,x)$ is
the quiver twistor line through $x$, the reconstruction formula in
Section~\ref{subsec:resolved-one-arm} gives $\widehat g_0=g_Q$.

On a finite cover of $K$ by real-analytic charts, we complexify
$(t,x)$ and apply Cauchy estimates on smaller neighbourhoods. The
Taylor series then converges in every $C^m(K)$ norm on a common $t$-disc. Thus $\widehat g_t-g_Q=O(t)$
in each such norm, proving Theorem~\ref{thm:semiclassical-limit} for fixed punctures.
\end{proof}

\begin{remark}
Hitchin twistor lines form an open subset of the real holomorphic sections
by the deformation argument in~\cite[proof of Theorem~3.3]{HKLR1987}.
This subset is closed since the twistor lines are the constant sections
in the smooth product description of Section~\ref{subsec:resolved-one-arm}.
Since $\mathcal X_\theta$ is connected, it suffices to verify the identification
in Theorem~\ref{thm:tame-identification} at one point and continue along
paths, taking $t>0$ sufficiently small on each path.
For $\Phi=0$ one can use a Fuchsian system with unitary monodromy.
This argument was used in~\cite[Section~5.4]{HHT2025} for $r=2$ and $n=4$
with equal weights. Chambers without such
points might be reached by analytic continuation in the weights along a
family of Higgs bundles stable across the walls~\cite[Theorem~4.1]{KimWilkin2018}.
The proof given above has the advantage
of constructing the harmonic metric explicitly by loop group factorization
and describing its asymptotic behaviour near the punctures.
\end{remark}

For generic weights $\alpha$ and Higgs field $\Phi$, we expect the local
normal form of Lemma~\ref{lem:positive-puncture-normal-form} to hold for
stable strongly parabolic Higgs bundles on any punctured
compact Riemann surface, even when the underlying holomorphic bundle is
nontrivial.

\section{Universal expansions for arbitrary punctures}
\label{sec:more-punctures}

By~\eqref{eq:metric-reconstruction}, the Taylor coefficients of the
twistor lines $s_t$ determine those of $\widehat g_{t,\underline{p}}$. We will
compute the transition $\psi_{t,\underline{p}}$ in a free algebra before choosing a
matrix size, then evaluate it on the quiver arrows and solve for
$s_t$ by Laurent splitting. In this second step, universality means that
the same operations on the quiver data compute the metric in every rank.

\subsection{Parallel transport and the recursion in the number of punctures}
\label{subsec:puncture-insertion}

Normalize the $n\geq3$ ordered punctures $p_1,\ldots,p_n$ by
$p_1=0$, $p_2=1$ and $p_n=\infty$. The remaining points
$p_3,\ldots,p_{n-1}$ are distinct in $\mathbb C\setminus\{0,1\}$
and give coordinates on $M_{0,n}$.

Let $\mathfrak f_{n-1}$ be the free Lie algebra over $\mathbb Q$ on
$X_1,\ldots,X_{n-1}$, one generator for each finite puncture, and put
$X_\infty=-\sum_{i<n}X_i$. Its universal enveloping algebra is the
free associative algebra
\[
 U(\mathfrak f_{n-1})=\mathbb Q\langle X_1,\ldots,X_{n-1}\rangle.
\]
Every tuple of matrices $A_i\in\operatorname{End}(\mathbb C^r)$ determines
a unique unital algebra homomorphism $X_i\mapsto A_i$.
We extend scalars to $\mathbb C$ and complete by word length, evaluating
series on matrices coefficient by coefficient in $t$.
The universal Fuchsian system is
\begin{equation}
 d\mathcal L+t\Omega_{\underline{p}}\mathcal L=0,\qquad
 \Omega_{\underline{p}}=\sum_{i=1}^{n-1}X_i\omega_i,\qquad
 \omega_i=\frac{dz}{z-p_i}.
 \label{eq:puncture-universal-system}
\end{equation}

We keep the products of letters formal and take iterated integrals along a
chosen path $\gamma$ from an ordinary point $b$ to $z$ as coefficients. Set
$I_\gamma(\varnothing)=1$ for the empty word and, for $w=i_1\cdots i_k$
nonempty, put
\[
 I_\gamma(w)=\int_{0<u_1<\cdots<u_k<1}
       \gamma^*\omega_{i_1}(u_1)\cdots\gamma^*\omega_{i_k}(u_k).
\]
Then the solution with $\mathcal L(b;t)=1$ is
\begin{equation}
 \mathcal L(z;t)
 =1+\sum_{k\geq1}(-t)^k\sum_{i_1,\ldots,i_k=1}^{n-1}
     I_\gamma(i_1\cdots i_k)X_{i_k}\cdots X_{i_1}.
 \label{eq:puncture-chen-solution}
\end{equation}
The letters occur in reverse order because $\Omega_{\underline{p}}$ acts by left
multiplication in~\eqref{eq:puncture-universal-system}. Writing
$\mathcal L(z;t)=\sum_{k\geq0}t^k\mathcal L_k(z)$, we obtain
\begin{equation}
 \mathcal L_0=1,\qquad
 \mathcal L_k(z)=-\int_b^z\Omega_{\underline{p}}(w)\mathcal L_{k-1}(w),\qquad k\geq1.
 \label{eq:puncture-picard}
\end{equation}

\begin{definition}
The standard Hopf algebra coproduct on $U(\mathfrak f_{n-1})$ is
determined by $\Delta X_i=X_i\otimes1+1\otimes X_i$. It extends to
the completion with values in the completed tensor product.
A series $U$ with constant term $1$ is \emph{group-like} if
$\Delta U=U\otimes U$. A series $P$ is \emph{primitive} if
$\Delta P=P\otimes1+1\otimes P$.
\end{definition}

The primitive elements form the completion of $\mathfrak f_{n-1}$
by degree~\cite{Reutenauer1993}. In particular, if $U$ is group-like,
then $\log U$ is primitive, since $U\otimes1$ and $1\otimes U$ commute.

At each puncture $p_i$ (with $X_n=X_\infty$), fix a nonzero tangent vector $v_i$ and a local
coordinate $w$ with $w(p_i)=0$ and $dw(v_i)=1$. We write $\mathcal L^i$
for the solution of $d\mathcal L^i+t\Omega_{\underline{p}}\mathcal L^i=0$ normalized
at $p_i$ by $\mathcal L^i=P_i(w)w^{-tX_i}$,
where $P_i$ is holomorphic at $0$ and $P_i(0)=1$. We take $\log w$ real
for $w>0$. The regularized transport from $p_i$
to $p_j$ is $(\mathcal L^j)^{-1}\mathcal L^i$ after continuation along the chosen path.

\begin{proposition}[Universal transport]
\label{prop:puncture-universal-transport}
The series $\mathcal L(z;t)$ in~\eqref{eq:puncture-chen-solution} is group-like.
Each coefficient $\mathcal L_k(z)$ is a homogeneous noncommutative polynomial
of word degree $k$ with scalar coefficients given by iterated integrals of
length $k$. For $r\times r$ matrices $A_i$, the series obtained by setting
$X_i=A_i$ converges for all $t\in\mathbb C$ to the parallel frame of
$d+t\sum_i A_i\omega_i$ normalized at $b$.

The series for $(\mathcal L^j)^{-1}\mathcal L^i$ is also group-like. Its coefficient of $t^k$
is given by regularized iterated integrals of length $k$.
After matrix substitution the series converges for sufficiently small
$|t|$, uniformly for bounded tuples $(A_i)$ and configurations in compact
subsets of $M_{0,n}$ with compatible local choices of paths and tangent vectors.
\end{proposition}

\begin{proof}
Picard iteration gives~\eqref{eq:puncture-chen-solution}. The coefficients
satisfy the shuffle relations for iterated integrals, so $\mathcal L$ is
group-like by~\cite[Corollary~3.5]{Brown2004Hyperlogarithms}. After substitution,
the series is bounded term by term by the exponential series for
$\exp(|t|\int_\gamma\|\sum_i A_i\omega_i\|)$.
Removing the powers of the local coordinates at the endpoints and taking
limits coefficientwise preserves the shuffle identities.
For bounded $A_i$ and sufficiently small $|t|$,
$\|(m+t\operatorname{ad}A_i)^{-1}\|\leq 2/m$ for all $m\geq1$.
Thus the recursion~\eqref{eq:levelt-recursion} gives $P_i$ holomorphic
in $w$ and $t$ on uniform discs, since the punctures stay separated.
Comparing the two solutions at an ordinary point gives the asserted convergence.
\end{proof}

The regularized transport $(\mathcal L^j)^{-1}\mathcal L^i$ is a generalized
associator. If we fix the tangent vectors in the coordinates $z$ at finite
punctures and $1/z$ at infinity, its coefficients are multiple polylogarithms
of the puncture positions. With compatible normalizations, concatenation of paths
corresponds to multiplication of these series.
For three punctures we obtain the Knizhnik--Zamolodchikov (KZ) system.
Regularized transport from $0$ to $1$ gives the inverse of the Drinfeld
associator used in Section~\ref{sec:associator}. For generalized
associators and their single-valued counterparts,
see~\cite{BrownDupont2023}.

To compute transport recursively in the number of punctures,
write $\Omega_n=\Omega_{\underline{p}}$ and
$\mathcal L^{(n)}(z;t)=\sum_{k\geq0}t^k\mathcal L_k^{(n)}(z)$
for the series in~\eqref{eq:puncture-chen-solution}. To add a finite
pole at $p_*$, adjoin a free letter $B$ as
the coefficient of $dz/(z-p_*)$ in $\Omega_{n+1}$ and replace $X_\infty$
by $X_\infty-B$.
We factor out the known frame to isolate the contribution of the new pole.

\begin{proposition}[Puncture insertion]
\label{prop:puncture-insertion}
The parallel frame of $d+t\Omega_{n+1}$ normalized at $b$ is
\begin{equation}
 \begin{aligned}
 \mathcal L^{(n+1)}&=\mathcal L^{(n)}\mathcal V,
 &\mathcal K_{p_*}&=(\mathcal L^{(n)})^{-1}B\mathcal L^{(n)},\\
 d\mathcal V&=-t\mathcal K_{p_*}\frac{dz}{z-p_*}\mathcal V,
 &\mathcal V(b)&=1.
 \end{aligned}
 \label{eq:puncture-insertion-transport}
\end{equation}
Writing $\mathcal K_{p_*}=\sum_{q\geq0}t^qK_q$ and
$\mathcal V=\sum_{k\geq0}t^k\mathcal V_k$, one obtains
\begin{equation}
 \begin{gathered}
 \mathcal V_0=1,\qquad
 \mathcal V_k(z)=-\int_b^z\frac{dw}{w-p_*}
                \sum_{q=0}^{k-1}K_q(w)\mathcal V_{k-1-q}(w),\\
 \mathcal L_k^{(n+1)}=\sum_{\ell=0}^k\mathcal L_\ell^{(n)}\mathcal V_{k-\ell}.
 \end{gathered}
 \label{eq:puncture-insertion-coefficients}
\end{equation}
Endpoint regularization gives the generalized associators for the new
configuration.
\end{proposition}

\begin{proof}
Substituting $\mathcal L^{(n+1)}=\mathcal L^{(n)}\mathcal V$
in~\eqref{eq:puncture-universal-system} gives
\eqref{eq:puncture-insertion-transport}, and comparison of coefficients
gives~\eqref{eq:puncture-insertion-coefficients}.
Proposition~\ref{prop:puncture-universal-transport} justifies
regularization at the endpoints.
\end{proof}

\subsection{The transition map and its lift to the quiver}
\label{subsec:puncture-reality}

Fix the configuration $\underline{p}$ and choose an affine coordinate in which all
punctures are finite. We suppress $\underline{p}$ in the transition map $\psi_{t,\underline{p}}$.
The flat connections associated with~\eqref{eq:initial-lambda-connection}
and~\eqref{eq:negative-lambda-connection} have residues $tA_j$ on
$\Sigma$ and $-tB_j$ on $\bar\Sigma$, respectively, with
$A_n=-\sum_{j<n}A_j$ and $B_n=-\sum_{j<n}B_j$.
Let $F_b^\pm$ be their parallel frames with $F_b^\pm(b)=\mathbf1$
at the same base point $b$, and let $\Psi_j^\pm$ be the local
frames normalized as in~\eqref{eq:deformation-local-normal-form}.
Continue the frames along the same underlying paths. For each sign,
$F_b^\pm$ and $\Psi_j^\pm$ solve the same system, so the matrix
$C_j^\pm=(\Psi_j^\pm)^{-1}F_b^\pm$ is independent of $z$.
The based loops satisfy the same ordered product relation on both
Riemann surfaces. Their orientation on the conjugate Riemann surface is negative, which
cancels the minus sign in its connection. Thus
\begin{equation}
 \begin{gathered}
 M_j^+(t,A)=(C_j^+)^{-1}e^{-2\pi itA_j}C_j^+,\qquad
 M_j^-(t,B)=(C_j^-)^{-1}e^{-2\pi itB_j}C_j^-,\\
 \phi_t^+(A)=\bigl((C_j^+)^{-1}A_jC_j^+\bigr)_{j<n},\qquad
 \phi_t^-(B)=\bigl((C_j^-)^{-1}B_jC_j^-\bigr)_{j<n}.
 \end{gathered}
 \label{eq:puncture-monodromy-map}
\end{equation}
The individual matrices depend on $b$. Moving $b$ and the based loops
along a path conjugates all monodromies of each system by the same
parallel transport, leaving their simultaneous conjugacy class unchanged.
We keep $b$ fixed and suppress it in $\phi_t^\pm$.

The maps $\phi_t^\pm$ reduce to the identity at $t=0$.
Equation~\eqref{eq:deformation-reality-map} therefore also defines
$\psi_t=(\phi_t^+)^{-1}\circ\phi_t^-$ as a formal substitution in the free noncommuting variables
$A_1,\ldots,A_{n-1}$.

\begin{proposition}[Single-valued comparison]
\label{prop:single-valued-puncture-comparison}
For $B=\psi_t^{-1}(A)$, the universal series
\begin{equation}\label{eq:single-valued-puncture-series}
 \mathcal S_{t,A}(z,\bar z)
   =F_b^+(t,A;z)F_b^-(t,B;\bar z)^{-1}
\end{equation}
is single-valued on the punctured sphere, equals $1$ at $b$, and satisfies
\begin{equation}\label{eq:single-valued-puncture-equations}
 \partial_z\mathcal S_{t,A}
   =-t\sum_j\frac{A_j}{z-p_j}\mathcal S_{t,A},\qquad
 \partial_{\bar z}\mathcal S_{t,A}
   =-t\mathcal S_{t,A}\sum_j\frac{B_j}{\bar z-\bar p_j}.
\end{equation}
The inverse transition is
\[
 (\lambda,A)\longmapsto(\mu,B)=(\lambda^{-1},\psi_t^{-1}(A)),
\]
where $A\mapsto B$ is Brown's single-valued comparison normalized at $b$.
\end{proposition}
\begin{proof}
Continuation around the $j$th loop replaces $F_b^\pm$ by $F_b^\pm M_j^\pm$.
Thus~\eqref{eq:single-valued-puncture-series} is single-valued if and only if
$M_j^+(t,A)=M_j^-(t,B)$ for all $j$. With the frames fixed at $b$,
this is precisely $A=\psi_t(B)$ by~\eqref{eq:deformation-reality-map}.
Passing to simultaneous conjugacy classes
gives~\eqref{eq:residue-deligne-gluing}. Differentiating
\eqref{eq:single-valued-puncture-series} gives~\eqref{eq:single-valued-puncture-equations}.

Set $X_j=-tA_j$ and $X'_j=-tB_j$. Brown~\cite[Eq.~(7.7) and Theorem~8.1]{Brown2004Hyperlogarithms} solves the same monodromy
problem using a tangential base point.
Write $\mathcal S_{\mathrm{tan}}$
for his solution with right-hand alphabet $Y$. After imposing
$\sum_jX_j=0$, the holomorphic system is regular at infinity and has
trivial monodromy there. Single-valuedness of $\mathcal S_{\mathrm{tan}}$
forces trivial monodromy of its antiholomorphic factor there as well.
This monodromy is conjugate to $\exp(2\pi i\sum_jY_j)$, so the formal
logarithm gives $\sum_jY_j=0$. Thus Brown's comparison preserves the
zero-sum residue relation.

Set $H=\mathcal S_{\mathrm{tan}}(b)$. Then $\mathcal S_{\mathrm{tan}}H^{-1}$
equals $1$ at $b$ and has right-hand alphabet $(HY_jH^{-1})_j$.
Simultaneous conjugation preserves its zero-sum relation.
Uniqueness of the formal monodromy comparison near $B=A$ identifies
this alphabet with $X'$. After matrix evaluation the identity
holds for sufficiently small $t$ by convergence of the transports.
\end{proof}

In the formal expansions below, $A$ denotes the tuple of input variables.
For a noncommutative polynomial $P$, put
$P^\sharp(A)=P(A_1^*,\ldots,A_{n-1}^*)^*$. This conjugates the
coefficients and reverses each word. For real $t$, the inverse adjoints
of the parallel frames on $\Sigma$ solve the corresponding equation
on $\bar\Sigma$. With reflected paths and tangent vectors we obtain
$C_j^-=(C_j^{+\sharp})^{-1}$. Consequently
$\phi_t^-=(\phi_t^+)^\sharp$ and
$\psi_t^\sharp=\psi_t^{-1}$.

Write the transition as
\[
 \psi_t(A)=A+\sum_{k\geq1}t^k\psi_k(A).
\]
Write $[t^k]$ for the coefficient of $t^k$. By~\eqref{eq:puncture-monodromy-map},
the coefficients $\phi_k^\pm=[t^k]\phi_t^\pm$ are given by
\[
 \phi_k^\pm(A)_j=[t^k]\bigl((C_j^\pm)^{-1}A_j C_j^\pm\bigr),
 \qquad j<n.
\]
Since $\phi_t^+=\mathrm{id}+O(t)$, comparing coefficients of $t^k$ in
$\phi_t^+\circ\psi_t=\phi_t^-$ gives the recursion
\begin{equation}
 \psi_k(A)=\phi_k^-(A)-[t^k]\phi_t^+
       \left(A+\sum_{\ell=1}^{k-1}t^\ell\psi_\ell(A)\right),
 \qquad k\geq1.
 \label{eq:puncture-reality-recursion}
\end{equation}

\begin{definition}\label{def:puncture-periods}
Locally in $[\underline{p}]$, fix the affine coordinate, the base point $b$, the paths,
the tangent vectors and the branches of the logarithm used to define $C_j^\pm$.
Set $\mathscr P_0(\underline{p})=\mathbb Q$ and, for $k\geq1$, define
\[
 \mathscr P_k(\underline{p})=\operatorname{span}_{\mathbb Q}
 \{I_1\cdots I_m : m\geq1,\ k_1+\cdots+k_m=k\},
\]
where each $I_a$ is a regularized iterated integral of length $k_a$
along one of these paths or the complex conjugate of such an integral.
Thus $\mathscr P_k(\underline{p})\mathscr P_\ell(\underline{p})\subseteq\mathscr P_{k+\ell}(\underline{p})$.
We do not assume that $\sum_k\mathscr P_k(\underline{p})$ is direct.
\end{definition}

\begin{proposition}[Universal coefficients of the transition map]
\label{prop:puncture-reality-coefficients}
For fixed $n,k$, the coefficient $\psi_k$ in~\eqref{eq:puncture-reality-recursion} is a tuple of finite Lie
polynomials of word degree $k+1$, with scalar coefficients in
$\mathscr P_k(\underline{p})$. Its formula is independent of rank and weights. On
compact sets of residue matrices it is the Taylor coefficient of the analytic map
\eqref{eq:deformation-reality-map}.
\end{proposition}

\begin{proof}
In each transport $C_j^\pm$, the coefficient of $t^k$ has both word degree
and integration length $k$. Inversion preserves both degrees.
The additional letter $A_j$ in~\eqref{eq:puncture-monodromy-map}
increases the word degree by one without changing the integration length.
Substituting a correction of order $\ell$ for a residue increases
both degrees by $\ell$, so the degree assertion follows by induction
in~\eqref{eq:puncture-reality-recursion}. If $C$ is group-like, then
\[
 \Delta(C^{-1}A_jC)
   =(C^{-1}A_jC)\otimes 1+1\otimes(C^{-1}A_jC).
\]
Thus the components of $\phi_t^\pm$ are Lie series. The recursion
uses only sums and substitutions of Lie polynomials, so each $\psi_k$
has Lie polynomial components as well. Convergence follows
from regularized transport and the analytic inverse function theorem.
\end{proof}

We now evaluate the transition on the star-shaped quiver with central
space $V=\mathbb C^r$, $r\geq2$, and levels $\theta$ determined by the
generic weights $\alpha$ in~\eqref{eq:quiver-levels}. Assume
$\mathcal X_\theta\ne\varnothing$. For $\lambda\in\mathbb A_\varrho$,
the rescaled residue
$A_j=-Q_j^+P_j^+/\lambda+\alpha_{j,1}\mathbf1$ in~\eqref{eq:deformation-model-residues}
depends only on the maps $Q_j^+=Q_{j,r-1}^+$ to $V$ and $P_j^+=P_{j,r-1}^+$ from $V$.

\begin{lemma}[Lift to the terminal arrows]
\label{lem:puncture-quiver-lift}
Extend $\psi_t$ to the last residue by the zero-sum relation. For every
puncture, the group-like series
\begin{equation}
 g_j(t,A)=C_j^+(t,\psi_t(A))C_j^-(t,A)^{-1}=1+O(t)
 \quad\hbox{satisfies}\quad
 \psi_t(A)_j=g_jA_jg_j^{-1}.
 \label{eq:puncture-lift-conjugator}
\end{equation}
Its coefficient of $t^k$ has word degree $k$ and scalar coefficients in
$\mathscr P_k(\underline{p})$. For $A_j$ as above, the transformation
\begin{equation}
 Q_j^+\longmapsto g_jQ_j^+,\qquad P_j^+\longmapsto P_j^+g_j^{-1}
 \label{eq:puncture-lift-arrows}
\end{equation}
with all other maps fixed preserves the complex moment equations,
sends each nested image subspace $L_j^k$ to $g_jL_j^k$, and induces
$\psi_t$ on rescaled residue tuples modulo simultaneous conjugation.
It is equivariant under the quiver gauge group.
\end{lemma}

\begin{proof}
For $j<n$, substituting~\eqref{eq:puncture-monodromy-map} in
$\phi_t^+\circ\psi_t=\phi_t^-$ gives~\eqref{eq:puncture-lift-conjugator}.
The ordered product relation determines the last monodromy from
the first $n-1$ on both sides. Taking its formal logarithm and dividing
by $-2\pi it$ gives the same identity for $j=n$, as
in~\eqref{eq:last-monodromy-class}.

The degree count in Proposition~\ref{prop:puncture-reality-coefficients}
applies to the substitution in~\eqref{eq:puncture-lift-conjugator}.
The transports on
both Riemann surfaces remain group-like under inversion and Lie substitution. Hence
$g_j$ is group-like and $\log g_j$ is a Lie series.
Since~\eqref{eq:puncture-lift-arrows} leaves $P_j^+Q_j^+$ unchanged, it
preserves the internal moment equations. The central moment is preserved
because
\[
 \sum_jg_jQ_j^+P_j^+g_j^{-1}
 =-\lambda\sum_j\psi_t(A)_j
           +\lambda\sum_j\alpha_{j,1}\mathbf1
 =\lambda\sum_j\alpha_{j,1}\mathbf1.
\]
Each composition of forward arrows ending at the centre acquires the factor
$g_j$ on the left, as claimed. The universal formulas commute with
simultaneous conjugation at the centre. Internal changes of basis commute
with the lift by the arrow formulas. For traceless inputs the evaluated
transports and $g_j$ have determinant one, since their logarithms are
traceless Lie series.
\end{proof}

\subsection{Twistor lines and the metric}
\label{subsec:puncture-reconstruction}
\label{subsec:universal-geometric-coefficients}

Fix $x\in\mathcal X_\theta$ and choose a representative
$(\mathsf q,\mathsf p)$ depending real analytically on $x$ locally.
By Theorem~\ref{thm:tame-identification}, the section $s_t(\cdot,x)$
of Theorem~\ref{thm:twistor-deformation} with $c_+=c_-=0$ is the Hitchin
twistor line through $\Gamma_t(x)$ for sufficiently small $t>0$.
Let $u_+(t,\lambda)$ and $u_-(t,\mu)$ denote its two slice coordinates.
For $\lambda\in\mathbb A_\varrho$, we compare them in the slice at zero.
Since $u_-(t,0)=0$, the quotient $u_-(t,\mu)/\mu$ is holomorphic
and $O(t)$ on $|\mu|\leq1$. Thus by Proposition~\ref{prop:transition-recursion},
\begin{equation}
 w(t,\mu)=T_{\mu^{-1}}\bigl(u_-(t,\mu)\bigr)
 \label{eq:section-at-infinity}
\end{equation}
extends holomorphically to $|\mu|<\varrho$.
Write $c_\lambda$ for the map from the positive slice to residue classes
in~\eqref{eq:deformation-transition}. Express the transition $\psi_t$ in
this slice by
\[
 F_t(\lambda,h)=c_\lambda^{-1}\bigl(\psi_t(c_\lambda(h))\bigr).
\]
Then~\eqref{eq:deformation-gluing-equation} becomes
\begin{equation}
 u_+(t,\lambda)-w(t,\lambda^{-1})
 =F_t\bigl(\lambda,w(t,\lambda^{-1})\bigr)-w(t,\lambda^{-1}),
 \label{eq:gluing-in-zero-chart}
\end{equation}
where $F_0(\lambda,h)=h$. Hence the coefficient of $t^k$ on the right
depends only on the coefficients of $w$ of order less than $k$.
As $u_+(t,0)=0$ and $w(t,\lambda^{-1})$ is holomorphic at $\lambda=\infty$,
the projections $\Pi_{>0}$ and $\Pi_{\leq0}$ onto positive and nonpositive
powers of $\lambda$ recover $u_+(t,\lambda)$ and $-w(t,\lambda^{-1})$, respectively.

\begin{theorem}[Recursion for the twistor lines and the metric]
\label{thm:puncture-reconstruction}
Fix $[\underline{p}]\in M_{0,n}$ and $x\in\mathcal X_\theta$. For the twistor line
through $\Gamma_t(x)$, write
\[
 u_\pm=\sum_{k\geq1}t^ku_\pm^{(k)},\qquad
 w(t,\mu)=T_{\mu^{-1}}(u_-(t,\mu))=\sum_{k\geq1}t^kw_k(\mu).
\]
\begin{enumerate}
\item For $k\geq1$, the transition $F_t(\lambda,\cdot)=c_\lambda^{-1}\circ\psi_t\circ c_\lambda$
determines the coefficients recursively by
\begin{equation}
 \begin{gathered}
 b_k(\lambda)=[t^k]\,F_t\!\left(\lambda,
            \sum_{\ell=1}^{k-1}t^\ell w_\ell(\lambda^{-1})\right),\\
 u_+^{(k)}(\lambda)=(\Pi_{>0}b_k)(\lambda),\qquad
 w_k(\lambda^{-1})=-(\Pi_{\leq0}b_k)(\lambda).
 \end{gathered}
 \label{eq:puncture-section-splitting}
\end{equation}
The real structure gives $u_-^{(k)}(\mu)=j u_+^{(k)}(-\bar\mu)$,
with $j$ as in~\eqref{eq:model-twistor-line}.

\item The metric coefficient at order $k$ uses only
$v_k=[\lambda^1]b_k\in H_x$. Write its arrow components as
$(v^q_{k,e},v^p_{k,e})_e$ and let $d_X$ denote differentiation on
$\mathcal X_\theta$ at fixed $\underline{p}$. Then
\begin{equation}
 \begin{split}
 \widehat g_{t,\underline{p}}&=g_Q+\sum_{k\geq1}t^kU_{k,\underline{p}},\\
 U_{k,\underline{p}}&=-\frac{i}{2}\sum_e\operatorname{tr}
  \bigl(d_X\mathsf q_e\wedge d_Xv^p_{k,e}
       +d_Xv^q_{k,e}\wedge d_X\mathsf p_e\bigr)(\cdot,I\cdot).
 \end{split}
 \label{eq:puncture-metric-coefficients}
\end{equation}
\item For fixed $n,k$, the same finite operations on the quiver data
give the coefficients in every rank. The scalar factors depending on
the punctures lie in $\mathscr P_k(\underline{p})$. The twistor lines and the metric
are independent of the representatives, slices and transport paths.

\item In local slice coordinates the lines depend real analytically on
$(t,[\underline{p}],x)$ across $t=0$, as does $\widehat g_{t,\underline{p}}$, with
$\widehat g_{0,\underline{p}}=g_Q$. For compact $C\subset M_{0,n}$ and
$K\subset\mathcal X_\theta$, a single $\epsilon_{C,K}>0$ gives
convergence of their Taylor series in every $C^m(C\times K)$ norm
for $|t|<\epsilon_{C,K}$.
\end{enumerate}
\end{theorem}

\begin{proof}
Since $F_t(\lambda,h)-h=O(t)$, truncating $w$ after order $k-1$
does not change the order-$k$ term on the right of~\eqref{eq:gluing-in-zero-chart}.
The truncated $w$ has no order-$k$ term, so
\[
 u_+^{(k)}(\lambda)-w_k(\lambda^{-1})=b_k(\lambda).
\]
The two summands have disjoint Laurent powers. Projecting gives
\eqref{eq:puncture-section-splitting}.
The slices satisfy $j\Psi_{+,x}(\lambda,h)=\Psi_{-,x}(-\bar\lambda,jh)$.
The formula for $u_-^{(k)}$ follows from~\eqref{eq:reflection-of-residues}.

To compute $b_k$, set $h=\sum_{\ell=1}^{k-1}t^\ell w_\ell(\lambda^{-1})$
as in~\eqref{eq:puncture-section-splitting}. Since $\mu_{\mathbb C}$ is quadratic
and $\eta_+(h)=O(t^2)$, comparing coefficients in
$L_x\eta_+(h)=\mu_{\mathbb C}(h+J_x\eta_+(h))$ determines
$\eta_+(h)$ recursively.
Apply~\eqref{eq:puncture-lift-arrows} to $\Psi_{+,x}(\lambda,h)$
and denote the result by $(\widetilde Q^+,\widetilde P^+)$. These arrows
represent the required residue class but may lie outside the slice.
By Lemmas~\ref{lem:holomorphic-slice}
and~\ref{lem:puncture-quiver-lift}, there is a unique small
$\xi=\sum_{m\geq1}t^m\xi_m\in\mathfrak g_{\mathbb C}$ such that
\[
 \Psi_{+,x}(\lambda,F_t(\lambda,h))=(\widetilde Q^+,\widetilde P^+)\cdot\exp(\xi).
\]
For $1\leq m\leq k$, put
\[
 E_m=[t^m]\left((\widetilde Q^+,\widetilde P^+)
        \cdot\exp\left(\sum_{\ell=1}^{m-1}t^\ell\xi_\ell\right)\right).
\]
Restoring $\xi_m$ adds $(D_x+\lambda J_x)\xi_m$ at this order.
The slice correction lies in $\operatorname{im}J_x$, which both
$D_x^*$ and $\Pi_x$ annihilate. Applying these operators gives
\[
 \xi_m=-L_x^{-1}D_x^*E_m,\qquad b_k=\Pi_x E_k.
\]
For fixed $x$, the positive definite operator $L_x=D_x^*D_x$ needs to be
inverted only once, independently of the order of the expansion.

At order $a$ the scalar coefficients of the lift belong to
$\mathscr P_a(\underline{p})$ by Lemma~\ref{lem:puncture-quiver-lift}. All other
operations above use only the quiver data, Laurent projections and
rational numerical factors. Since
$\mathscr P_a(\underline{p})\mathscr P_b(\underline{p})\subseteq\mathscr P_{a+b}(\underline{p})$,
induction gives finite Laurent polynomials $b_k$ with scalar coefficients
in $\mathscr P_k(\underline{p})$. This space is closed under complex conjugation,
so the same holds in both charts.

Since $u_+(t,0)=0$, we have $\eta_+(u_+(t,\lambda))=O(\lambda^2)$.
Thus the quiver maps along the section satisfy
\[
 \begin{aligned}
 Q^+&=\mathsf q+\lambda\left(\mathsf p^*+\sum_{k\geq1}t^kv_k^q\right)+O(\lambda^2),\\
 P^+&=\mathsf p+\lambda\left(-\mathsf q^*+\sum_{k\geq1}t^kv_k^p\right)+O(\lambda^2).
 \end{aligned}
\]
Equations~\eqref{eq:scaled-goldman} and~\eqref{eq:metric-reconstruction} give
\[
 \widehat g_{t,\underline{p}}=-\tfrac12[\lambda^0]
 \left(\frac{i}{\lambda}\sum_e\operatorname{tr}
 (d_XQ_e^+\wedge d_XP_e^+)\right)(\cdot,I\cdot).
\]
Substitution gives~\eqref{eq:puncture-metric-coefficients}. The complex
structure $I$, the factor $i$ in $\Omega_{I,E}$ and the adjoints are
part of the quiver geometry. The scalar coefficients in $\mathscr P_k(\underline{p})$
come from transport. Differentiating in $x$, including the derivative
$d_X L_x^{-1}=-L_x^{-1}(d_X L_x)L_x^{-1}$, leaves these coefficients
unchanged.

Locally in $[\underline{p}]$, ordinary and regularized transport depend holomorphically
on the residues and puncture positions, $p_j$ on $\Sigma$ and $\bar p_j$
on $\bar\Sigma$. The implicit function theorem in the proof of
Theorem~\ref{thm:twistor-deformation} thus gives joint real analyticity
in $(t,[\underline{p}],x)$. The estimates in Section~\ref{sec:tameness} are locally
uniform in $[\underline{p}]$. On disjoint discs of fixed radius the holomorphic
remainders are uniformly bounded, and the points of $T^*\operatorname{Flag}(V)$
in Proposition~\ref{prop:puncture-factorization} remain in a compact set.

Thus for small $t>0$ the sections are Hitchin twistor lines. By uniqueness
of the adapted harmonic metric, the sections and metrics agree on overlaps
and so do their analytic extensions. As in the proof
of Theorem~\ref{thm:tame-identification}, Cauchy estimates on a finite
cover of $C\times K$ give convergence in every $C^m$ norm on a common
$t$-disc independent of $m$.
\end{proof}

\begin{remark}
For $c>0$, the scaling $S_c$ of Lemma~\ref{lem:quiver-dimension-scaling}
satisfies $\Gamma_t^{c\alpha}\circ S_c=\Gamma_{ct}^\alpha$
by~\eqref{eq:scaling-map}. Comparing Taylor coefficients gives
\begin{equation}
 S_c^*\widehat g_t^{c\alpha}=c\widehat g_{ct}^\alpha,\qquad
 S_c^*U_k^{c\alpha}=c^{k+1}U_k^\alpha.
 \label{eq:metric-weight-homogeneity}
\end{equation}
\end{remark}

\begin{remark}[Coalescing punctures]
\label{rem:puncture-collision}
For poles $a,a+\varepsilon$ with connection residues $tB,tC$, the
outer connection converges away from $a$ to one with residue $t(B+C)$. In the inner coordinate
$w=(z-a)/\varepsilon$, the system is
\[
 d+t\left(B\frac{dw}{w}+C\frac{dw}{w-1}
     +\varepsilon\sum_jA_j\frac{dw}{a+\varepsilon w-p_j}\right).
\]
Its limit is the three-puncture KZ system. On compact subsets of the inner
and outer domains these limits describe transport as the poles coalesce. The
estimates give no uniform metric expansion at the collision divisor.
\end{remark}

\begin{proof}[Proof of Theorems~\ref{thm:semiclassical-limit} and~\ref{thm:universal-metric-expansion}]
In Section~\ref{subsec:global-tame-solution} we established the metric limit
for fixed punctures. The real-analytic dependence on $(t,[\underline{p}],x)$ and the
uniform convergence on compact sets proved in Theorem~\ref{thm:puncture-reconstruction}
complete the proof of Theorem~\ref{thm:semiclassical-limit}.
The recursion for $U_{k,\underline{p}}$ in the same theorem proves
Theorem~\ref{thm:universal-metric-expansion}.
\end{proof}

\section{Universal Hamiltonians and metric corrections}
\label{sec:metric-corrections}

The proof of Theorem~\ref{thm:main-universal-hamiltonians} constructs
the Hamiltonians as cyclic words before choosing a matrix rank.
The first two Hamiltonians will give $U_{1,\underline{p}}$ and $U_{2,\underline{p}}$
in~\eqref{eq:semiclassical-expansion}.

\subsection{Hamiltonians at every order}
\label{subsec:universal-hamiltonians}

Fix a representative $\underline{p}$ of $[\underline{p}]\in M_{0,n}$ and write $\psi_t=\psi_{t,\underline{p}}$ for the transition
determined by $\phi_t^+\circ\psi_t=\phi_t^-$.
Work in the free associative algebra
$\mathscr A=\mathbb C\langle A_1,\ldots,A_{n-1}\rangle$ and put
$A_n=-\sum_{i<n}A_i$. The substitution $\psi_t^*P=P\circ\psi_t$ has
formal logarithm
\[
 \mathscr D_t=\log(\psi_t^*)=\sum_{k\geq1}t^kD_k.
\]
Since $\psi_0=\mathrm{id}$, the series
\[
 (\psi_t^*)^u=\sum_{m\geq0}\binom{u}{m}
                   (\psi_t^*-\mathrm{id})^m
\]
is polynomial in $u$ modulo any power of $t$. It preserves products
for all nonnegative integers $u$, hence for all $u$. Differentiating
at $u=0$ shows that $\mathscr D_t$ is a derivation.
Substitution by $\psi_t$ preserves Lie series. Each term of order
$\ell$ substituted for a letter raises the word degree by $\ell$.
By Proposition~\ref{prop:puncture-reality-coefficients} and
$\mathscr P_a(\underline{p})\mathscr P_b(\underline{p})\subseteq\mathscr P_{a+b}(\underline{p})$,
$D_k(A_j)$ is therefore a homogeneous Lie polynomial of degree $k+1$
with coefficients in $\mathscr P_k(\underline{p})$.

Write $\operatorname{tr}P$ for the image of $P$ in the vector space of
cyclic words $\mathscr A/[\mathscr A,\mathscr A]$, where the denominator
is the linear span of commutators. In every rank, matrix substitution
followed by ordinary trace factors through this quotient.

\begin{lemma}\label{lem:commutator-primitive}
Let $D_k=[t^k]\log(\psi_t^*)$ for $k\geq1$.
For $1\leq j\leq n$ there is a homogeneous polynomial
$\eta_{j,k}$ of degree $k$ such that
\[
 D_k(A_j)=[A_j,\eta_{j,k}].
\]
The coefficients of $\eta_{j,k}$ can be chosen as rational linear
combinations of those of $D_k(A_j)$.
\end{lemma}

\begin{proof}
By~\eqref{eq:puncture-lift-conjugator}, $\psi_t^*$ fixes every cyclic
word $\operatorname{tr}(A_j^{m+1})$. Applying $D_k$ gives
\[
 0=D_k\operatorname{tr}(A_j^{m+1})
   =(m+1)\operatorname{tr}\bigl(A_j^mD_k(A_j)\bigr)
 \qquad(m\geq0).
\]
Take $m>k+1$. Since $D_k(A_j)$ is homogeneous of degree $k+1$,
Proposition~A.2 of~\cite{AKKN2018} gives the required
commutator for any nonzero degree-one element $A_j$, including
$A_n=-\sum_{i<n}A_i$.
In the word bases, $\eta\mapsto[A_j,\eta]$ has an integer matrix,
so Gaussian elimination gives a rational right inverse on its image.
\end{proof}

We recover the Hamiltonian by cyclic differentiation
as in~\cite{AKKN2018}. For each occurrence of $A_i$ in a cyclic word,
delete that letter and read the remaining word starting immediately
after it. The sum is the cyclic derivative with respect to $A_i$.
For $H=\operatorname{tr}P$,
\[
 dH=\sum_i\operatorname{tr}\bigl((\partial_{A_i}H)dA_i\bigr).
\]
If $G_1,\ldots,G_q$ are homogeneous polynomials of degree $d$ in the
free generators $A_1,\ldots,A_q$ and $\sum_i[A_i,G_i]=0$, then
\begin{equation}\label{eq:cyclic-gradient-primitive}
 H=\frac1{d+1}\operatorname{tr}\sum_iA_iG_i,
 \qquad \partial_{A_i}H=G_i.
\end{equation}
Indeed, the commutator identity says that $\sum_iA_iG_i$ is invariant
under moving the first letter to the end, so all $d+1$ positions
contribute equally to its cyclic derivative.

\begin{theorem}[Universal Hamiltonians for the residue vector fields]
\label{thm:universal-hamiltonians}
Fix $[\underline{p}]\in M_{0,n}$ and $k\geq1$. Let $\kappa$ denote the reduced
Kirillov form on the smooth stable locus of
\[
 \{(A_1,\ldots,A_n)\in\mathcal O_1\times\cdots\times\mathcal O_n:
                         \textstyle\sum_jA_j=0\}/\mathrm{SL}(r,\mathbb C)
\]
for adjoint orbits $\mathcal O_j\subset\mathfrak{sl}_r(\mathbb C)$.
The induced vector field $D_k=[t^k]\log(\psi_t^*)$ satisfies
\[
 \iota_{D_k}\kappa=d\mathcal H_{k,\underline{p}}.
\]
The same homogeneous cyclic polynomial $\mathcal H_{k,\underline{p}}$ of degree
$k+1$ in $A_1,\ldots,A_{n-1}$, with coefficients in $\mathscr P_k(\underline{p})$,
works for all ranks and all choices of orbits.
\end{theorem}

\begin{proof}
Choose $\eta_{j,k}$ as in Lemma~\ref{lem:commutator-primitive} and set
$G_{i,k}=\eta_{n,k}-\eta_{i,k}$ for $i<n$. Since $\sum_j D_k(A_j)=0$,
\begin{equation}\label{eq:hamiltonian-compatibility}
 \sum_{i<n}[A_i,G_{i,k}]=0.
\end{equation}
The cyclic identity \eqref{eq:cyclic-gradient-primitive} therefore yields
\begin{equation}\label{eq:hamiltonian-primitive}
 \mathcal H_{k,\underline{p}}
   =\frac1{k+1}\operatorname{tr}\sum_{i<n}A_iG_{i,k}
   =-\frac1{k+1}\operatorname{tr}\sum_{j=1}^nA_j\eta_{j,k},
 \qquad \partial_{A_i}\mathcal H_{k,\underline{p}}=G_{i,k}.
\end{equation}
Here $A_n=-\sum_{i<n}A_i$. To compute the Hamiltonian vector field
on the product of orbits, use the first expression
in~\eqref{eq:hamiltonian-primitive}, which is independent of $A_n$.
With $\iota_{X_H}\kappa=dH$ we obtain
\[
 \nu_i=[G_{i,k},A_i]\quad(i<n),\qquad \nu_n=0.
\]
By~\eqref{eq:hamiltonian-compatibility}, $\sum_j\nu_j=0$.
Moreover, for every $j$,
\[
 D_k(A_j)-\nu_j=[A_j,\eta_{n,k}].
\]
This is an infinitesimal simultaneous conjugation, so the fields
agree on the quotient. By Lemma~\ref{lem:commutator-primitive},
the coefficients in~\eqref{eq:hamiltonian-primitive} belong to
$\mathscr P_k(\underline{p})$. This proves Theorem~\ref{thm:main-universal-hamiltonians}
as well.
\end{proof}

In the free associative algebra, the centralizer of $A_j$ consists of polynomials
in $A_j$. Thus $\eta_{j,k}$ is unique up to a multiple of $A_j^k$,
which changes $\mathcal H_{k,\underline{p}}$ by a constant on the prescribed orbits.
For real $t$, $\psi_t^\sharp=\psi_t^{-1}$ gives
$D_k^\sharp=-D_k$. Define
\[
 \mathcal H_{k,\underline{p}}^\sharp(A)
       =\overline{\mathcal H_{k,\underline{p}}(A^*)}.
\]
Taking adjoints reverses the Kirillov form, so
$\mathcal H_{k,\underline{p}}^\sharp$ generates the same field as $\mathcal H_{k,\underline{p}}$.
Averaging the two, we may assume $\mathcal H_{k,\underline{p}}^\sharp=\mathcal H_{k,\underline{p}}$
since $\mathscr P_k(\underline{p})$ is closed under conjugation.

\subsection{The first two Hamiltonians}
\label{subsec:puncture-first-correction}
\label{subsec:puncture-second-correction}

\begin{proposition}[First Hamiltonian]
\label{prop:puncture-first-hamiltonian}
Choose an affine coordinate in which all punctures $p_j$ are finite.
For $A=(A_1,\ldots,A_n)$ with $\sum_j A_j=0$, the transition satisfies,
modulo simultaneous conjugation,
\begin{equation}
 \psi_t(A)_j=A_j+t\sum_{k\neq j}
                 \log|p_j-p_k|^2[A_j,A_k]+O(t^2).
 \label{eq:puncture-first-reality}
\end{equation}
The vector field $D_1$ given by the coefficient of $t$ is generated by
\begin{equation}
 \mathcal H_{1,\underline{p}}=-\sum_{j<k}\log|p_j-p_k|^2\operatorname{tr}(A_jA_k).
 \label{eq:puncture-first-hamiltonian}
\end{equation}
\end{proposition}

\begin{proof}
Let $K_j=[t]\log C_j^+$ with the local coordinate $z-p_j$ at $p_j$.
Integrating the logarithmic forms from $b$ to $p_j$ and
using~\eqref{eq:puncture-monodromy-map} gives
\[
 K_j=\sum_kA_k\log(b-p_k)-\sum_{k\neq j}A_k\log(p_j-p_k),
 \qquad \phi_1^+(A)_j=[A_j,K_j].
\]
By~\eqref{eq:puncture-reality-recursion},
$\psi_1=(\phi_1^+)^\sharp-\phi_1^+$. The terms involving $b$ give
a simultaneous infinitesimal conjugation. The remaining terms
give~\eqref{eq:puncture-first-reality} and sum to zero by antisymmetry
of the bracket. Differentiating~\eqref{eq:puncture-first-hamiltonian}
gives $[\partial_{A_j}\mathcal H_{1,\underline{p}},A_j]=\psi_1(A)_j$ modulo this conjugation.
\end{proof}

A change of coordinate $f(z)=(a_{11}z+a_{12})/(a_{21}z+a_{22})$
with all $f(p_j)$ finite changes $\mathcal H_{1,\underline{p}}$ by a constant
on the residue quotient. Indeed, put
$c_f=\log|\det(a_{ij})|^2$ and $\ell_j=\log|a_{21}p_j+a_{22}|^2$.
Using $\sum_jA_j=0$ we obtain
\begin{equation}
 \mathcal H_{1,f(\underline{p})}-\mathcal H_{1,\underline{p}}=\frac{c_f}{2}\sum_j\operatorname{tr}(A_j^2)
                         -\sum_j\ell_j\operatorname{tr}(A_j^2).
 \label{eq:puncture-mobius-casimirs}
\end{equation}
Each $\operatorname{tr}(A_j^2)$ is constant on $\mathcal O_j$.

For $p_1=0$, $p_2=1$ and $p_n=\infty$, this gives, up to a constant,
\begin{equation}
 \begin{split}
 \mathcal H_{1,\underline{p}}={}&-\sum_{\ell=3}^{n-1}\left(\log|p_\ell|^2\operatorname{tr}(A_1A_\ell)
                +\log|1-p_\ell|^2\operatorname{tr}(A_2A_\ell)\right)\\
 &-\sum_{3\le\ell<s<n}\log|p_\ell-p_s|^2\operatorname{tr}(A_\ell A_s).
 \end{split}
 \label{eq:puncture-crossratio-hamiltonian}
\end{equation}
Indeed, apply~\eqref{eq:puncture-first-hamiltonian} in the coordinate
$f_R(z)=Rz/(R+z)$ and let $R\to\infty$. The terms involving
$f_R(\infty)=R$ sum to $\log|R|^2\operatorname{tr}(A_n^2)+o(1)$.

To compute $D_2$, expand $\phi_t^+\circ\psi_t=\phi_t^-$ and
$\log(\psi_t^*)$ to second order in $t$. With the notation of
Section~\ref{subsec:puncture-reality}, we obtain
\begin{equation}
 \begin{aligned}
 \psi_1&=\phi_1^--\phi_1^+,\qquad
 \psi_2=\phi_2^--\phi_2^+-d\phi_1^+[\psi_1],\\
 D_2(A)&=\psi_2-\tfrac12 d\psi_1[\psi_1]\\
       &=\phi_2^--\phi_2^+-\tfrac12 d(\phi_1^++\phi_1^-)[\psi_1].
 \end{aligned}
 \label{eq:puncture-second-logarithm}
\end{equation}
All terms are evaluated at the tuple $A=(A_1,\ldots,A_{n-1})$.
Writing $\log C_j^+=tK_j+t^2W_j+O(t^3)$, conjugation gives
\begin{equation}
 \begin{aligned}
 \phi_1^+(A)_j&=[A_j,K_j(A)],\\
 \phi_2^+(A)_j&=[A_j,W_j(A)]+\tfrac12[[A_j,K_j(A)],K_j(A)],\\
 (d\phi_1^+[\psi_1])_j&=[\psi_1(A)_j,K_j(A)]+[A_j,K_j(\psi_1(A))].
 \end{aligned}
 \label{eq:puncture-second-transport}
\end{equation}
For $\phi_t^-$ replace $K_j,W_j$ by $-K_j^\sharp,-W_j^\sharp$,
since $C_j^-=(C_j^{+\sharp})^{-1}$.

\begin{corollary}
\label{cor:puncture-quadratic-conjugators}
For $1\leq j\leq n$, one can choose $\eta_{j,2}$ in
Lemma~\ref{lem:commutator-primitive} to be a quadratic Lie polynomial.
\end{corollary}

\begin{proof}
By Lemma~\ref{lem:commutator-primitive}, write $D_2(A_j)=[A_j,\eta]$
with $\eta$ quadratic. Word reversal $\operatorname{rev}$ changes the sign
of each bracket, hence fixes the cubic Lie polynomial $D_2(A_j)$.
We may therefore replace $\eta$ by
$\tfrac12(\eta-\operatorname{rev}\eta)$, a linear combination of commutators.
\end{proof}

We express the second Hamiltonian in terms of the Bloch--Wigner dilogarithm
\[
 \mathcal D(a)=\operatorname{Im}\operatorname{Li}_2(a)
                           +\log|a|\arg(1-a).
\]

\begin{theorem}[Second Hamiltonian]
\label{thm:puncture-second-hamiltonian}
Choose an affine coordinate with $p_n=\infty$ and put
$A_n=-\sum_{i<n}A_i$. On the smooth stable quotient by simultaneous
conjugation with fixed residue orbits, the vector field
$D_2=[t^2]\log(\psi_t^*)$ has Hamiltonian
\begin{equation}
 \mathcal H_{2,\underline{p}}=-2i\sum_{1\leq i<j<k\leq n-1}
 \mathcal D\!\left(\frac{p_k-p_i}{p_j-p_i}\right)
                          \operatorname{tr}(A_i[A_j,A_k]).
  \label{eq:puncture-second-hamiltonian}
\end{equation}
Each summand is invariant under permutations of the three punctures
and their residues. If all punctures lie on a circle in the sphere,
then $\mathcal H_{2,\underline{p}}=0$.
\end{theorem}

\begin{proof}
By Corollary~\ref{cor:puncture-quadratic-conjugators}
and~\eqref{eq:hamiltonian-primitive}, $\mathcal H_{2,\underline{p}}$ is a sum of
terms proportional to $\operatorname{tr}(A_i[A_j,A_k])$ with distinct
finite indices. To compute one coefficient, set all other finite
residues to zero and send the three poles to $0,1,a$ by an affine
change of coordinate. Changing the base point adds a common infinitesimal
conjugation to $D_2$, which contributes zero
to~\eqref{eq:hamiltonian-primitive} since $\sum_j A_j=0$.

Write $A,B,C$ for the rescaled residues at $0,1,a$ and $A_\infty=-A-B-C$.
Use the tangent vector $1$ at $0$ as base point, so that both
$\phi_t^\pm$ fix $A$. For $\operatorname{Im}a>0$, take the straight
paths to $1$ and $a$, with local coordinates $1-z$ and $1-z/a$
at the respective endpoints. With the principal logarithms
$u=\log a$, $v=\log(1-a)$ and $\ell=-\log(1-a^{-1})$, the first two
orders of~\eqref{eq:puncture-chen-solution} after regularization give
\begin{equation}
 \begin{split}
 \log C_1^+={}&t\ell C+t^2W_1+O(t^3),\qquad
 \log C_a^+=t(-uA-vB)+t^2W_a+O(t^3),\\
 W_1={}&-\zeta(2)[A,B]-\operatorname{Li}_2(a^{-1})[A,C]
                       +\operatorname{Li}_2((1-a)^{-1})[B,C],\\
 W_a={}&-\bigl(\operatorname{Li}_2(a)+\tfrac12uv\bigr)[A,B]
           -\zeta(2)[A,C]-\operatorname{Li}_2(a/(a-1))[B,C].
 \end{split}
 \label{eq:puncture-four-puncture-magnus}
\end{equation}
For instance, the coefficient of $[B,C]$ in $W_1$ is
$-\int_0^1\log(1-\xi)/(\xi-a)\,d\xi=\operatorname{Li}_2((1-a)^{-1})$.
For $C_a^+$, the substitution $z=a\xi$ gives a path from $0$ to $1$
in the $\xi$-plane. Since $z^{-tA}=\xi^{-tA}e^{-tuA}$ along this path,
the factor $e^{-tuA}$ on the right contributes
$-\tfrac12uv[A,B]$ to $W_a$.

Substituting these expansions in~\eqref{eq:puncture-second-logarithm}
and~\eqref{eq:puncture-second-transport} and using
\[
 \mathcal D(a^{-1})=-\mathcal D(a),\quad
 \mathcal D((1-a)^{-1})=\mathcal D(a),\quad
 \mathcal D(a/(a-1))=-\mathcal D(a),
\]
we obtain, with $c=-2i\mathcal D(a)$,
\begin{equation}
 \begin{split}
 D_2(A)&=0,\qquad D_2(A_\infty)=c[A_\infty,[B,C]],\\
 D_2(B)&=c\bigl([B,[A,C]]+[B,[B,C]]\bigr),\\
 D_2(C)&=c\bigl([C,[B,C]]-[C,[A,B]]\bigr).
 \end{split}
 \label{eq:puncture-four-puncture-logarithm}
\end{equation}
Substitution in~\eqref{eq:hamiltonian-primitive} gives
$\mathcal H_{2,\underline{p}}=c\operatorname{tr}(A[B,C])$.
Both sides are single-valued and real analytic in $a$ on
$\mathbb C\setminus\{0,1\}$, so the formula holds there.

For the triple $p_i,p_j,p_k$ we have $a=(p_k-p_i)/(p_j-p_i)$.
Permuting the three points changes both $\mathcal D(a)$ and
$\operatorname{tr}(A_i[A_j,A_k])$ by the sign of the permutation.
If the punctures lie on a circle through $\infty$, all these ratios
are real and $\mathcal D(a)=0$.
\end{proof}

As in Proposition~\ref{prop:puncture-insertion}, add a pole $p_*$
with rescaled residue $B$ and replace $A_\infty$ by $A_\infty-B$.
Only the pairs and triples containing $p_*$ contribute to the change
in~\eqref{eq:puncture-crossratio-hamiltonian} and~\eqref{eq:puncture-second-hamiltonian}.
Summing over the original finite poles gives
\begin{equation}
 \begin{split}
 \mathcal H_1^{(n+1)}-\mathcal H_1^{(n)}
  &=-\sum_i\log|p_*-p_i|^2\operatorname{tr}(A_iB),\\
 \mathcal H_2^{(n+1)}-\mathcal H_2^{(n)}
  &=-2i\sum_{i<j}\mathcal D\!\left(\frac{p_*-p_i}{p_j-p_i}\right)
                                      \operatorname{tr}(A_i[A_j,B]).
 \end{split}
 \label{eq:puncture-insertion-hamiltonians}
\end{equation}

\subsection{First and second variations of the metric}
\label{subsec:metric-variations}

To compute the metric variation, lift $D_k$ to the terminal
arrows $Q_j^+=Q_{j,r-1}^+$ and $P_j^+=P_{j,r-1}^+$. Recall that
\[
 A_j=-\lambda^{-1}Q_j^+P_j^++\alpha_{j,1}\mathbf1_V,\qquad \lambda\ne0 .
\]
With $\eta_{j,k}$ as in Lemma~\ref{lem:commutator-primitive}, define
$\widetilde D_k$ by
\[
 \dot Q_j^+=-\eta_{j,k}Q_j^+,\qquad \dot P_j^+=P_j^+\eta_{j,k}
 \qquad(1\leq j\leq n),
\]
leaving all other maps fixed. Then $\dot A_j=D_k(A_j)$.
As in Lemma~\ref{lem:puncture-quiver-lift}, this field is gauge
equivariant and preserves the complex moment equations since $P_j^+Q_j^+$ and
$\sum_j A_j$ are fixed. Thus $\exp(\sum_{k\geq1}t^k\widetilde D_k)$
lifts the formal gluing $\psi_t$.

To keep the last arm fixed, subtract the infinitesimal right action
of $\eta_{n,k}$ at the central vertex. With
$G_{i,k}=\eta_{n,k}-\eta_{i,k}$ as in~\eqref{eq:hamiltonian-primitive},
the resulting field is
\begin{equation}\label{eq:hamiltonian-arrow-lift}
 \dot Q_i^+=G_{i,k}Q_i^+,\qquad
 \dot P_i^+=-P_i^+G_{i,k}\qquad(i<n),
\end{equation}
with all other maps fixed. Contracting this field with
$\Omega_{I,E}$ gives $-i\lambda\,d\mathcal H_{k,\underline{p}}$ by
\eqref{eq:deformation-model-residues}. Hence on the quotient
$\iota_{D_k}\varpi_Q=-i\,d\mathcal H_{k,\underline{p}}$.

Let $F$ be a holomorphic function on the quiver twistor space
restricted to $\mathbb A_\varrho$. Define its fibrewise Hamiltonian vector field by
$\iota_{X_F}\varpi_Q=-i\,dF$, where $dF$ is taken along the fibre.
We deform the transition from infinity to zero by applying the flow
$\exp(\epsilon X_F)$ in the chart at zero. Let $\tau_0$ denote the real structure
of the quiver twistor space. We assume
\[
 \tau_0\circ\exp(\epsilon X_F)\circ\tau_0=\exp(-\epsilon X_F)
 \qquad(\epsilon\in\mathbb R).
\]
Thus $\exp(\epsilon X_F)\tau_0$ is an involution, as in
Lemma~\ref{lem:holomorphic-deligne-gluing}.

Use local coordinates $z$ in the fibre at zero and
$w=\overline{z\circ\tau_0}$ in the fibre at infinity.
Fix $1<\varrho'<\varrho$. Near a quiver twistor line the flow is
holomorphic for small complex $\epsilon$ over the closed annulus
$\overline{\mathbb A}_{\varrho'}$.
At $\epsilon=0$ the linearized gluing equation has
inverse~\eqref{eq:laurent-inverse}. As in Theorem~\ref{thm:twistor-deformation},
we obtain a unique nearby section $s_\epsilon(\lambda;z,w)$ with
prescribed endpoints $z,w$. We vary $\epsilon$ with the endpoints fixed
and take pullbacks at fixed $\lambda$ with respect to $(z,w)$.

For $w=\bar z$ and real $\epsilon$ the section $s_\epsilon$ is real
by uniqueness. Its normal bundle remains $\mathcal O(1)\otimes H_x$
as in Theorem~\ref{thm:twistor-deformation}. Since the flow preserves
$\varpi_Q$, the K\"ahler form of the deformed metric satisfies
$[\lambda^0]s_\epsilon^*\varpi_Q=-2\omega_I$ as in~\eqref{eq:metric-reconstruction}. We use $d^c=i(\bar\partial-\partial)$
on $\mathcal X_\theta$ and omit the subscript $X$ below.

In the two charts put $v_\pm=\partial_\epsilon s_\epsilon$ and
$\beta_\pm=s_\epsilon^*(\iota_{v_\pm}\varpi_Q)$. Differentiating the
gluing gives
\[
 \beta_+-\beta_-=-i\,d(F\circ s_\epsilon).
\]
The flow preserves $F$, so $F\circ s_\epsilon$ is the same in both
charts. At $\lambda=0$ both $v_+$ and $\partial_w s_\epsilon$ vanish.
Since $\varpi_Q$ has a simple pole there, the constant term of $\beta_+$
has only $dz$ components. Similarly, that of $\beta_-$ has only $dw$
components. Set $h_\epsilon=[\lambda^0](F\circ s_\epsilon)$.
Using $\partial_\epsilon s_\epsilon^*\varpi_Q=d\beta_+$, we obtain
\[
 [\lambda^0]\beta_+=-i\partial h_\epsilon,\qquad
 \partial_\epsilon[\lambda^0]s_\epsilon^*\varpi_Q
                                  =i\partial\bar\partial h_\epsilon.
\]
Thus a local potential $K$ for $\omega_I=i\partial\bar\partial K$ satisfies
\begin{equation}
 \partial_\epsilon K=-\tfrac12h_\epsilon,
 \label{eq:potential-first-variation}
\end{equation}
up to a pluriharmonic function. For the first variation about a toric
hyperk\"ahler metric, compare~\cite[Eq.~(4.27)]{APSV2009}.

\begin{proposition}[Second variation of the metric]
\label{prop:quadratic-response}
Deform the transition by $\exp(\epsilon X_F)$ with
$\iota_{X_F}\varpi_Q=-i\,dF$ and
$\tau_0\circ\exp(\epsilon X_F)\circ\tau_0=\exp(-\epsilon X_F)$ for
real $\epsilon$. Write
$F(s_0(\lambda,x))=\sum_k f_k(x)\lambda^k$ along the quiver twistor
line through $x\in\mathcal X_\theta$. With the endpoints fixed, the
coefficient of $\epsilon^2$ in the metric is
\begin{equation}
 Q(F)=\tfrac1{16}dd^c\sum_{k\geq0}(-1)^k
                \|\partial f_k\|_{g_Q}^2(\cdot,I\cdot),\qquad
 \|\partial f\|_{g_Q}^2
       =g_{Q,\mathbb C}^{-1}(\partial f,\overline{\partial f}).
 \label{eq:metric-quadratic-response}
\end{equation}
Here $g_{Q,\mathbb C}^{-1}$ is the complex-bilinear extension of the
inverse real metric.
\end{proposition}

\begin{proof}
In the trivialization of Proposition~\ref{prop:transition-recursion},
Lemma~\ref{lem:holomorphic-slice} gives
$\varpi_Q=\lambda^{-1}\Omega_{I,E}|_{H_x}$ along $s_0$.
Write $Y(\lambda)=\sum_mY_m\lambda^m$ for $X_F$ along this line.
Then $\iota_Y\Omega_{I,E}=-i\lambda\,dF$, and by~\eqref{eq:laurent-inverse}
the first variation of the section in the chart at zero is
$Y_+=\sum_{m\geq1}Y_m\lambda^m$. Differentiating
\eqref{eq:potential-first-variation} gives
\[
 [\epsilon^2]K=-\tfrac14[\lambda^0]dF(Y_+)
                =-\tfrac i4\sum_{\ell\geq1}\Omega_{I,E}(Y_{1-\ell},Y_\ell).
\]

Varying the endpoint at zero with the other fixed gives a normal
section vanishing at infinity. It is constant in the chart at zero
since the normal bundle is $\mathcal O(1)\otimes H_x$.
For a tangent vector $Z$ of type $(1,0)$ represented by this section,
\[
 \partial f_k(Z)=i\Omega_{I,E}(Y_{k+1},Z),\qquad
 \|\partial f_k\|_{g_Q}^2=2\|Y_{k+1}\|^2.
\]

The real structure acts on normal sections by
$Y(\lambda)\mapsto\lambda jY(-1/\bar\lambda)$, with $j$ as
in~\eqref{eq:model-twistor-line}. Differentiating the reality condition
on the flow gives $Y(\lambda)=-\lambda jY(-1/\bar\lambda)$, hence
$Y_{1-\ell}=(-1)^{\ell+1}jY_\ell$. Using
$\Omega_{I,E}(ju,u)=i\|u\|^2$ and setting $k=\ell-1$ yields
\[
 [\epsilon^2]K=\tfrac18\sum_{k\geq0}(-1)^k
                                      \|\partial f_k\|_{g_Q}^2.
\]
Finally $\omega_I=dd^cK/2$ gives
\eqref{eq:metric-quadratic-response}.
\end{proof}

\subsection{The first two metric coefficients}
\label{subsec:first-two-metric-coefficients}

Fix $\underline{p}$. Along the quiver twistor line $s_0(\cdot,x)$, let
$h_{j,m}(x)=[\lambda^m]\mathcal H_{j,\underline{p}}(s_0(\lambda,x))$,
where $\mathcal H_{j,\underline{p}}$ is evaluated on the residues in
\eqref{eq:deformation-model-residues}. By~\eqref{eq:potential-first-variation},
\[
 U_{1,\underline{p}}=-\tfrac14d_Xd_X^ch_{1,0}(\cdot,I\cdot).
\]
Since $\operatorname{tr}(A_j(\lambda)^2)=\sum_\ell\alpha_{j,\ell}^2$,
the terms in~\eqref{eq:puncture-mobius-casimirs} are constant on
$\mathcal X_\theta$ and do not affect $U_{1,\underline{p}}$.

Write $\mathsf q_j=\mathsf q_{j,r-1}$, $\mathsf p_j=\mathsf p_{j,r-1}$
and $\|T\|_{\rm HS}^2=\operatorname{tr}(T^*T)$. Set
\[
 P_{ij}=\|\mathsf q_i^*\mathsf q_j-\mathsf p_i\mathsf p_j^*\|_{\rm HS}^2
                -\|\mathsf p_i\mathsf q_j\|_{\rm HS}^2-\|\mathsf p_j\mathsf q_i\|_{\rm HS}^2.
\]
Expanding~\eqref{eq:deformation-model-residues} along $s_0$ gives
$[\lambda^0]\operatorname{tr}(A_iA_j)=P_{ij}-r\alpha_{i,1}\alpha_{j,1}$.
For $p_1=0$, $p_2=1$, $p_n=\infty$,
\eqref{eq:puncture-crossratio-hamiltonian} therefore gives, up to a constant,
\begin{equation}
 \begin{split}
 -h_{1,0}={}&\sum_{\ell=3}^{n-1}\bigl(\log|p_\ell|^2P_{1\ell}
                         +\log|1-p_\ell|^2P_{2\ell}\bigr)\\
             &+\sum_{3\le\ell<s<n}\log|p_\ell-p_s|^2P_{\ell s}.
 \end{split}
 \label{eq:puncture-crossratio-metric}
\end{equation}
For three punctures both sums are empty, so $U_{1,\underline{p}}=0$.

\begin{corollary}
\label{cor:puncture-configuration-variation}
The first coefficient $U_{1,\underline{p}}$ is pluriharmonic in the puncture positions.
For $p_1=0$, $p_2=1$ and $p_n=\infty$,
\begin{equation}
 \partial_{M_{0,n}}\bar\partial_{M_{0,n}}U_{1,\underline{p}}=0,\qquad
 \frac{\partial U_{1,\underline{p}}}{\partial p_\ell}
 =\frac14d_Xd_X^c\left(\sum_{\substack{1\le j<n\\j\ne\ell}}
       \frac{P_{\ell j}}{p_\ell-p_j}\right)
                                                   (\cdot,I\cdot).
 \label{eq:puncture-configuration-variation}
\end{equation}
Here $3\le\ell<n$ and tensor coefficients are extended complex linearly.
\end{corollary}

\begin{proof}
In~\eqref{eq:puncture-crossratio-metric} only the logarithms depend
on $\underline{p}$. They are pluriharmonic, and differentiating them gives
\eqref{eq:puncture-configuration-variation}.
\end{proof}

\begin{corollary}\label{cor:puncture-second-metric}
For $[\underline{p}]\in M_{0,n}$, the second metric coefficient is
\begin{equation}
 U_{2,\underline{p}}=-\tfrac14d_Xd_X^ch_{2,0}(\cdot,I\cdot)
 +\tfrac1{16}d_Xd_X^c\left(
       \|\partial_Xh_{1,0}\|_{g_Q}^2
                -\|\partial_Xh_{1,1}\|_{g_Q}^2\right)(\cdot,I\cdot),
 \label{eq:puncture-second-metric}
\end{equation}
with the norm defined in~\eqref{eq:metric-quadratic-response}.
\end{corollary}

\begin{proof}
On the residue quotient,
$\log(\psi_t^*)=tX_{\mathcal H_{1,\underline{p}}}+t^2X_{\mathcal H_{2,\underline{p}}}+O(t^3)$.
At order two, \eqref{eq:potential-first-variation} gives the contribution
of $\mathcal H_{2,\underline{p}}$ and Proposition~\ref{prop:quadratic-response}
gives the quadratic contribution of $\mathcal H_{1,\underline{p}}$.
Since $\mathcal H_{1,\underline{p}}$ is quadratic and each $A_j(\lambda)$ has
at most a simple pole at infinity, $h_{1,m}=0$ for $m>2$.
The coefficient $h_{1,2}$ depends holomorphically on the endpoint at
infinity, hence antiholomorphically on $x$. Thus $\partial_X h_{1,2}=0$.
\end{proof}

\begin{example}[Five punctures]\label{ex:five-punctures}
In rank two, label the arms by the punctures
$0,1,a=e^{i\pi/3},b=e^{-i\pi/3},\infty$. Take model weights $(-1,1)$
at each puncture, so the parabolic weights are $(-t,t)$ for small
$t>0$. These are generic by
\eqref{eq:generic-weights} since a sum of five signs cannot vanish.

Set $\mathsf p_j=0$ for all $j$, so that $\Phi=0$.
The moment equations reduce to
\begin{equation}
 \|\mathsf q_j\|^2=2,\qquad \sum_j\mathsf q_j\mathsf q_j^*=5\mathbf1_2.
 \label{eq:puncture-pentagon-moments}
\end{equation}
The quotient is the equilateral pentagon space. It parametrizes
ordered quintuples of lines in $\mathbb C^2$ up to projective
equivalence, with no three coincident. Since all distances between
finite punctures are one except $|a-b|=\sqrt3$,
\eqref{eq:puncture-crossratio-metric} gives
\begin{equation}
 U_{1,\underline{p}}|_{\mathsf p=0}=\frac{\log3}{4}d_Xd_X^cP_{ab}(\cdot,I\cdot),\qquad
 P_{ab}=|\mathsf q_a^*\mathsf q_b|^2.
 \label{eq:puncture-pentagon-correction}
\end{equation}

Take
\[
 \mathsf q_a=\mathsf q_b=\binom{\sqrt2}{0},\quad \mathsf q_0=\binom{0}{\sqrt2},\quad
 \mathsf q_1=\binom{1/\sqrt2}{\sqrt{3/2}},\quad
 \mathsf q_\infty=\binom{1/\sqrt2}{-\sqrt{3/2}},\quad \mathsf p_j=0.
\]
These vectors satisfy~\eqref{eq:puncture-pentagon-moments}, and only
the lines at $a,b$ coincide. Consider the tangent vector $v$ given by
\[
 \dot{\mathsf q}_a=\binom01,\qquad\dot{\mathsf q}_b=-\binom01,\qquad
 \dot{\mathsf q}_0=\dot{\mathsf q}_1=\dot{\mathsf q}_\infty=0,\qquad\dot{\mathsf p}_j=0.
\]
Both $v$ and $Iv$ are horizontal and satisfy the linearized moment
equations since $\mathsf q_j^*\dot{\mathsf q}_j=0$ and
$\sum_j\dot{\mathsf q}_j\mathsf q_j^*=0$. Thus $g_Q(v,v)=2$.

For $j=a,b$ use the affine coordinate $w_j=(\mathsf q_j)_2/(\mathsf q_j)_1$
on the corresponding projective line. Since $\|\mathsf q_j\|^2=2$,
\[
 P_{ab}=4\frac{|1+\overline w_aw_b|^2}
                   {(1+|w_a|^2)(1+|w_b|^2)}
        =4-4|w_a-w_b|^2+O((|w_a|+|w_b|)^4).
\]
Here $d(w_a-w_b)(v)=\sqrt2$ and $d(w_a-w_b)(Iv)=i\sqrt2$.
Since $P_{ab}$ is critical at this point, these first derivatives
suffice to compute its Hessian on the quotient. We obtain
\begin{equation}
 \begin{gathered}
 d_Xd_X^cP_{ab}(v,Iv)=-32,\qquad U_{1,\underline{p}}(v,v)=-8\log3,\\
 \widehat g_{t,\underline{p}}(v,v)=2-8(\log3)t+O(t^2).
 \end{gathered}
 \label{eq:puncture-pentagon-metric}
\end{equation}
Keeping the quiver point and $v$ fixed and letting $a$ approach $b$
in~\eqref{eq:puncture-crossratio-metric}, we obtain
\[
 U_{1,\underline{p}}(v,v)=-8\log|a-b|^2+O(1),
\]
since all other logarithms stay bounded. Thus even the first
coefficient is unbounded as the punctures coalesce.
\end{example}

\section{The three-punctured sphere and the single-valued associator}
\label{sec:associator}

For $\underline{p}=(0,1,\infty)$ we will express the transition map $\psi_t$ in
terms of the single-valued Drinfeld associator and use it to compute
$\mathcal H_3$, $\mathcal H_5$ and the metric through order six.
In this section the subscripts $0,1,\infty$ on residues and flags
refer to the punctures themselves.

\subsection{The transition for three punctures}\label{subsec:associator-reality}

In this section $A$ and $B$ label the two independent matrices at
$0$ and $1$ in either tuple of rescaled residues. The corresponding
flat connections on $\Sigma$ and $\bar\Sigma$ have residues
$t(A,B,-A-B)$ and $-t(A,B,-A-B)$, respectively.
To compare our convention for parallel transport with Brown's,
let $x,y$ be free generators and set
$\omega_x=dz/z$, $\omega_y=dz/(1-z)$. Consider the KZ equation
\begin{equation}\label{eq:kz}
 dL+(x\omega_x+y\omega_y)L=0 .
\end{equation}
Since $\omega_y=-dz/(z-1)$, setting $x=tA$, $y=-tB$ gives the
Fuchsian system with residues $tA,tB,-t(A+B)$.

Take the tangent vectors $1$ at $0$ and $-1$ at $1$. Along $(0,1)$
normalize the solutions by $L^{(0)}z^x\to1$ at zero and
$L^{(1)}(1-z)^{-y}\to1$ at one. Their inverses satisfy Brown's
differential equation with multiplication on the right.
Thus the regularized transport from $0$ to $1$ is $Z^{-1}$, where
$Z$ is the Drinfeld associator~\cite{Drinfeld1991} in Brown's
convention~\cite[Section~4.1]{Brown2014}. Equivalently,
\begin{equation}\label{eq:associator-transport}
 L^{(1)}=L^{(0)}Z(x,y).
\end{equation}
For a word beginning with $y$ and ending in $x$, its coefficient
in $Z$ is the iterated integral from $0$ to $1$ in the order of the
letters. In particular, the word $yx^{m_\ell-1}\cdots yx^{m_1-1}$
has coefficient
\[
 \zeta(m_1,\ldots,m_\ell)=\sum_{k_1>\cdots>k_\ell>0}
                  k_1^{-m_1}\cdots k_\ell^{-m_\ell},\qquad m_1\geq2 .
\]
The shuffle relations and the vanishing of both linear coefficients
determine the remaining coefficients. Thus each coefficient of a word
of length $k$ is a rational linear combination of multiple zeta values
of weight $k$. Through degree three,
\[
 Z=1+\zeta(2)[y,x]
       +\zeta(3)\bigl([y,[y,x]]+[x,[x,y]]\bigr)+\cdots .
\]

Use $L^{(0)}$ to compute the monodromy. By~\eqref{eq:associator-transport},
$C_1^+=(L^{(1)})^{-1}L^{(0)}=Z(tA,-tB)^{-1}$. Hence
\eqref{eq:puncture-monodromy-map} gives
\[
 M_0^+=e^{-2\pi itA},\qquad M_1^+=Z(tA,-tB)e^{-2\pi itB}Z(tA,-tB)^{-1}.
\]
Taking logarithms near the identity gives
\begin{equation}\label{eq:kz-monodromy}
 \phi_t^+(A,B)=-\frac{1}{2\pi it}(\log M_0^+,\log M_1^+)
           =(A,Z(tA,-tB)\,B\,Z(tA,-tB)^{-1}).
\end{equation}
On the conjugate sphere the residues change sign and the loops
have negative winding. The local monodromy exponents are unchanged, but the
transport now involves $-t$. Hence
\begin{equation}\label{eq:conjugate-kz-monodromy}
 \phi_t^-(A,B)
   =(A,Z(-tA,tB)\,B\,Z(-tA,tB)^{-1}).
\end{equation}

To compare these two maps, put $F_U(x,y)=(x,UyU^{-1})$ for a series
$U$ with constant term one. Composition corresponds to the Ihara
product~\cite[Section~4.2]{Brown2014},
\[
 (U\star V)(x,y)=V(x,UyU^{-1})U,\qquad
 F_{U\star V}=F_V\circ F_U.
\]
Set \(\sigma U(x,y)=U(-x,-y)\) for series with real coefficients.
By~\cite[Lemma~5.1 and Eq.~(5.2)]{Brown2014}, the single-valued
Drinfeld associator $W$ is the unique solution of
\begin{equation}\label{eq:ihara-single-valued}
 W\star\sigma Z=Z .
\end{equation}
The series $W$ is group-like. Its coefficients of length $k$ belong
to $\mathcal Z_k^{\mathrm{sv}}$ as defined in the introduction
\cite[Corollary~5.4 and Section~6.1]{Brown2014}. Recall that
$\mathcal Z_j^{\mathrm{sv}}\mathcal Z_k^{\mathrm{sv}}
\subseteq\mathcal Z_{j+k}^{\mathrm{sv}}$.

\begin{proposition}[Transition from the single-valued associator]\label{prop:associator-reality}
For $\underline{p}=(0,1,\infty)$, let $(A',B')=\psi_t(A,B)$ be the solution of
$\phi_t^+(A',B')=\phi_t^-(A,B)$. Then
\begin{equation}\label{eq:single-valued-reality}
 (tA',-tB')=(F_Z^{-1}\circ F_{\sigma Z})(tA,-tB)
           =F_W^{-1}(tA,-tB).
\end{equation}
After matrix substitution this identity holds for sufficiently small
$0<|t|$, uniformly on bounded sets of residue pairs.
For $k\geq1$, the coefficient of $t^k$ in $\psi_t(A,B)$ is a pair of homogeneous
Lie polynomials of degree \(k+1\) with scalar coefficients in
\(\mathcal Z_k^{\mathrm{sv}}\).
\end{proposition}

\begin{proof}
Multiply the first component of the monodromy equation by $t$
and the second by $-t$. Equations~\eqref{eq:kz-monodromy} and
\eqref{eq:conjugate-kz-monodromy} then give
\[
 F_Z(tA',-tB')=F_{\sigma Z}(tA,-tB).
\]
Since $F_{\sigma Z}\circ F_W=F_Z$ by~\eqref{eq:ihara-single-valued},
inverting $F_Z$ gives~\eqref{eq:single-valued-reality}.

By Proposition~\ref{prop:puncture-universal-transport}, $Z(tA,-tB)$
converges for small $|t|$. For $U=W(tA,-tB)$, equation~\eqref{eq:ihara-single-valued}
reads
\[
 Z(-tA,tUBU^{-1})U=Z(tA,-tB).
\]
At $(t,U)=(0,\mathbf1)$ the derivative of the left-hand side with
respect to $U$ is the identity. The holomorphic implicit function
theorem gives a solution with Taylor series $W(tA,-tB)$, uniformly
on compact sets of residue pairs. Since $F_W$ is tangent to the
identity, its inverse is holomorphic near the origin.

Proposition~\ref{prop:puncture-reality-coefficients} gives the Lie
polynomials and their degrees. In $WyW^{-1}$ the middle letter $y$
contributes no weight, so the coefficients of words of length $k+1$
belong to $\mathcal Z_k^{\mathrm{sv}}$. Substituting a term of degree
$\ell$ for a letter increases both degree and weight by $\ell-1$.
This relation therefore holds for $F_W^{-1}$ as well.
Each word of length $k+1$ acquires a factor $t^{k+1}$ under
$(x,y)=(tA,-tB)$. Dividing the two components of
\eqref{eq:single-valued-reality} by $t$ and $-t$, respectively,
gives the claimed coefficient of $t^k$.
\end{proof}

Recall from Section~\ref{sec:deformation} that
the $\lambda$- and $\mu$-connections have residues $tR_j^+$ and $-tR_j^-$,
respectively. For $\lambda\ne0$ put $U=W(tR_0^+/\lambda,-tR_1^+/\lambda)$.
For bounded $R_j^+/\lambda$ and sufficiently small $t>0$, the inverse
of~\eqref{eq:single-valued-reality} gives the transition from the
chart at zero to the chart at infinity,
\begin{equation}\label{eq:deligne-gluing}
\begin{gathered}
 \mu=\lambda^{-1},\qquad R_0^-=\lambda^{-2}R_0^+,\qquad
 R_1^-=\lambda^{-2}UR_1^+U^{-1},\qquad R_\infty^-=-R_0^--R_1^-,\\
 G_j^k=\displaystyle\bigoplus_{\ell=1}^k
                  \ker(R_j^--\mu\alpha_{j,\ell}\mathbf 1).
\end{gathered}
\end{equation}
The order of the eigenvalues determines the flags.
Lemma~\ref{lem:holomorphic-deligne-gluing} gives compatibility with the real structure.

\begin{remark}
For comparison with the Kashiwara--Vergne construction, use the
monodromy exponents $u=-2\pi itA$ and $v=-2\pi itB$. Then
\[
 \Phi_{\mathrm{KV}}(u,v)=Z(-u/(2\pi i),v/(2\pi i))^{-1}
                       =Z(tA,-tB)^{-1}.
\]
Put
\(k=\Phi_{\mathrm{KV}}(u,-u-v)e^{-u/2}\).
By the associator identity of Alekseev-Enriquez-Torossian~\cite{AET2010}
and~\eqref{eq:kz-monodromy},
\[
 kM_0^+M_1^+k^{-1}
 = k\bigl(e^u\Phi_{\mathrm{KV}}^{-1}e^v\Phi_{\mathrm{KV}}\bigr)k^{-1}
 = e^{u+v}.
\]
Thus conjugating the pair $(M_0^+,M_1^+)$ by $k$ gives the pair
in the Kashiwara--Vergne construction~\cite{AN2017}.
\end{remark}

\subsection{The Hamiltonians for three punctures}
\label{subsec:reality-hamiltonians}

\begin{lemma}\label{lem:associator-parity}
For $\underline{p}=(0,1,\infty)$, write $\mathscr D_t=\log(\psi_t^*)=\sum_{k\geq1}t^kD_k$.
Then $\mathscr D_t=O(t^3)$ and $D_{2j}=0$ for every $j\geq1$. The components of $D_k$ are
homogeneous Lie polynomials of degree \(k+1\) with coefficients in
\(\mathcal Z_k^{\mathrm{sv}}\).
\end{lemma}

\begin{proof}
Equations~\eqref{eq:kz-monodromy} and~\eqref{eq:conjugate-kz-monodromy}
give $\phi_t^-=\phi_{-t}^+$, hence $\psi_{-t}=\psi_t^{-1}$.
Thus $\mathscr D_t$ is odd, and its linear term vanishes since $Z$
has no linear term. The argument of Section~\ref{subsec:universal-hamiltonians}
applied to Proposition~\ref{prop:associator-reality} gives the degree
and the coefficients of $D_k$.
\end{proof}

Theorem~\ref{thm:universal-hamiltonians} therefore gives Hamiltonians
with coefficients in $\mathcal Z_k^{\mathrm{sv}}$, since
\eqref{eq:hamiltonian-primitive} uses only rational linear combinations.
We take $\mathcal H_1=\mathcal H_{2j}=0$ for $j\geq1$.
With $K=[A,B]$, $P=[A,K]$ and $Q=[B,K]$, we may take
\begin{equation}
 \mathcal H_3=-\zeta(3)\operatorname{tr}K^2,\qquad
 \mathcal H_5=\zeta(5)\operatorname{tr}(P^2+PQ+Q^2).
 \label{eq:first-universal-hamiltonians}
\end{equation}
To verify these formulas, write $Z(tA,-tB)=1+\sum_{j\geq2}t^jZ_j$
and $U=W(tA,-tB)$. Comparing powers of $t$
in~\eqref{eq:ihara-single-valued} gives
\[
 \begin{aligned}
 U&=1+t^3W_3+t^5W_5+O(t^6),\\
 W_3&=2Z_3=-2\zeta(3)(P+Q),\\
 W_5&=2Z_5-Z_2W_3-\zeta(2)[A,[W_3,B]].
 \end{aligned}
\]
The last term comes from replacing $B$ by $UBU^{-1}$ in
$Z_2=\zeta(2)[A,B]$. By~\eqref{eq:single-valued-reality}, $\psi_t$
fixes $A$ and sends $B$ to $B-t^3[W_3,B]-t^5[W_5,B]+O(t^6)$.
Since $\psi_t-\mathrm{id}=O(t^3)$, we have $D_j(B)=-[W_j,B]$ for
$j=3,5$.

Subtracting the simultaneous infinitesimal conjugation generated by
$\partial_A\mathcal H_j$ from the Hamiltonian field fixes $A$ and
changes $B$ by $[\partial_B\mathcal H_j-\partial_A\mathcal H_j,B]$.
It suffices to show $W_j=(\partial_A-\partial_B)\mathcal H_j$.
For $j=3$ this follows from $\partial_A\mathcal H_3=-2\zeta(3)Q$
and $\partial_B\mathcal H_3=2\zeta(3)P$. For $j=5$, cyclic differentiation gives
\[
 T=\frac{(\partial_A-\partial_B)\mathcal H_5}{\zeta(5)}
   =[K,P-Q]+[A+B,[2P+Q,A]+[P+2Q,B]].
\]

To compare $W_5$ and $\zeta(5)T$, write both in the letters $x=A$,
$y=-B$ and denote the coefficient of a word $w$ by $[w]$.
For the eight words of length five beginning with $y$ and ending
in $x$ we obtain
\begin{equation}
 \begin{array}{c|c|c|c}
 w & [w]Z_5 & [w]T & [w](2Z_5-W_5)/(\zeta(2)\zeta(3))\\
 \hline
 yxxxx,\ yyyyx&\zeta(5)&2&0\\
 yyxxx,\ yyyxx&2\zeta(5)-\zeta(2)\zeta(3)&4&-2\\
 yxyxx,\ yyxyx&3\zeta(2)\zeta(3)-\frac{11}{2}\zeta(5)&-11&6\\
 yxxyx,\ yxyyx&\frac92\zeta(5)-2\zeta(2)\zeta(3)&9&-4
 \end{array}
 \label{eq:weight-five-period-table}
\end{equation}
The last two columns follow by expanding the brackets in $T$ and
$2Z_5-W_5=Z_2W_3+\zeta(2)[A,[W_3,B]]$. For $Z_5$ we use duality,
Euler's formula and the shuffle and stuffle identities
\[
 \begin{gathered}
 \zeta(4,1)=2\zeta(5)-\zeta(2)\zeta(3),\\
 \zeta(2)\zeta(3)=\zeta(2,3)+\zeta(3,2)+\zeta(5)
 =\zeta(2,3)+3\zeta(3,2)+6\zeta(4,1).
 \end{gathered}
\]

The table gives $[w]W_5=\zeta(5)[w]T$ for these eight words.
They suffice because $T$ is a Lie polynomial and $W_5$ is primitive
by $\Delta U=U\otimes U$ and $U=1+O(t^3)$.
Indeed, for the coefficients $c(w)$ of either primitive polynomial,
\begin{equation}\label{eq:weight-five-word-recursion}
 \sum_{v\in\operatorname{Sh}(x,u)}c(v)
 =\sum_{v\in\operatorname{Sh}(u,y)}c(v)=0
 \qquad(|u|=4),
\end{equation}
where shuffles are counted with multiplicity. The first relation
reduces the number of initial $x$'s, the second the number of final
$y$'s. Hence $W_5=\zeta(5)T$, proving~\eqref{eq:first-universal-hamiltonians}.

\subsection{The metric through order six}
\label{subsec:order-six-metric}

We apply the recursion of Theorem~\ref{thm:puncture-reconstruction}
with the Hamiltonians of Section~\ref{subsec:reality-hamiltonians}.

\begin{corollary}\label{thm:three-punctures}
For $\underline{p}=(0,1,\infty)$ the scalar coefficients in the quiver formulas
for $s_t$, $s_t^*\varpi_Q$ and $\widehat g_t$ at order $k$ belong to
$\mathcal Z_k^{\mathrm{sv}}$. Moreover,
\begin{equation}
 \widehat g_t=g_Q+t^3U_3+\sum_{k\geq5}t^kU_k.
 \label{eq:three-puncture-universal-expansion}
\end{equation}
\end{corollary}

\begin{proof}
In the proof of Theorem~\ref{thm:puncture-reconstruction}, use
$\exp(\sum_{k\geq1}t^k\widetilde D_k)$ from
Section~\ref{subsec:metric-variations} in place of the lift
\eqref{eq:puncture-lift-arrows}. Both induce $\psi_t$ on the quotient.
By Lemmas~\ref{lem:associator-parity} and~\ref{lem:commutator-primitive},
the new lift has coefficients in $\mathcal Z_k^{\mathrm{sv}}$ at order $k$,
since products add weights. The same induction therefore applies
with $\mathcal Z_k^{\mathrm{sv}}$ in place of $\mathscr P_k(\underline{p})$.

As $\mathscr D_t$ is odd and $O(t^3)$, its exponential has no terms
of orders one, two or four. By~\eqref{eq:puncture-section-splitting}
and~\eqref{eq:puncture-metric-coefficients}, $U_1=U_2=U_4=0$.
Together with Section~\ref{subsec:reality-hamiltonians}, this proves
Theorem~\ref{thm:main-three-punctures}.
\end{proof}

For $j=3,5$ let $h_{j,m}=[\lambda^m]\mathcal H_j(s_0)$ as in
Section~\ref{subsec:first-two-metric-coefficients}.
Since $\mathscr D_t=t^3D_3+t^5D_5+O(t^7)$, only the second variation
for $\mathcal H_3$ contributes at order six.
Equation~\eqref{eq:potential-first-variation} and
Proposition~\ref{prop:quadratic-response} give
\begin{equation}
 \begin{split}
 \widehat g_t={}&g_Q-\tfrac14d_Xd_X^c
       \bigl(t^3h_{3,0}+t^5h_{5,0}\bigr)(\cdot,I\cdot)
                      +t^6 U_6+O(t^7),\\
 U_6={}&\tfrac1{16}d_Xd_X^c\left(\sum_{m=0}^3(-1)^m
                 \|\partial_X h_{3,m}\|_{g_Q}^2\right)(\cdot,I\cdot).
 \end{split}
 \label{eq:order-six-metric}
\end{equation}
The sum stops at $m=3$ because $\mathcal H_3$ has degree four and
$h_{3,4}$ is antiholomorphic, as in the proof of
Corollary~\ref{cor:puncture-second-metric}. By
Theorem~\ref{thm:puncture-reconstruction} the remainder is $O(t^7)$
in every $C^m$ norm on compact sets.

Since $U_6$ is quadratic in the $h_{3,m}$, it contains a factor
$\zeta(3)^2$. Under $S_c$, each $h_{3,m}$ scales by $c^4$ and the
inverse quiver metric by $c^{-1}$, giving $c^7$ for $U_6$
as in~\eqref{eq:metric-weight-homogeneity}.

In rank two, Cayley--Hamilton gives, for
$u=\operatorname{tr}A^2$, $v=\operatorname{tr}B^2$ and
$w=\operatorname{tr}AB$,
\[
 \mathcal H_3=2\zeta(3)(uv-w^2),\qquad
 \mathcal H_5=4\zeta(5)(u+v+w)(uv-w^2).
\]
The three conjugacy classes fix $u,v,w$, so both Hamiltonians are
constant on the rank-two quotient.

\begin{example}[A nonzero third-order correction in rank three]
\label{ex:rank-three-three-punctures}
For the punctures $0,1,\infty$, consider the family
\[
 A=\operatorname{diag}(-1,0,1),\qquad
 B=\begin{pmatrix}
  0&a&ic\\ a&0&b\\ -ic&b&0
 \end{pmatrix},\qquad A_\infty=-A-B,
\]
where $a,b,c>0$, $a^2+b^2+c^2=1$ and $a^2-b^2=1/4$. The characteristic
polynomials of $B$ and $A+B$ are $u^3-u$ and $u^3-2u+1/4$, respectively.
Use the ordered eigenvalues of $A,B,A_\infty$ as the model weights
$\alpha$. They are independent of $a,b,c$ and satisfy~\eqref{eq:generic-weights}.
Indeed, $A$ and $B$ have integral eigenvalues and $A_\infty$ has none.
Thus three eigenvalues, one from each matrix, cannot sum to zero.
The case of two eigenvalues from each follows by taking complements.

To realize this family in $\mathcal X_\theta$, set $\mathsf p=0$.
By~\eqref{eq:deformation-model-residues}, the rescaled residues
$A_j=\mathsf q_{j,2}\mathsf q_{j,2}^*+\alpha_{j,1}\mathbf1$
are Hermitian and independent of $\lambda$. The ordered eigenspaces
identify each flag variety with the unitary orbit of $A_j$.
The moment equation at the central vertex is $A+B+A_\infty=0$.
A common proper invariant subspace of positive dimension would
contradict~\eqref{eq:generic-weights} on taking the trace of this
equation on the subspace. Thus $PU(3)$ acts freely on the level set.
The K\"ahler quotient of the three flag varieties is compact and
maps holomorphically to $\mathcal X_\theta$ by inclusion of the zero
sections in the three cotangent bundles.

Along this family, $c^2$ ranges over $(0,3/4)$, and
\eqref{eq:first-universal-hamiltonians} gives
\[
 h_{3,0}=-\zeta(3)\operatorname{tr}[A,B]^2
       =2\zeta(3)(a^2+b^2+4c^2)=2\zeta(3)(1+3c^2).
\]
Thus $h_{3,0}$ is nonconstant on the compact connected component
containing this family. If $U_3$ vanished identically,
\eqref{eq:order-six-metric} would make the restriction of $h_{3,0}$
pluriharmonic and hence constant. Therefore $U_3\not\equiv0$.
\end{example}

\end{document}